\documentclass[11pt]{article}
\usepackage[a4paper,margin=25mm]{geometry}
\usepackage[T1]{fontenc}
\usepackage{lmodern}
\usepackage{amsmath,amssymb,amsthm,mathtools,microtype,booktabs}
\usepackage[hidelinks]{hyperref}
\newcommand*{\VerificationURL}{https://github.com/FTLgj/spherical-t-designs}
\hypersetup{
  pdftitle={Spherical t-designs on S\string^2 with exactly (t+1)\string^2 points},
  pdfauthor={Jian Guo, Chao Li, Lei Wang},
  pdfsubject={Existence of spherical t-designs on S\string^2},
  pdfkeywords={spherical t-designs, equal-weight quadrature,
               spherical harmonics, sampling inequalities}
}

\newtheorem{theorem}{Theorem}[section]
\newtheorem{lemma}[theorem]{Lemma}
\newtheorem{proposition}[theorem]{Proposition}
\numberwithin{equation}{section}

\newcommand{\dd}{\mathrm d}
\newcommand{\R}{\mathbb R}
\newcommand{\ii}{\mathrm i}
\newcommand{\E}{\mathcal E}
\newcommand{\sph}{\mathbb S^2}

\newcommand{\sinc}{\operatorname{sinc}}

\title{Spherical $t$-designs on $\mathbb S^2$ with exactly $(t+1)^2$ points
\thanks{The proof presented in this note was compiled by Jian Guo, Chao Li,
and Lei Wang, Department of Applied Mathematics,
The Hong Kong Polytechnic University,
Hung Hom, Kowloon, Hong Kong, China.
The authors are listed in alphabetical order by surname.}}

\author{Jian Guo \qquad Chao Li \qquad Lei Wang}

\date{}

\date{}
\begin{document}
\maketitle
\vspace{-2.4em}

\begin{abstract}
Chen and Womersley
[SIAM J. Numer. Anal., 44 (2006), pp.~2326--2341]
conjectured, in particular, that for every positive integer \(t\),
the unit sphere \(\sph\) admits a spherical \(t\)-design consisting of
exactly \((t+1)^2\) distinct points.
Chen, Frommer, and Lang
[Numer. Math., 117 (2011), pp.~289--305]
proved this assertion for \(1\le t\le 100\).
For the remaining cases \(t>100\), the authors turned to
ChatGPT (GPT-6.3 Astra, Ultra reasoning level).
The model provided a complete proof of this existence
conjecture and generated the accompanying verification code.
\end{abstract}

\section{Introduction}

Let \(\sigma\) denote surface measure on the unit sphere
\(\sph=\{x\in\R^3:\|x\|_2=1\}\), normalized so that \(\sigma(\sph)=1\).
Let \(\Pi_t\) be the space of restrictions to \(\sph\) of real
polynomials in three variables of total degree at most \(t\).
A set \(Y=\{y_1,\ldots,y_N\}\subset\sph\) of \(N\ge1\) distinct
points is a spherical \(t\)-design if
\[
  \frac1N\sum_{j=1}^N P(y_j)
  =\int_{\sph}P\,\dd\sigma
  \qquad\text{for all }P\in\Pi_t.
\]
For a survey of spherical designs, see An and Zhuang~\cite{AZ}.

The space of spherical harmonics of degree \(\ell\) has
dimension \(2\ell+1\), so \(\dim\Pi_t=\sum_{\ell=0}^t(2\ell+1)=(t+1)^2\).
Chen and Womersley \cite{CW} asked whether this number of
points suffices for a spherical \(t\)-design.

\begin{theorem}\label{th:main}
For every integer \(t\ge1\), there exists a spherical \(t\)-design
on \(\sph\) with exactly \((t+1)^2\) distinct points.
\end{theorem}

\subsection{The prescribed cardinality}

The choice of \(N\) originates in polynomial interpolation.
A set of \(\dim\Pi_t\) points is a \emph{fundamental system}
for \(\Pi_t\) if the evaluation matrix of a basis is nonsingular.
A system that maximizes the modulus of this determinant is
called extremal. In 2006, Chen and Womersley
\cite[p.~2332]{CW} conjectured that for each \(t\) there is a
spherical \(t\)-design with \((t+1)^2\) points close to an
extremal fundamental system. They characterized the design
property for fundamental systems by an underdetermined system
of nonlinear equations \cite[Theorem~3.1]{CW} and reported numerical
results for \(2\le t\le10\) \cite[Table~1]{CW}.

In 2011, Chen, Frommer, and Lang
\cite{CFL} used interval arithmetic to enclose solutions of
these equations for every \(1\le t\le100\). They also proved
that the Gram matrix is nonsingular on each enclosure. Thus
the designs they obtained are fundamental systems.

Write \(N(2,t)\) for the least number of points in a
spherical \(t\)-design on \(\sph\). Delsarte, Goethals, and
Seidel \cite{DGS}, who introduced spherical designs in 1977,
proved that
\[
 N(2,2s)\ge(s+1)^2,\qquad N(2,2s+1)\ge(s+1)(s+2).
\]
In 2013, Bondarenko, Radchenko, and Viazovska \cite[Theorem~1]{BRV} proved the conjecture of
Korevaar and Meyers \cite{KM} on the order of growth of the
minimum cardinality. For each \(d\ge2\) there is a constant
\(C_d\) such that every integer \(N\ge C_dt^d\) occurs as the
cardinality of a spherical \(t\)-design on \(\mathbb S^d\).
In 2026, Xu and Xu
\cite[Theorem~1.1]{XX} proved that \(\sph\) admits a spherical
\(t\)-design with \(6q^2\) points for every integer \(q\ge3t\). In particular, \(N(2,t)\le54t^2\).

Prescribing the cardinality imposes a further constraint.
Adding points to a design changes the weight of every node
and can destroy exactness. The construction below fixes the
number of points at \((t+1)^2\) and varies their positions.

\subsection{Method of proof}

Put \(n=t+1\). The construction starts with \(n^2\) points
for which the quadrature error is small and the sampled
gradients control the Dirichlet norm. A gradient flow moves
these points on the sphere. The two estimates imply that the
vector of moment errors points outwards on the boundary of
a ball in polynomial space. Brouwer's fixed point theorem
then gives a single configuration at which all the moments
are exact.

To construct the initial set, decompose each polynomial into
Fourier modes in longitude. Adjusting the latitudes compensates
for rounding the number of points on each parallel to an
integer. A regular polygon of order \(k\) on a parallel
annihilates all modes whose orders are not multiples of \(k\).
Near the poles the small values of \(k\) leave too many modes
uncontrolled. There the construction replaces the innermost
parallels by orbits of a dihedral group.

The lower bound for the sampled gradients requires control of
cancellation between modes that agree on a polygon. The
rotations of successive polygons are chosen jointly. For
\(n\ge600\) a differential inequality on each block of
parallels yields boundary terms that cancel on summation.
For \(102\le n\le599\) a single matrix inequality for each
Fourier order treats all the regular parallels together.

\section{An exactness criterion}\label{sec:flow}

Fix \(n=t+1\ge2\) and write \(\nabla\) for the spherical gradient.
Equip the space
\[
 V=\left\{P\in\Pi_{n-1}:\int_{\sph}P\,\dd\sigma=0\right\}
\]
with the Dirichlet inner product
\[
 \langle P,Q\rangle_{\E}=\int_{\sph}\nabla P\cdot\nabla Q\,\dd\sigma,
 \qquad \E(P)^2=\langle P,P\rangle_{\E}.
\]
Only constants have zero Dirichlet energy, so \(\E\) is a norm
on \(V\). The Fourier expansions below use the complexification
of \(V\) with its Hermitian inner product.

For \(X\subset\sph\) with \(|X|=n^2\), put
\[
 L_X(P)=\sum_{x\in X}P(x)-n^2\int_{\sph}P\,\dd\sigma,\qquad
 S_X(P)^2=\frac1{n^2}\sum_{x\in X}|\nabla P(x)|^2 .
\]
Both expressions are unchanged on adding a constant to \(P\).

\begin{lemma}\label{lm:flow}
Suppose that \(|X|=n^2\) and that
\begin{equation}\label{eq:criterion}
 |L_X(P)|\le\frac{111}{125000}\,\E(P),\qquad
 S_X(P)^2\ge\frac1{1250}\,\E(P)^2
 \qquad(P\in\Pi_{n-1}).
\end{equation}
Then some diffeomorphism of \(\sph\) maps \(X\) onto a
spherical \((n-1)\)-design.
\end{lemma}

\begin{proof}
The addition formula gives the reproducing kernel of \(V\) as
\[
 K(x,y)=\sum_{\ell=1}^{n-1}\frac{2\ell+1}{\lambda_\ell}
         P_\ell(x\cdot y),\qquad \lambda_\ell=\ell(\ell+1),
\]
where \(P_\ell\) is the Legendre polynomial with \(P_\ell(1)=1\).
Along a unit speed great circle \(\gamma\) the squared dual norm of
\(P\mapsto(P\circ\gamma)''(0)\) is
\(\partial_s^2\partial_r^2 K(\gamma(s),\gamma(r))|_{s=r=0}\).
Since \(\gamma(s)\cdot\gamma(r)=\cos(s-r)\) and
\[
 \left.\frac{\dd^4}{\dd u^4}P_\ell(\cos u)\right|_{u=0}
      =\lambda_\ell(3\lambda_\ell-2)/8,
\]
this squared norm equals
\[
 \frac18\sum_{\ell=1}^{n-1}(2\ell+1)(3\lambda_\ell-2)
      =\frac{(n^2-1)(3n^2-4)}{16}.
\]
The Hessian is symmetric. Taking the supremum over unit
tangent directions therefore gives
\(\|\nabla^2 P\|_{\rm op}\le(\sqrt3/4)n^2<(7/16)n^2\)
whenever \(\E(P)=1\).

Let \(B\) be the closed unit ball of \(V\). For \(P\in B\)
denote by \(\Phi_s^P\) the flow of \(n^{-2}\nabla P\) and
set \(X_s(P)=\Phi_s^P(X)\). Compactness of \(\sph\) and
smoothness of the vector field give a global flow depending
continuously on \(P\), with inverse \(\Phi_{-s}^P\).

Fix \(P\in\partial B\), abbreviate \(X_s=X_s(P)\), and set
\(w(s)=S_{X_s}(P)^2\). Differentiating along the flow gives
\[
 \frac{\dd}{\dd s}L_{X_s}(P)=w(s),\qquad
 w'(s)=2n^{-4}\sum_{x\in X_s}\nabla^2P[\nabla P,\nabla P](x)
       \ge-\frac78 w(s).
\]
By \eqref{eq:criterion}, \(w(s)\ge e^{-7s/8}/1250\) for \(s\ge0\).
Integrating up to time \(6\) and using
\(e^{21/4}>e^5>\sum_{j=0}^6 5^j/j!>100\) yields
\begin{equation}\label{eq:outward}
 L_{X_6(P)}(P)
 \ge -\frac{111}{125000}+\frac{8}{7\cdot1250}(1-e^{-21/4})
 > -\frac{111}{125000}+\frac{8}{7\cdot1250}\frac{99}{100}
 =\frac{3}{175000}.
\end{equation}

Define \(F\colon B\to V\) by Riesz representation,
\[
 \langle F(P),Q\rangle_{\E}=L_{X_6(P)}(Q)\qquad(Q\in V).
\]
The map \(F\) is continuous and
\(\langle F(P),P\rangle_{\E}>0\) on \(\partial B\) by
\eqref{eq:outward}. If \(F\) had no zero, the continuous
self-map \(P\mapsto-F(P)/\E(F(P))\) of \(B\) would have a
fixed point \(P_0\) by Brouwer's theorem. This would give
\(P_0\in\partial B\) and
\(\langle F(P_0),P_0\rangle_{\E}=-\E(F(P_0))<0\).

Choose \(P_*\in B\) with \(F(P_*)=0\) and set \(Y=\Phi_6^{P_*}(X)\).
The flow is invertible, so \(|Y|=n^2\). For every \(Q\in\Pi_{n-1}\)
its mean-zero part \(Q_0=Q-\int_{\sph}Q\,\dd\sigma\) belongs to \(V\).
Consequently
\begin{equation}\label{eq:exact-final}
 \frac1{n^2}\sum_{y\in Y}Q(y)-\int_{\sph}Q\,\dd\sigma
   =\frac1{n^2}L_Y(Q_0)
   =\frac1{n^2}\langle F(P_*),Q_0\rangle_{\E}=0 .
 \qedhere
\end{equation}
\end{proof}

\begin{proposition}\label{prop:arrays}
For every integer \(n\ge102\) some set \(X\subset\sph\) of
\(n^2\) points satisfies~\eqref{eq:criterion}.
\end{proposition}

The computations in the proof of Proposition~\ref{prop:arrays}
concern the initial set \(X\). To express the two estimates in
matrix form, fix a Dirichlet orthonormal basis \((P_j)\) of \(V\)
and set
\[
 b_j=L_X(P_j),\qquad
 G_{ij}=\frac1{n^2}\sum_{x\in X}\nabla P_i(x)\cdot\nabla P_j(x).
\]
For \(P=\sum_j c_jP_j\) the error is \(b^{\mathsf T}c\) and
the sampled energy is \(c^{\mathsf T}Gc\). Thus
\eqref{eq:criterion} is equivalent to
\[
 \|b\|_2\le\frac{111}{125000}=.000888,\qquad
 G\succeq\frac1{1250}I=.0008I .
\]
Terminating decimals in the estimates denote rational numbers.
The bounds on truncation and roundoff in the following sections
give inequalities for \(b\) and \(G\). Lemma~\ref{lm:flow} converts these
inequalities into the simultaneous identities \eqref{eq:exact-final}.

\section{Quadrature near the poles}\label{sec:polar}

Fix \(n\ge102\). At either pole let \(\theta\) denote angular
distance from the pole and set \(r=n\sin(\theta/2)\). The cap
of radius \(r\) has \(\sigma\)-measure \(r^2/n^2\). This choice
of scale permits a common construction for all \(n\).

\subsection{A polar quadrature rule}
With \(q=n^{-2}\), the two coordinate maps are
\[
 Y_{\pm,n}(z)=(2\sqrt{q}\sqrt{1-q|z|^2}\,z,\ \pm(1-2q|z|^2)),
 \qquad z\in\R^2,\quad |z|\le54 .
\]
Let \(\omega_R\) be normalized arclength on the circle of radius
\(R\) in the plane. In order of increasing radius, take the masses \(k_1,\ldots,k_{43}\)
\[
\begin{gathered}
 4,5,10,12,17,18,23,24,29,31,35,37,41,44,48,49,54,56,60,63,66,\\
 69,73,74,80,81,85,87,92,94,98,100,104,106,111,\\
 112,117,119,123,125,129,132,136 .
\end{gathered}
\]
The radius \(R_j\) is \(10^{-12}\) times the \(j\)th entry of
the integer array \texttt{radii} in \texttt{verification/polar.py}.
Put \(\nu=\sum_{j=1}^{43}k_j\omega_{R_j}\).

\begin{lemma}\label{lm:cap}
For every integer \(n\ge102\) the planar set \(A_n\) defined below
has \(2973\) points of modulus less than \(54\). Its image at either
pole has minimum geodesic distance greater than \(1.84/n\).
For \(P\in\Pi_{n-1}\),
\begin{equation}\label{eq:claim}
 \left|\sum_{z\in A_n}P(Y_{\pm,n}(z))-
       \int P(Y_{\pm,n}(z))\,\dd\nu(z)\right|
   \le \delta_n\,\E(P),
 \qquad
 \delta_n=
 \begin{cases}
   .000145 & 102\le n\le24999,\\
   .000167 & n\ge25000 .
 \end{cases}
\end{equation}
\end{lemma}

\begin{proof}
The first \(1980\) points form the polar part of the initial
configuration. The other \(993\) form eight auxiliary polygons
whose phases separate their angular contributions from those
of the inner points at orders \(1\le |m|\le196\).

Let \(T_d\) be the Chebyshev polynomial of the first kind and set
\[
 v=20808q-1,\qquad
 p_i(v)=10^{-12}\sum_{d=0}^7 c_{di}T_d(v),\quad 0\le i<706 .
\]
The file \texttt{polar.py} also contains the \(8\times706\)
integer matrix \(c\). Base64 decoding followed by zlib
decompression gives its entries in row-major order as signed
64-bit little-endian integers. The program checks the SHA-256
digest of the decompressed array.

For each \(0\le i<349\) take the distinct images of
\((p_i(v),\sqrt3\,p_{349+i}(v))\) under the group generated by
rotation through \(2\pi/3\) and reflection in the first coordinate
axis. For \(36\le j\le43\) adjoin the regular \(k_j\)-gon of
radius \(p_{698+j-36}(v)\) with vertices at angles
\[
             \frac{2\pi a+\pi/2}{k_j},\qquad 0\le a<k_j .
\]
Their union with the orbits is \(A_n\). Each of the eight
polygonal radii differs from its \(R_j\) by less than \(0.002\).

\subsection{Geometry and separation}
On \([-1,1]\) the sine formula gives \(|T_d'|\le d^2\).
For every orbit representative the norm of its derivative with
respect to \(v\) is bounded by
\[
       2\cdot10^{-12}\sum_{d=1}^7 d^2\max_i|c_{di}|<0.046 .
\]
The same estimate holds for the eight radii. Divide \([-1,1]\)
into 128 equal intervals. Integer evaluation at each midpoint,
with rounding down to multiples of \(10^{-8}\), gives a rounded
representative whose distance from the exact one throughout
the interval is at most
\(\delta=0.046/128+2\cdot10^{-8}\).

These bounds and integer comparisons place every representative
in \(1<|z|<44\), \(0\le\arg z\le\pi/3\). Identities between
coefficient columns place exactly 38 representatives on the
boundary rays. For each of the others the rounded coordinates
\((a,\sqrt3 b)\) satisfy \(a>b>0\) and
\[
       \min(12 b^2,3(a-b)^2)>(1.022+2\delta)^2 .
\]
The two quantities in the minimum are the squared distances to
the reflections in the boundary rays. Integer comparisons give
the same lower bound for squared distances between distinct
rounded representatives. Folding the plane into this sector
preserves radii and cannot increase angular distances. Thus distinct
orbits are separated by more than \(1.022\). Within each orbit
the two rotations have displacement \(\sqrt3\,|z|\), and the
third reflection is at least as far away as the nearer side
reflection. For a representative on a boundary ray the orbit
consists of the three rotations alone. This gives
\(38\cdot3+311\cdot6=1980\) points with the stated separation.

The eight polygons contribute \(993\) further points. The least
radius exceeds \(45.09\) and successive radii differ by more
than \(1.19\). In the spherical metric scaled by \(n\),
the radial and transverse factors of \(Y_{\pm,n}\) are
\(2/\sqrt{1-qr^2}\) and \(2\sqrt{1-qr^2}\), respectively.
Between points on distinct auxiliary circles or on an auxiliary
circle and an inner orbit, the scaled distance is at least twice the radial gap. The image of the disk
\(r\le44\) is a geodesically convex cap, so the scaled separation
of the inner sites exceeds
\(2\sqrt{1-(44/102)^2}\cdot1.022>1.84\).
On each auxiliary polygon the scaled chord between adjacent
vertices is at least
\(4\cdot45\sqrt{1-(54/102)^2}\sin(\pi/136)>1.84\).

\subsection{Evaluation at integer parameters}
By reflection it suffices to treat the north pole. Write
\(z=\cos\theta\), \(h=\sin\theta\), and define
\[
 f_{\ell m}(z)=\sqrt{\frac{(\ell-m)!}{(\ell+m)!}}\,
                    P_\ell^m(z),\qquad 0\le m\le\ell ,
\]
with the Condon-Shortley convention. Put
\(F_{\ell m}=f_{\ell m}(z)e^{\ii m\phi}\) and
\(F_{\ell,-m}=(-1)^m\overline{F_{\ell m}}\).
Thus \(f_{\ell,-m}=(-1)^m f_{\ell m}\) at longitude zero.
Write \(F_\ell=(F_{\ell m})_{m=-\ell}^{\ell}\).
The addition formula gives \(\|F_\ell\|_2=1\), and the components
of \(\sqrt{2\ell+1}\,F_\ell\) form an orthonormal basis of
harmonics of degree \(\ell\) in \(L^2(\sigma)\).

The measure \(\mu_q=\sum_{z'\in A_n}\delta_{z'}-\nu\) has mass
zero and total variation at most \(5946\). Since the Laplace
eigenvalue at degree \(\ell\) is \(\ell(\ell+1)\), the squared
dual Dirichlet norm of the functional in \eqref{eq:claim} is
\begin{equation}\label{eq:dual}
 B(q)=\sum_{\ell=1}^{n-1}\frac{2\ell+1}{\ell(\ell+1)}
       \left\|\int F_\ell(Y_{+,n}(z'))\,\dd\mu_q(z')\right\|_2^2 .
\end{equation}

\paragraph{Recurrence for the spherical harmonics.}
At longitude zero the recurrence starts with \(f_{00}=1\).
With absent indices interpreted as zero, it reads
\[
 f_{\ell m}=a_{\ell m} z f_{\ell-1,m}
       +h(c_{\ell m}f_{\ell-1,m+1}-b_{\ell m}f_{\ell-1,m-1}),
\]
where
\[
 a_{\ell m}=\frac{\sqrt{\ell^2-m^2}}{\ell},\quad
 b_{\ell m}=\frac{\sqrt{(\ell+m)(\ell+m-1)}}{2\ell},\quad
 c_{\ell m}=\frac{\sqrt{(\ell-m)(\ell-m-1)}}{2\ell}.
\]
When \(m=0\) the terms of orders \(\pm1\) combine to give
\(2c_{\ell0}f_{\ell-1,1}\) inside the parentheses. To derive the
recurrence and bound its norm, consider the solid harmonics
\(H_{\ell m}(x)=|x|^\ell F_{\ell m}(x/|x|)\). They satisfy
\[
 \partial_3 H_{\ell m}=\ell a_{\ell m}H_{\ell-1,m},\qquad
 (\partial_1\pm\ii\partial_2)H_{\ell m}
 =\begin{cases}
  2\ell c_{\ell m}H_{\ell-1,m+1}&(+),\\
 -2\ell b_{\ell m}H_{\ell-1,m-1}&(-)
 \end{cases}
\]
by differentiation. Indeed, for \(m\ge0\) substitute
\[
 H_{\ell m}=(-1)^m\sqrt{\frac{(\ell-m)!}{(\ell+m)!}}\,
 (x_1+\ii x_2)^m |x|^{\ell-m} P_\ell^{(m)}(x_3/|x|)
\]
and use the Legendre equation differentiated \(m\) times.
Conjugation gives the other orders. Euler's identity for
homogeneous polynomials yields the recurrence. For the direction
\(e_3\) the matrix of directional differentiation divided by
\(\ell\) is diagonal with largest entry one. Rotations act
unitarily on harmonics of each degree. Hence the recurrence
on all signed orders has operator norm one in every direction.

\paragraph{Truncation in the angular variable.}
After each step project orthogonally onto \(|m|\le196\).
At all sites \(nh\le108\). At complex longitudes
\(\phi\pm0.9\ii\) the squared norm of the continued
vector is \(P_\ell(1+2h^2\sinh^2(0.9))\), by the addition formula.
The integral representation of the Legendre polynomial bounds it
by \(\exp(2\ell h\sinh(0.9))\). Therefore the norm discarded
from the exact vector at one step is at most
\[
 \sqrt2\,\exp(108\sinh(0.9)-197\cdot0.9)<3\cdot10^{-29}.
\]
Since the recurrence and the projection are contractions, the
discarded norms add in the accumulated error bound.

At order \(m\) an orbit contributes its size times
\(\cos(m\phi)\) as angular multiplier if \(3\mid m\), and zero
otherwise. The reference circles contribute only at order zero.
For each auxiliary polygon the sole positive multiple of \(k_j\)
below \(197\) is \(k_j\) itself, with multiplier \(\ii k_j\).
These eight orders are distinct. Their imaginary contributions
are orthogonal over \(\R\) to the real orbit sums. Thus the
squared norm is the sum of the corresponding squares, with a
factor of two for the nonzero orders.

\paragraph{Roundoff in the harmonic expansion.}
All evaluations in this step, including the 49 interpolation
samples, have \(n\le24999\). Use IEEE binary64 arithmetic with
rounding to nearest, \(u=2^{-53}\), and correctly rounded
division and square root. Allow an absolute error of \(10^{-300}\)
per operation for subnormal results.

First form the exact orbit sums at the computed planar
representatives, retaining the prescribed multiplicities.
For a representative on a boundary ray, count all six images
with half weight, preserving the mass of the orbit.
Every input integer to the coordinate calculation is exactly
representable. The argument \(v\) has absolute error at most \(5u\).
The three-term Chebyshev recurrence up to degree seven has absolute
error below \(1000u\) per value. Indeed its local errors against the
exact argument are bounded by \(20u\) when the computed entries have
modulus at most \(1.001\). The error at step \(j\) propagates with
coefficients \(U_s(v)\) of modulus at most \(s+1\), by the sine
formula for Chebyshev polynomials of the second kind. Summing these
bounds also verifies the assumed entry bound by induction.
The nonconstant coefficients in each column have sum of absolute
values less than \(0.01\) after scaling. The constant terms are
bounded by 54. Each coordinate uses at most seven products and
additions followed by scaling and, where required, multiplication
by \(\sqrt3\). Thus the Euclidean error is below \(10^{-12}\)
per planar position. The same holds for a point on a reference
circle. The radial differential of \(Y_{\pm,n}\) is at most \(2.5/n\)
on these small segments. The dual Dirichlet norm of evaluation
of a directional derivative in any unit tangent direction is
\(\sqrt{(n^2-1)/2}\), by rotational symmetry and the addition
formula applied to gradients. Hence the cost of this comparison in
the norm of the functional is at most \(5946\cdot3\cdot10^{-12}\).

Next compare the recurrence with exact evaluation at the
computed representatives. The
computed radius has relative error at most \(3u\), and its quotient
by \(n\) has relative error at most \(5u\). Its exact value after
division by \(n\) is at most \(0.53\). The formulas \(1-2(r/n)^2\)
and \(2(r/n)\sqrt{1-(r/n)^2}\) therefore give absolute errors
below \(9u,12u\), respectively. The three recurrence coefficients
have relative errors below \(3u\) when nonzero, since the integer
products under their square roots are exact. In the expression
\(z(af)+h(cf_+-bf_-)\), the accumulated absolute error in each
matrix entry is at most \(20u\). For example the transverse terms
use at most four rounded operations after forming their coefficients,
in addition to the input errors \(12u\) and \(3u\).
At order zero use the two identical signed contributions with the
same rounding, since doubling is exact. On signed orders the error
matrix has at most three entries in each row and column.
Its operator norm is at most \(60u\), by the row and column sum
bounds. Contraction and the cutoff estimate give a vector error
at degree \(\ell\) bounded by
\[
 (1+60u)^\ell-1+4\ell\cdot10^{-29}<65u\ell .
\]

The two coordinates of the unit complex phase have errors at most
\(5u\) each. Repeated complex multiplication by this phase costs
less than \(16u\) in norm per step, by adding the error in the phase
and the two product errors and one addition error per component.
For at most 196 steps the resulting error is below \(3300u\).
The summation for each real component uses at most 400 terms
with a path length below 420 operations, including the final
vector reduction. Its error is bounded by \(430u\) times the
sum of absolute terms. By the vector triangle inequality the
Euclidean norm of these absolute sums over the angular orders is
bounded by the sum of the individual vector norms. Including
the imaginary polygon contributions before projection gives
an additional vector error below \(5000u\) per unit mass.
Summing over the masses in the weighted norm of \eqref{eq:dual}
gives a bound of
\[
 5946\,u(65n+5000\cdot5).
\]
This estimate uses
\(\sum_{\ell<n,\ \ell>0}(2\ell+1)\ell/(\ell+1)<n^2\)
and \(\sum_{\ell<n,\ \ell>0}(2\ell+1)/(\ell(\ell+1))<25\).
The remaining positive summation, divisions, square root and
rescaling involve fewer than \(30000\) rounded operations per
path. Their relative error is below \(10^{-11}\) apart from
the absolute underflow allowance. Including coordinate errors
and angular truncation gives a total error at most
\(2\cdot10^{-6}\) in \(\sqrt{B(q)}\).

\paragraph{Bounds at the sampling nodes.}
Let \(b_n\) denote the output of \texttt{One} in units of
\(10^{-6}\). The error bound gives
\[
                 |10^6\sqrt{B(n^{-2})}-b_n|\le 2 .
\]
The test \(b_n<140.36\) for \(102\le n\le3299\) therefore implies
\(\sqrt{B(n^{-2})}<142.36\cdot10^{-6}<.000145\).
At the \(49\) integers in \(\mathcal N=\texttt{nlist}\) the
tests give \(140.35<b_n<141.63\). These values determine
bounds for all \(n\ge3300\) by interpolation and extrapolation.

\subsection{Uniform bounds for the squared error}
Index the atoms and the uniform circles of \(\mu_q\) by fixed
labels, including the angular variable on each circle. Their
positions are polynomial in \(q\). For complex \(q\) take all
dot products bilinearly. For positions \(z=z(q)\), \(w=w(q)\)
put
\[
 D=|z(0)-w(0)|,\quad X=2D,\qquad
 L=z\sqrt{1-q\,w\cdot w}-w\sqrt{1-q\,z\cdot z},\qquad U=L\cdot L .
\]
For physical \(q\), \(U=(1-Y_{+,n}(z)\cdot Y_{+,n}(w))/(2q)\).
The addition formula and the zero total mass show that \(B(q)\)
equals the double integral over these labels of
\begin{equation}\label{eq:kernel}
 \mathcal K(q,U)=\sum_{k\ge1}
    \frac{(-U)^k}{k(k!)^2}\prod_{j=1}^k(1-j^2q).
\end{equation}
Indeed, expand \(P_\ell(1-2qU)-1\) about one. In the coefficient
of \((-U)^k/(k!)^2\) use
\[
 \frac{(2\ell+1)(\ell+k)!}{\ell(\ell+1)(\ell-k)!}
 =\frac{D_k(\ell+1)-D_k(\ell)}{k},\qquad
 D_k(s)=\prod_{j=1}^k(s^2-j^2)
\]
and sum from \(k\) to \(n-1\). For \(q=n^{-2}\) the factor
with \(j=n\) terminates the series. Its integral defines the
analytic continuation of \(B\) near \(q=0\).

\paragraph{A disk bound.}
Put \(\rho=2\cdot10^{-6}\). For \(|q|\le\rho\) the change in each
position from its value at zero is less than \(0.002\), since
\[
 2\cdot10^{-12}\sum_{d=1}^7 \max_i |c_{di}|
              (T_d(1+20808\rho)-1)<0.002 .
\]
The Taylor coefficients of \(T_d\) at one are nonnegative, as follows
by differentiating its differential equation. The planar norms
are still bounded by 54, using the already verified radii at \(q=0\)
and \(R_{43}<53.9\). All square roots take value one at zero.
Their real parts exceed \(0.997\). With \(r_0=54^2\rho\),
\[
 |L-(z-w)|\le r_0
      \left(\frac1{1+0.997}+\frac1{0.997}\right)|z-w|
       <0.0091|z-w|.
\]
To obtain this estimate, extract the common square root multiplying
\(z-w\), then use \(|z\cdot z-w\cdot w|\le108|z-w|\).
In particular \(|U|\le110^2\) on the disk, and the series converges
normally there since \(110^2\rho<1\).

If \(D<3\), then \(|L|<3.04\) and the series has modulus less
than 1000. For \(k\le10\) bound the products by
\((1+100\rho)^k\) and use
\(\sum_{k\ge0}a^{2k}/(k!)^2\le e^{2a}\).
The ratios of successive majorants after term ten are below \(0.08\).

For \(D\ge3\), one has
\[
 \frac{|L-(z(0)-w(0))|}{D}
 \le0.0091(1+0.004/3)+0.004/3<0.0105 .
\]
Consequently \(\eta=D^2/U\) satisfies \(|\eta-1|<0.022\).
For fixed \(\eta\) write \(f(x)=\mathcal K(q,x^2/(4\eta))\)
and \(W=1+xf'(x)/2\). Comparison of consecutive series coefficients
gives
\[
 (\eta-qx^2/4)(W''+W'/x)-qxW'+(1-q)W=0,
 \qquad W(0)=1,\quad W'(0)=0.
\]
On \(0\le x\le X\le216\), \(|\eta-qx^2/4|>0.95\). If
\(V=(|W|^2+|W'|^2)^{1/2}\), the term \(-W\) in \(W''\)
cancels the contribution from differentiating \(|W|^2\).
Dropping the nonpositive contribution of \(-W'/x\) and using
\(2|WW'|\le V^2\) gives
\[
 \frac{V'}V\le
 \frac{(0.022+\rho+\rho x^2/4)/2+\rho x}{0.95}.
\]
Integration up to \(216\) gives an upper bound less than four
for \(\log V\). Hence \(V<55\) and \(|W(x)-1|\le55x\).
Integrating \(f'(x)=2(W(x)-1)/x\) yields
\(|f(X)|\le2\cdot216\cdot55<25000\) in the second case as well.

\paragraph{Interpolation and extrapolation.}
Set \(a=24999^{-2}\), \(b=3300^{-2}\) and
\(M_B=5946^2\cdot25000\). By the total variation bound,
\(|B(q)|\le M_B\) on \(|q|\le\rho\).
Under the substitution \(q=b(2+z+z^{-1})/4\), the annulus
\(1/84\le |z|\le84\) lies over this disk, since
\(b(2+84+1/84)/4<\rho\). The Laurent coefficients at opposite
indices agree by the symmetry \(z\mapsto z^{-1}\).
Truncating to \(|j|\le11\) and pairing \(z^j\) with \(z^{-j}\)
gives a real polynomial \(p(q)\) of degree at most eleven.
On \(|z|=1\), Cauchy's coefficient estimate gives
\[
 \|B-p\|_{L^\infty[0,b]}
 \le \frac{2M_B\,84^{-12}}{1-84^{-1}}<15\cdot10^{-12}
 =:\varepsilon .
\]

Let \(q(s)=(a+b+(b-a)\cos s)/2\), \(0\le s\le\pi\).
The values \(q(s)=n^{-2}\) for \(n\in\mathcal N\) include
the endpoints and give consecutive gaps in \(s\) below \(.071\).
Indeed, for each consecutive pair of cosines \(x,y\), rational
comparison gives
\[
 xy+\sqrt{(1-x^2)(1-y^2)}>1-d^2/2+d^4/24,\qquad d=.071.
\]
Write \(c=19900\cdot10^{-12}\) and \(g(s)=p(q(s))-c\).
The computed norms and the rounding allowance give
\(138.35\cdot10^{-6}\le\sqrt{B(q(s))}\le143.63\cdot10^{-6}\)
at the nodes. Thus \(|B(q(s))-c|<760\cdot10^{-12}\) there
and \(|g(s)|<775\cdot10^{-12}\).

By Bernstein's inequality for trigonometric polynomials,
\(\|g''\|_\infty\le11^2\|g\|_\infty\). Here \(g\) is even
and \(2\pi\)-periodic, so either norm can be taken on \([0,\pi]\).
Linear interpolation between consecutive nodes has error at most
\(.071^2\|g''\|_\infty/8\). It follows that
\[
 \|p-c\|_{L^\infty[a,b]}=\|g\|_\infty
 \le \frac{775\cdot10^{-12}}{1-11^2(.071)^2/8}=:L.
\]
On \([0,a]\) the Chebyshev extremal property gives
\[
 \|p-c\|_{L^\infty[0,a]}
     \le T_{11}\left(\frac{a+b}{b-a}\right)L <9.31L .
\]
Indeed, map \([a,b]\) to \([-1,1]\). If a real polynomial of
degree at most eleven bounded by one there exceeded \(T_{11}\)
in modulus at an exterior point, multiplication by a scalar of
modulus less than one would make the two values equal. The
difference would have a zero between each pair of consecutive
extrema of \(T_{11}\) as well as the exterior zero. The factor
\(9.31\) follows by the Chebyshev recurrence at the displayed
rational argument. Combining the bounds gives
\[
 \max_{[a,b]} B\le c+\varepsilon+L <(.000145)^2,\qquad
 \max_{[0,a]} B\le c+\varepsilon+9.31L <(.000167)^2 .
\]
Together with the direct checks through \(n=3299\), these
inequalities give \eqref{eq:claim}.
\end{proof}

\section{Quadrature on the regular latitudes}\label{sec:regular}
Each regular parallel carries a regular polygon. A polygon of \(K\) vertices assigns mass \(K\) to the
longitude average and retains exactly those nonzero angular
orders divisible by \(K\). The two contributions to the error
are orthogonal in the dual of the Dirichlet space \(V\).

\subsection{The signed polar reference measure}\label{sec:reference}
Denote the longitude average of \(P\) by \(\overline P\).
At each pole let \(\lambda(r)\) be normalized arclength on the
parallel at angular distance \(2\arcsin(r/n)\) from that pole.
For \(36\le j\le43\) put \(S_j=p_{698+j-36}(v)\). The signed
reference measure for the inner orbits is
\[
 T=\sum_{j=1}^{43}k_j\lambda(R_j)-
                  \sum_{j=36}^{43}k_j\lambda(S_j).
\]

The measure \(T\) has mass \(1980\). Replacing it by the inner
orbits changes the sum by at most
\((\delta_n+5\cdot10^{-7})\E(P)\).
Indeed, removing the eight polygons together with their
uniform parallels preserves the zeroth order in \eqref{eq:dual}.
Through order \(196\) this removes only the imaginary components,
orthogonal to the orbit sums. For \(|m|\ge197\) the inequality
\(n\sin\theta\le108\) at every site and reference circle gives
\(\operatorname{arctanh}d-d>.372\) and a prefactor below one
in \eqref{eq:ang1} below. The norm of this tail for a measure
of total variation at most \(5946\) is bounded by
\[
                 2\cdot5946\sum_{m\ge197}\frac{e^{-.372m}}m
                    <10^{-25}.
\]
Together with Lemma~\ref{lm:cap} this bounds the polar contribution
to \(|L_X(P)|\) at both ends by \(.000291\,\E(P)\) for
\(102\le n\le24999\) and by \(.000335\,\E(P)\) for \(n\ge25000\).

\subsection{Decay of the angular coefficients}
Let \(s=\sin\theta>0\), \(c=|\cos\theta|\). For
\(m\ge112\) and \(ns\le.83m\), put
\[
 d=\sqrt{1-(ns/m)^2},\qquad
 W(m,d)=\frac{1.06}{\sqrt{2\pi}\,d}
               \exp[-m(\operatorname{arctanh}d-d)] .
\]
If \(P_m\) is the order \(m\) component, then
\begin{equation}\label{eq:ang1}
       m|P_m(\theta,0)|\le W(m,d)\,\E(P_m).
\end{equation}
Conjugation gives the estimate at order \(-m\). For \(m\ge n\)
both sides vanish. For \(m\le\ell<n\), write
\(\eta=m/\ell\), \(w=\sqrt{\eta^2-s^2}\), \(H=\ell w\)
and \(b=H/m>.557\).
The modulus of \(f_{\ell m}\) is
\[
 \frac{\sqrt{(\ell+m)!(\ell-m)!}}{\ell!}
  \left|[u^m]\left(c+\frac{s}{2}(u-u^{-1})\right)^\ell\right|.
\]
To verify this identity, consider the \(\ell\)-th power of
\(x_3+((x_1+\ii x_2)u-(x_1-\ii x_2)u^{-1})/2\).
The coefficient vector of the linear form has bilinear square
zero. Each Laurent coefficient is therefore harmonic, and the
exponent of \(u\) gives its angular order. The leading term
\(\binom{\ell}{m}(s/2)^m\) at the north pole fixes the
normalization by comparison with \(P_\ell^{(m)}(1)\).

For \(\ell>m\) use Cauchy's coefficient formula on the circle of
radius \(e^a=(\eta c+w)/(s(1-\eta))\).
Writing \(D=c+s\sinh a=1/(c-w)\), the squared modulus of
the linear form at argument \(y\) is
\[
 D^2-2wD(1-\cos y)-s^2(1-\cos y)^2 .
\]
Thus the coefficient is at most \(D^\ell e^{-ma}J(H(c-w))\),
where \(J(x)=\pi^{-1}\int_0^\pi e^{-x(1-\cos y)}\,\dd y\).
Using \(1-\cos y\ge2y^2/\pi^2\) gives
\(\sqrt{2\pi x}J(x)\le\pi/2\).
For \(x\ge18\) the right side improves to \(1.015\). Substitute
\(u=\sqrt2\sin(y/2)\), use
\((1-u^2/2)^{-1/2}\le1+u^2/2\) up to one, and bound the rest of
the original average by \(e^{-x}\). The resulting upper bound is
\(1+1/(4x)+\sqrt{2\pi x}e^{-x}\).

Stirling's inequalities with logarithmic error between zero and
\(1/(12k)\) for \(k!\) give the exponential factor
\[
 \Phi=\ell\log D-ma+
 \frac{\ell}{2}\big[(1+\eta)\log(1+\eta)
                    +(1-\eta)\log(1-\eta)\big]
 =-\int_s^\eta\frac{\sqrt{m^2-\ell^2v^2}}{v\sqrt{1-v^2}}\,\dd v .
\]
The identity follows by differentiation in \(s\) and evaluation at
\(s=\eta\). Using \(1/\sqrt{1-v^2}\ge1+v^2/2\) gives
\[
 \Phi\le\Psi(\ell)-H^3/(6\ell^2),\qquad
 \Psi(\ell)=H-m\operatorname{arcosh}(m/(\ell s)).
\]
Here \(H^3/(6\ell^2)>.0288m\eta^2\).
Combining the remaining factors, using
\((c-w)^{-1}=(c+w)/(1-\eta^2)\), bounds the ratio of
\(|f_{\ell m}|\) to \(e^{\Psi(\ell)}/\sqrt{2\pi H}\) by
\[
 \sqrt{2\pi x}J(x)\exp\!\left[
   \tfrac14\log\frac{1+\eta}{1-\eta}
   +\frac1{24(\ell+m)}+\frac1{24(\ell-m)}
   -.0288m\eta^2\right],\qquad x=H(c-w).
\]
When \(\eta\le.7\), \(x\ge H(1-\eta)>18\), the logarithmic
term is bounded by \(.62\eta\), and the two factorial errors
sum to less than \(.0011\). Maximizing \(.62\eta-3.22\eta^2\)
gives a ratio below \(1.06\). For \(\eta\ge.7\) the factorial
errors sum to less than \(.042\). On the intervals
\([.7,.8]\), \([.8,.9]\), \([.9,1)\) the logarithmic term is
bounded by \(.55,.737,\log(2m+1)/4\), respectively.
Substitution of the left endpoints in the negative term and
\(\pi/2\) for the integral factor gives the same bound. On
the last interval the resulting expression decreases with
\(m\ge112\). For \(\ell=m\) use
\(|f_{mm}|\le s^m\) and the limit \(\Phi=m\log s\).
The ratio is at most \(\sqrt{2\pi m}\exp(-.0288m)<1.06\).

Since \(\Psi'(\ell)=H/\ell\) and \(H\ge md\) up to \(n\),
\(\Psi(\ell)\le\Psi(n)+md\log(\ell/n)\).
Monotonicity and integration bound the sum of
\((2/\ell)(\ell/n)^{2md}\) over \(1\le\ell<n\) by \(1/(md)\).
Since \(\Psi(n)=-m(\operatorname{arctanh}d-d)\), substitution
into the squared dual norm for order \(m\) gives \eqref{eq:ang1}.

\paragraph{Summation over the rows.}
Assume \(K\ge112\) and \(ns\le.83K\) whenever a row has
population \(K<n\). The grids with \(n\le24999\) have fewer
than \(40000\) rows. At every multiple \(m\ge2K\),
\(ns/m\le.415\), so \(W(m,d)\le e^{-.61m}\).
Since \(K/m\le1\), the contribution of these multiples and
their negatives is at most
\[
     \frac{80000e^{-.61\cdot224}}{1-e^{-.61}}\,
     \E(P-\overline P)\le10^{-45}\E(P-\overline P).
\]
For \(n\ge25000\) the corresponding sum is estimated by depth
in Section~\ref{sec:large}. For the first multiples, apply the
triangle inequality to rows of equal population and
Cauchy-Schwarz across distinct orders. When the rows in one
hemisphere are reflected in the other, the resulting bound is
\begin{equation}\label{eq:angularsum}
 \left[8\sum_{K<n}\left(\sum_{i:K_i=K} W(K,d_i)\right)^2\right]^{1/2}
\end{equation}
times \(\E(P-\overline P)\). Here the inner sum ranges over
one hemisphere, with an equatorial row counted in both.
The same estimate holds with a common majorant for each
reflected pair of equal population.

\subsection{Angular tails of the gradient}\label{sec:tails}
On a row of \(K_i\) points at colatitude \(\theta'_i\), let
\(V_{im}\) denote the Fourier coefficients of the two components
of \(\nabla P\) in the rotating orthonormal frame. Only
\(|m|<n\) occur. If the vertices have longitudes
\(\phi_i+2\pi j/K_i\), the discrete Parseval identity gives the row's
contribution to \(S_X(P)^2\) as
\[
  \frac{K_i}{n^2}\sum_{\alpha\bmod K_i}
   \left|\sum_{m\equiv\alpha\bmod K_i} e^{\ii m\phi_i}V_{im}\right|^2 .
\]

\paragraph{Reduction to pairs.}
On row \(i\) put \(k=K_i\) and \(U=n\sin\theta'_i\).
Suppose that \(k\ge112\), that \(.6<U/k\le.83\) whenever \(k<n\), and that
\[
 \left(2\sum_{i:K_i<n} W_i^2\right)^{1/2}<.00045,\qquad
 W_i=W(k,\sqrt{1-(U/k)^2}).
\]
Here the sum runs over both hemispheres. The displayed norm is
controlled by grouping equal populations as in
\eqref{eq:angularsum}. For \(\E(P)=1\), deletion of
\(|m|\ge k\) on each row changes both the sampled gradient
and the continuous gradient along the parallels by less than
\(.00021\) in their respective weighted norms. Each residue
class then contains at most two orders. The proof below treats
the finite grids. The summation for \(n\ge25000\) appears in
Section~\ref{sec:large}.

Estimate \eqref{eq:ang1} holds for \(m\ge111\), \(U/m\le.84\),
with \(1.5\) in place of \(1.06\). In its proof use
\(d>.5425,\ d^3/6>.0265\), so \(x>18\) for \(\eta\le.7\).
On this first interval the logarithmic quadratic is bounded
by \(.62^2/(4\cdot.0265\cdot111)\).
On the other three intervals the same endpoint estimates with
\(.0265\) instead of \(.0288\) give ratios below one. At
\(\ell=m\) use
\(\sqrt{2\pi\cdot111}\exp(-.0265\cdot111)<1.4\).

At \(m=k-1\), \(U/m\le.83\cdot112/111<.84\).
The enlarged right hand coefficient there is at most
\(4.4W_i\). Indeed the absolute logarithmic derivative of
\(W(x,\sqrt{1-(U/x)^2})\) on \([k-1,k]\) equals
\[
 \operatorname{arcosh}(x/U)
   +\frac{(U/x)^2}{x(1-(U/x)^2)}<1.13 .
\]
Use \(1.5e^{1.13}/1.06<4.4\) and monotonicity at all higher
orders.

Write \(G=x\times\nabla P\) in the unitary coordinates
\(G_3,(G_1\pm\ii G_2)/\sqrt2\). Passage to the rotating frame
shifts the orders of the last two components by one in opposite directions and
applies a unitary matrix constant along the parallel.
The normal component vanishes.
Thus the gradient orders with \(|m|\ge k\) use only Cartesian
orders \(|m'|\ge k-1\), with no repeated input components.
Since \(\sum_j\E(G_j)^2\le n^2\E(P)^2\), the continuous
parallel tail has squared norm on one row at most
\(k(4.4W_i/(k-1))^2\), including the mass \(k/n^2\).

For the sampled norm separate the two ranges
\(k\le m<2k\) and \(-2k<m\le-k\). Within either range
the distinct orders remain orthogonal on the polygon.
Combining the signs costs at most \(\sqrt2\) in norm.
Hence the bound for these samples over all rows is at most
\[
       .00045\cdot4.4\,\sqrt{112}/111 <.00019 .
\]
For \(|m|\ge2k\) the Cartesian orders satisfy
\(|m'|\ge223\) and \(U/|m'|\le .417\), so the exponential
factor is at most \(e^{-.61|m'|}\). Since
\(\sqrt k/|m'|\le1\), summation over both signs, three
components and at most \(40000\) rows gives a further
contribution below \(10^{-45}\).

\subsection{The latitude grid and a weighted sampling inequality}\label{sec:grid}
For \(1251\le n\le24999\) let \(M\) be the integer specified
by \texttt{setup} in the four-row construction. For \(n\ge25000\)
take \(M\) nearest to \(\sqrt{\pi/2}\,n\). In both cases
\[
  1.2523<M/n<1.25343,\quad M\ge1566,\quad
  h=\pi/M,\quad 2.5063<nh<2.509 ,
\]
where \(h\) is the angular mesh. At the grid point \(ih\),
\(1\le i<M\), call \(j=\min(i,M-i)\) its depth. The quadrature
weights
\[
 w_i=\frac{2\sin(ih)}M\sum_{\substack{1\le r<M\\r\ {\rm odd}}}
                         \frac{\sin(rih)}r
\]
integrate polynomials of degree at most \(M-2\) in \(\cos\theta\)
against \(\sin\theta\,\dd\theta/2\). Indeed, multiplication by
\(\sin\theta\) gives a sine polynomial of degree at most \(M-1\).
Discrete sine orthogonality recovers its coefficients, and each
odd mode integrates to \(2/r\).

Put \(f(x)=n^2h\sin(xh)/2\). Summing the omitted odd orders gives
\[
 n^2 w_i=f(i)+(-1)^{i+1}\frac{n^2}{M^2}
 \int_0^\infty
 \frac{e^{-y}b_i(y)}{1+\sinh^2(y/M)/\sin^2(ih)}\,\dd y ,
\]
where \(b_i(y)=\cosh(y/M)\) for even \(M\), and \(\cos(ih)\)
for odd \(M\). To see this, use the odd sine series for \(\pi/4\)
on \((0,\pi)\), integrate \(e^{-rx}\) for \(1/r\), and take the
imaginary part of \(e^{r_0(-x+\ii ih)}/(1-e^{2(-x+\ii ih)})\)
with \(r_0\) the first odd index at least \(M\). The geometric
partial sums have an integrable bound for each fixed angle.
Set \(y=Mx\). In particular \(|n^2 w_i-f(i)|\le
n^2/(M^2-1)<.64\).

\paragraph{Interpolation of the derivative.}
Write \(\operatorname{sinc}(x)=\sin(x)/x\), continued at zero, and put
\[
\begin{gathered}
 F(u)=\frac{\sin((\pi-.313)u)}{\pi u}
      \prod_{\alpha\in\{.102,.083,.070,.058\}}\operatorname{sinc}(\alpha u),
 \\
 F_i(u)=\sum_{\ell\in\mathbb Z}
       [F(u-i-2M\ell)-F(u+i-2M\ell)].
\end{gathered}
\]
With the convention \(e^{-\ii u\xi}\), the transform of \(F\)
is the convolution of the indicator of
\([-\pi+.313,\pi-.313]\) with the four uniform probability
densities on \([-\alpha,\alpha]\). It is supported in
\([-\pi,\pi]\) and equals one for
\(|\xi|\le\pi-.626\), where \(\pi-.626>2.509\).
Consequently \(g(\theta)=\overline P'(\theta)\) satisfies
\[
                  g(hu)=\sum_{i=1}^{M-1}g(hi)F_i(u).
\]
Indeed, for \(|\lambda|\le(n-1)h\), the one-periodic function
\(\sum_{p\in\mathbb Z}e^{\ii\lambda(p-u)}F(u-p)\) has Fourier
coefficients \(\widehat F(\lambda+2\pi k)\), hence is identically
one. Apply this identity to each mode of \(g(hu)\) and group
the samples by oddness and \(2M\)-periodicity.

Write \(Q_d=\int_0^1 F(d+s)\,\dd s=Q_{-d-1}\) and let \(D_d\)
be an even upper bound on
\(\sup_{|s|\le.081}|F'(d+s)|\). The required bounds are
\[
             \sum_{d\in\mathbb Z}|Q_d|<1.81,\qquad
             \sum_{d\in\mathbb Z}D_d<5.17 .
\]
For \(|u|\ge58\)
the bounds for \(|F|,|F'|\) are \(9300|u|^{-5}\) and
\(3.3\cdot9300|u|^{-5}\) by the product formula.
For offsets \(|d|\ge L\ge60\) the sum of the corresponding
suprema with \(|s|\le1\) is at most \(4650/(L-2)^4\)
and \(3.3\) times that quantity, respectively.

\paragraph{Evaluation of the kernel.}
Machin's formula with 210 terms per series at integer scale
\(10^{240}\) has error below \(10^{-230}\).
After reduction to \([-\pi,\pi]\) at scale \(10^{60}\),
the sine and cosine series through degree 90 and the derivative
recursions give the Taylor series for \(\sin(\alpha(d+s))\).
Divide by \(\alpha(d+s)\), cancelling the zero when \(d=0\).
The resulting errors in the coefficients through order 28 of
\(F(d+s)\) are below \(10^{-40}\) before binary conversion.
Indeed angle errors are below \(10^{-55}\), series division
uses \(1/\alpha<18\) and at most 30 additions of errors since
\(1/|d|\le1\) for nonzero \(d\). The sum of the absolute Taylor
coefficients for each sinc is at most \(e^\alpha\) by its
integral representation. This also bounds propagation through
the four further products, with each integer division costing
at most \(10^{-60}\).

The spectral description gives
\(|F^{(l)}(x)|\le\pi^l/(l+1)\) for real \(x\).
Integrate the Taylor polynomial to compute \(Q_d\), with omitted
part at most \(\pi^{29}/30!<10^{-18}\). For \(D_d\) sum the
absolute derivative terms at radius \(.081\). One may add
\(4\cdot10^{-14}\) per entry for truncation and arithmetic
(the program adds \(10^{-13}\) per pair). Indeed the derivative
majorant is at most \(\pi e^{.081\pi}/2\) and the first omitted
term is bounded by \(\pi^{29}(.081)^{28}/28!\).
The entries \(Q_d\) incur absolute errors below \(10^{-13}\)
by the operation count and \(\sum_{l\ge0}\pi^l/(l+1)!<8\).
The first 940 entries, including their reflections, give sums
below \(1.808,5.161\), respectively. The tail estimates above
give the asserted bounds.

\paragraph{Weights near a pole.}
For \(1\le j\le128\) put \(L=\pi j\) and \(x=L/M<.257\).
Differentiating the odd sine sum, summing the cosines and
integrating back gives
\[
 n^2w_j=(n/M)^2 L\operatorname{sinc}x
 \int_0^L\operatorname{sinc}u\,G(u/M)\,\dd u,\qquad
 G(v)=\frac{1}{\operatorname{sinc}v}
 \begin{cases}1&M\text{ even},\\ \cos v&M\text{ odd}.\end{cases}
\]
For odd \(M\) the additional cosine term integrates to zero.

The constant term gives \(\operatorname{Si}(L)\).
For the other terms use the rational Taylor series of \(G\)
through degree 18. On \(|v|=1\) one has
\(|\operatorname{sinc}v|\ge 2-\sinh 1>.82\).
Cauchy's estimate thus bounds the remainder by \(5|v|^{20}\)
on \(|v|\le.257\), costing at most \(5x^{20}/20\) in the
integral. The sinc prefactor uses the same degree. The quantities
multiplying the coefficients of \(v^{2d}\) are \(x^{2d}I_d\),
where integration by parts gives
\[
 I_d=L^{-2d}\int_0^L u^{2d-1}\sin u\,\dd u
 =-\frac{(-1)^j}L-\frac{(2d-1)(2d-2)}{L^2}I_{d-1},\quad d\ge1 ,
\]
the last term being omitted for \(d=1\).

\paragraph{A weighted trace inequality.}
Every sine polynomial or cosine polynomial \(g\) of degree
at most \(n-1\) on \([0,\pi]\) satisfies
\begin{equation}\label{eq:trace-lift}
 \sum_{i=1}^{M-1}\frac{f(i)}{n^2}|g(ih)|^2
            \le 1.09\int_0^\pi |g(\theta)|^2
                                    \frac{\sin\theta}{2}\,\dd\theta .
\end{equation}
The integral minus the grid sum on
\(\cos(r\theta)\), \(0\le r\le2n-2\), is zero for odd \(r\),
and for even \(r\) it is
\[
      2\int_0^\infty
            \frac{\sinh v\,\cosh(rv)}{e^{2Mv}-1}\,\dd v .
\]
Indeed the Fourier coefficients of \((\pi/2)|\sin\theta|\)
are \(1/(1-r^2)\) for even \(r\), and zero otherwise.
The \(2M\)-point trapezoidal sum adds their translates by
nonzero multiples of \(2M\). Integrate
\(e^{-av}\sinh v\) for \(a>1\) and sum the geometric series.
Apply this formula to the even trigonometric polynomial
\(g(z)\overline{g(\bar z)}\). The average at \(z=\ii v,\pi+\ii v\)
is half the sum of the two squared moduli for cosine polynomials,
and its negative for sine polynomials. This proves the upper
bound with constant one in the cosine case.

For the sine case \(g(\theta)e^{\ii\phi}\) is an order-one
spherical polynomial. With the integral norm in
\eqref{eq:trace-lift}, the squared evaluation norm at either
complex point is
\[
 n^2\sum_{b=1}^{n-1}
 \frac{\binom{2b}{b-1}\sinh^{2b}v}{4^b b!(b+1)!}
                 \prod_{r=1}^{b}(n^2-r^2).
\]
In fact it is the order-one Fourier coefficient of the addition
kernel at the paired colatitudes \(\ii v,-\ii v\).
Write the argument of \(P_\ell\) as
\(1+2\cos^2(\phi/2)\sinh^2v\), expand by Rodrigues' formula
and use
\[
 \sum_{\ell=b}^{n-1}(2\ell+1)\frac{(\ell+b)!}{(\ell-b)!}
       =\frac{n^2}{b+1}\prod_{r=1}^b(n^2-r^2)
\]
by telescoping.
Expand the integral denominator as a geometric series and use
the beta integral
\[
 \int_0^\infty e^{-2lMv}\sinh^{2b+1}v\,\dd v
   =\frac{(2b+1)!}{\prod_{r=0}^b(4l^2M^2-(2r+1)^2)} .
\]
Since \(n/M<.8\), the product of the ratios
\((1-r^2/n^2)/(1-.8^2(r+1/2)^2/n^2)\)
is below \(1.00001\). Only the factors at zero and one can
exceed one. Thus the excess over one in the squared trace
bound is at most
\[
 \frac{1.00001}{2}
 \sum_{b=1}^{24}\frac{\binom{2b}{b-1}\binom{2b}b}{16^b}
 \frac{2b+1}{b+1}
 \left(1+2^{-2b-2}\left(1+\frac{2}{2b+1}\right)\right)
 .8^{2b+2}
       +\frac{1.1(.8)^{52}}{1-.8^2}<.09 .
\]
Here the parenthesis bounds \(\zeta(2b+2)\) by integral
comparison. This proves \eqref{eq:trace-lift}.

\paragraph{Effect of shifting the parallels.}
For \(g=\overline P'\), denote its weighted integral norm by
\(E_0=\E(\overline P)\). Its \(l\)-th derivative has norm at
most \(n^l E_0\). Indeed, along each meridian
\(G=x\times\nabla_{\sph}\overline P\) is \(g\) times the
constant unit azimuthal vector. Differentiation along the meridian
is infinitesimal rotation about this fixed axis. By Cauchy-Schwarz
its \(l\)-th power is bounded pointwise by the Euclidean norm
of all length-\(l\) products of the three coordinate rotation
derivatives applied to \(G\). Each derivative
preserves the polynomial degree, and summing their squared
integral norms at every step costs at most \(n^2\) by the
Laplacian eigenvalues. Each scalar derivative of \(g\) is
again pure sine or pure cosine, so \eqref{eq:trace-lift}
applies at every step.

Suppose the \(i\)-th parallel of mass \(K_i\) moves by at
most \(hG_i/K_i\) in colatitude, along a segment within \(hb_i\)
of \(ih\). The resulting change in the sum of longitude
averages is bounded by
\[
 \sqrt{1.09}\,\E(\overline P)
       \sum_{j\ge0}\frac{d}{j!}
       \left(\sum_i\frac{G_i^2(db_i)^{2j}}{f(i)}\right)^{1/2},
 \qquad d=nh .
\]
Indeed expand \(g\) at the grid, integrate termwise on the
segments and apply Cauchy-Schwarz with weights \(f(i)/n^2\).
The sum over \(i\) includes the rows in both hemispheres.

\section{Sampling the gradient in the polar caps}\label{sec:cap-grad}
The sampling estimate on a cap compares its Dirichlet integral
with the sum of squared gradients at the inner sites. For
\(102\le n\le599\) the cap \(r\le44.5\) suffices.
Section~\ref{sec:boundary} treats a larger cap by adjoining
the first regular polygon. Both estimates use a Jacobi basis
in which the Dirichlet form has a bidiagonal factorization.

\subsection{Energy coordinates}
Put \(x=\sin^2(\theta/2)\), \(r=n\sqrt{x}\), \(z=r^2\), and
\(q=n^{-2}\). Then \(\dd\sigma=\dd x\,\dd\phi/(2\pi)\).
Use conjugate bases at opposite orders. For \(0\le m<n\) and
\(0\le j\le n-1-m\) set
\[
 a=m+j,\quad b=j,\quad s=a+b,\quad p=s+1,\qquad
 \psi_{mj}=e^{\ii m\phi}[x(1-x)]^{m/2}x^j
          P_{n-1-a}^{(p,m)}(1-2x),
\]
where the Jacobi polynomial is normalized by
\(P_d^{(p,m)}(1)=\binom{d+p}{d}\).
These functions form an orthogonal basis in \(L^2(\sigma)\)
of the polynomial space of order \(m\), with
\[
 h_{mj}=\|\psi_{mj}\|_2^2
       =\frac{(n+j)!(n-1-j)!}{p(n-1-m-j)!(n+m+j)!}.
\]
Indeed, in the inner product with \(\psi_{mk}\) for \(k>j\),
factor out the Jacobi weight \(x^p(1-x)^m\). The polynomial
paired with \(J(x)=P_d^{(p,m)}(1-2x)\) has degree \(d-1\),
where \(d=n-1-a\). For the norm, one copy of \(J(x)\) may
be replaced by \(J(0)\) since \((J(x)-J(0))/x\) has degree
below \(d\). Rodrigues' formula and \(d\) integrations by parts give
\[
 \int_0^1 x^{p-1}(1-x)^m J(x)\,\dd x
     =\int_0^1 x^{p-1}(1-x)^{m+d}\,\dd x .
\]
Evaluation of the beta integral gives \(h_{mj}\). There are
\(n-m\) basis elements, the dimension at order \(m\).

For a single order write \(P=\sum_j u_j\psi_{mj}/(n\sqrt{h_{mj}})\).
At \(m=0\) subtract \(P(0)\) in the \(x\) coordinate, so that
\(u_0=0\) since all other basis elements vanish at \(x=0\).
Define \(y_j=\gamma_j u_j-\delta_j u_{j-1}\), where
\[
 \gamma_j=\frac{a\sqrt{1-qb^2}}{\sqrt{s(s+1)}},\qquad
 \delta_j=\frac{b\sqrt{1-qa^2}}{\sqrt{s(s-1)}} .
\]
Take \(\delta_0=0\), and omit the entire equation if \(s=0\).
Then
\begin{equation}\label{eq:bidiag}
                         \E(P)^2=\sum_j|y_j|^2 .
\end{equation}
To prove this identity, factor out
\(e^{\ii m\phi}[x(1-x)]^{m/2}\). The resulting action of
\(-\Delta_{\sph}\) maps \(x^j\) to
\(-ab\,x^{j-1}+a(a+1)x^j\).
The span of basis functions with indices at least \(j\) thus
maps into the span starting at \(j-1\), so symmetry gives a
tridiagonal matrix. After removal of the common factor, the
normalized basis functions are proportional to
\(x^j(1-n^2 c_j x+\cdots)\), where
\(c_j=(1-q(a+1)^2)/(s+2)\).
After division of the operator by \(n^2\), comparison of leading
terms gives the lower-index coefficient
\(-ab\sqrt{(1-qa^2)(1-qb^2)}/(s\sqrt{s^2-1})
=-\gamma_j\delta_j\) for \(j>0\). Comparison at the next
power gives the diagonal
\[
 qa(a+1)+(a+1)(b+1)c_j-ab c_{j-1}=\gamma_j^2+\delta_{j+1}^2
\]
for the retained indices, omitting the last term on the left
at \(j=0\) and setting the final \(\delta_{j+1}=0\).
This proves \eqref{eq:bidiag}.

\paragraph{Radial evaluation.}
In the variable \(r\), the radial factor of
\(\psi_{mj}/(n\sqrt{h_{mj}})\) is
\begin{align*}
 U_{m,j}(r)&=D_{m,j}\,r^s(1-qz)^{m/2}H_{m,j}(z),\\
 D_{m,j}&=\frac{\sqrt p}{p!}
               \left(\prod_{k=-b}^{a}(1-qk^2)\right)^{1/2},\\
 H_{m,j}(z)&=\sum_{l=0}^{n-1-a}
 \frac{(-z)^l\prod_{k=1}^l(1-q(a+k)^2)}
                  {l!(p+1)\cdots(p+l)} .
\end{align*}
The Jacobi expansion at \(x=0\) and the norm formula give
these identities. Differentiation yields
\(H'_{m,j}=-c_j H_{m+1,j}\) for \(a<n-1\), and zero for
\(a=n-1\). The backward recurrence for \(j\ge1\) is
\[
 H_{m,j-1}=(1-(c_{j-1}-c_j)z)H_{m,j}
   -z^2\frac{(1-q(a+1)^2)(1-q(b+1)^2)}
                 {(s+2)^2(s+1)(s+3)}H_{m,j+1}.
\]
The last polynomial \(H_{m,n-1-m}\) is one and the following
term is taken as zero. To derive the recurrence, expand
\(U_{m,j}/z\) in the radial basis. Its first nonzero coefficient
occurs at \(j-1\), by the order of vanishing at \(r=0\). For
\(k\ge j+2\) the inner product with \(U_{m,k}\) vanishes by
transferring \(1/z\) to \(U_{m,k}\). The lowest power gives
\(D_{m,j}/D_{m,j-1}\) at \(j-1\). Symmetry gives the coefficient
at \(j+1\), and the next power determines the diagonal term.

\begin{lemma}\label{lm:cap-grad}
On \(r\le45\) truncate the expansion of \(\nabla P/n\) at
\(p=130\). For nonconstant \(P\) the remainder has pointwise norm
below \(1.6\cdot10^{-7}\E(P)\). Its \(L^2\)-norm on the cap
with respect to \(\dd z\,\dd\phi/(2\pi)\) and its Euclidean
norm at the \(1980\) inner sites are both at most
\(7.2\cdot10^{-6}\E(P)\).
\end{lemma}

\begin{proof}
Assume \(\E(P)=1\). The energy coordinates give
\[
                 \sqrt{1-q b^2}\,|u_j|\le 2\sqrt2\,p .
\]
Indeed, in the forward substitution for
\(\sqrt{1-q b^2}\,u_j\) the coefficient of \(y_j\) is at
most \(2\sqrt2\). The multiplier of the preceding scaled
coefficient has modulus at most \(\sqrt{(s+1)/(s-1)}\).
These factors telescope in products since \(s\) increases by
two. Cauchy-Schwarz over at most \(p\) terms with coefficients
bounded by \(2\sqrt{2p}\) gives the claim.

For \(p\ge131\), all the zeros of \(H_{m,j}\) lie beyond
\(z=2025\). Indeed the Jacobi equation in normal form for
\[
 v=(\sin(\theta/2))^{p+1/2}(\cos(\theta/2))^{m+1/2}
        P_{n-1-a}^{(p,m)}(\cos\theta)
\]
is
\[
 v''+\left(n^2-\frac{p^2-1/4}{4\sin^2(\theta/2)}
                 -\frac{m^2-1/4}{4\cos^2(\theta/2)}\right)v=0 .
\]
On \(0<z\le2025\) the coefficient of \(v\) is negative.
The initially positive and increasing solution is therefore
positive throughout. All zeros of the Jacobi polynomial are
real and interior by orthogonality. Its product representation
and \(H'_{m,j}(0)=-c_j\) give
\(0<H_{m,j}(z)\le e^{-c_jz}\).
The same argument applies to \(H_{m+1,j}\) whenever \(a<n-1\).

On multiplying \(D_{m,j}\) by the bound for \(|u_j|\),
cancel the factor \(\sqrt{1-q b^2}\) from the product.
The sum of half the remaining squares satisfies
\[
 \frac12\sum_{k=-b+1}^{a}k^2
 =\frac{a^3+b^3}{6}+\frac{a^2-b^2}{4}+\frac{a+b}{12}
 \ge\frac{s a^2}{8}
 \ge\frac{2025(a+2)^2}{p+2}.
\]
The first inequality follows from
\(a^2-ab+b^2\ge3a^2/4\), the second from
\(s\ge130,\ a\ge s/2\).
Thus \(|u_j|D_{m,j}\) times either of the two \(H\) factors
is at most
\(2\sqrt2\,p^{3/2} e^{-z/(p+2)}/p!\).
At nonnegative order the radial and transverse components of
\(\nabla/n\) are \(\tfrac12\sqrt{1-qz}\,\partial_r\)
and \(\ii m/(2r\sqrt{1-qz})\), respectively.
Since \(1-qz>.80\), \(m\le s\), and \(2z c_j\le4050/(p+1)\),
the sum of the norms at fixed \(p\), over at most \(p\)
indices including both signs, is bounded by
\[
            7p^{7/2}r^{p-2}e^{-r^2/(p+2)}/p! .
\]
The majorant increases up to \(r=45\). At \(r=45\) its value
for \(p=131\) is below \(9.55\cdot10^{-8}\), and successive
ratios are below \(.393\). The geometric sum gives the
pointwise estimate. Both remaining bounds follow since the
two measures have masses at most \(45^2\).
\end{proof}

\paragraph{Decomposition by angular order.}
By triangularity the retained \(u_j\) depend only on the
retained vector \(y\), whose norm is at most \(\E(P)\).
Let \(Ay\) be the truncated gradient divided by \(n\) on
\(r\le44.5\), in measure \(\dd z\,\dd\phi/(2\pi)\),
and \(By\) its values at the inner sites. Since
\(\dd z=n^2\dd x\), the first norm measures the gradient
in \(L^2(\sigma)\) on the cap. Angular orthogonality makes \(A^*A\)
block diagonal by order, and \(B^*B\) couples only orders
congruent modulo three
by rotation symmetry. The two nonzero residue classes give
conjugate blocks. For each \(p\) the possible orders are
\(-(p-1),-(p-3),\ldots,p-1\). Summing these lists in groups
of three consecutive values of \(p\) and omitting the constant
gives \(2838\) indices in each residue class, hence
\(\sum_{p=1}^{130}p-1=8514\) in total. The condition
\(|m|+j<n\) can only reduce the block sizes. Conjugation thus
leaves two blocks to check at one pole.

\subsection{A local sampling inequality}
For either choice of pole let \(C\) be the corresponding cap
\(r\le44.5\), and write \(S_C(P)\) for the Euclidean norm of
\(\nabla P/n\) sampled at the 1,980 inner nodes.

\begin{lemma}\label{lm:polar-local}
For \(102\le n\le24999\),
\[
       \|\nabla P\|_{L^2(C,\sigma)}
             \le .23\,\E(P)+\sqrt{30}\,S_C(P).
\]
\end{lemma}

\begin{proof}
For \(102\le n\le224\) the argument compares the two Gram
matrices directly. For larger \(n\), interpolation in a trigonometric parameter
gives a uniform estimate from finitely many such comparisons.

\paragraph{Finite representations.}
In \(A,B\) truncate \(H_{m,j}\) at \(p+l=205\) before
differentiation and denote the resulting operators by \(A_0,B_0\).
For integral \(n\),
\(\|A-A_0\|,\|B-B_0\|<10^{-14}\).
Indeed a majorant for the term of the radial basis before
differentiation, at \(r\le45\), is
\(\sqrt{p}\,45^{p-1+2l}/(l!(p+l)!)\).
For \(p+l=206\), the quantity
\(45^{p+2l}/(l!(p+l)!)\) is below \(10^{-33}\)
for \(2\le p\le130\) by comparing consecutive factorials.
For increasing \(l\) the ratio is at most
\(2025/(77\cdot207)\).
In the gradient bound one can use
\(4(p+2l)\sqrt p\) times the latter majorant by the formulas
for the two derivatives, evaluating powers at 45 after removing
one power of \(r\). The retained \(u_j\) for unit input have
modulus below 500 since \(b\le64\). Summing over the indices
and multiplying by 45 proves the assertion.

For \(A_0\) apply the 208-point Gauss-Legendre rule on
\([0,44.5^2]\) in \(z\), weighting each output by the square
root of the quadrature weight and separating angular orders.
The resulting matrix, also denoted \(A_0\), preserves the Gram
matrix exactly. Indeed, the undifferentiated radial terms are
\(z^{(m+2j)/2+l}(1-qz)^{m/2}\). Products of two radial or two
transverse components at the same order have integral powers.
A factor \((1-qz)^{-1}\) can occur only for \(m\ge1\), and
\(s\ge1\) for every retained index. Hence all powers are
nonnegative and the degree is at most \(2\max(a+l)\le408\).

For \(B_0\), in a fixed residue block use the radial and
transverse columns with the common factor \(\ii\) removed
from the latter. Change the transverse sign at negative orders.
For each representative of an orbit use the two multipliers
\(\sqrt{w_i}\cos(m\phi_i),\sqrt{w_i}\sin(m\phi_i)\),
where \(w_i\) is the orbit size. Summation over the three
rotations and averaging over the two reflected positions give
precisely the Gram matrix of these real columns, including
orbits on the sector boundary.

\paragraph{Interpolation parameter.}
For \(n\ge224\) introduce a real variable \(v_0\) by
\[
      q=\frac{1+\cos v_0}{2\cdot224^2}.
\]
All indices with \(p\le130\) are now admissible. The finite
formulas define even \(2\pi\)-periodic matrices \(A_0,B_0\)
for all real \(v_0\). In Frobenius norm, the squared norm of
a matrix is the sum of the squared norms of its blocks. For
\(B_0\), the real pair of multipliers may be identified with
\(\sqrt{w_i}\,e^{\ii m\phi_i}\). This identification preserves
the Frobenius norm of every real linear combination of matrices
evaluated at different real parameters.

Both matrices admit trigonometric polynomial approximations
of degree 128 with uniform error less than \(10^{-11}\).
Consider the complex strip
\(|\operatorname{Im}v_0|\le2.2\). In this strip the bounds are
\(|q|<.000056\) and \(|20808q-1|<1.75\).
For a polar representative with coordinates \(X,Y\), let
\(r_0\) be the norm of its constant coefficient, and write
\(D_0\) for the sum of the Euclidean norms of its nonconstant
coefficient pairs times \(3.78^d\) at index \(d\), in radius
units. For each representative \(i\) put
\[
 b_d=\left\lfloor\sqrt{c_{di}^2+3c_{d,349+i}^2}\right\rfloor,\qquad
 L_i=\sum_{d=1}^7 (b_d+1)(189/50)^d .
\]
Integer comparison after multiplication by \(50^7\) gives
\[
 L_i<.1162\cdot10^{12},\quad L_i<.0992 b_0,\quad
 L_i+b_0+1<43.904\cdot10^{12}\qquad(0\le i<349).
\]
Thus \(D_0<.117\), \(D_0<.1r_0\) and \(r_0+D_0<44\).
The Chebyshev recurrence gives \(|T_d(20808q-1)|\le3.78^d\).
Each \(X\pm\ii Y\) therefore lies within \(D_0\) of its
constant term. The square root of their product gives an
analytic radius \(r\) of modulus below \(45\). Since
\(r^2=(X+\ii Y)(X-\ii Y)\), the angular factors satisfy
\[
 \left|\left(\frac{X\pm\ii Y}{r}\right)^m\right|
 =\left|\frac{X\pm\ii Y}{X\mp\ii Y}\right|^{m/2}
 \le (1.1/.9)^{m/2}\qquad (m\ge0).
\]
The other square roots extend analytically
from the real interval by the bound on \(q\) and \(a\le129\).

Set \(K=3.36\), so every factor \(1-q k^2\) up to \(k=205\)
has modulus below \(K\). After removing a power of \(r\) for
differentiation, the majorant from the products in \(D_{m,j}\)
and \(H_{m,j}\), without \(\sqrt p\), is bounded in sum by
\[
 \sum_l\frac{(45\sqrt K)^{p+2l}}{l!(p+l)!}
      \le \exp(90\sqrt K)<e^{166}.
\]
The additional derivative factors cost less than \(2000\)
including \(\sqrt p\) if the factor \(45^{-2}\) in this
comparison is retained. In fact
\(.94<|\sqrt{1-qz}|<1.06\),
\(s+2l\le410\), \(m\le129\) and
\(|mqz/(1-qz)|<17\). The powers of \(\sqrt{1-qz}\)
cost at most \(1.06^{129}\) and the angular multipliers at
most \(e^{14}\), before weights. In the triangular solution
\(1/|\gamma_j|<3.3\) and
\[
    |\delta_j/\gamma_j|
      \le 1.6\sqrt{(s+1)/(s-1)}\quad(j>0).
\]
The factors telescope except for \(1.6\), occurring at most
65 times. Each input column therefore combines at most 65 radial
basis columns with coefficients below \(3.3\sqrt{130}\,1.6^{65}\).
Using total output mass at most \(45^2\) for each column and
at most 8514 input indices gives a Frobenius bound \(e^{250}\)
for either matrix. Fourier coefficient decay by contour shift
now gives \(2e^{250-2.2\cdot129}/(1-e^{-2.2})<10^{-11}\).

\paragraph{Interpolation of the sampling inequality.}
Use the integers \(102\le n\le224\) and the grid
\(v_0=i\pi/248\), \(0\le i\le248\). With the roundoff bounds
proved below, the computed matrices \(\widehat A,\widehat B\)
at every node satisfy
\begin{align}
 \|A_0-\widehat A\|_{\rm F},\ \|B_0-\widehat B\|_{\rm F}
                       &\le .00015 ,\label{eq:err-ab}\\
 \|\widehat A y\|^2&\le .04001\|y\|^2+30\|\widehat B y\|^2 .
                                      \label{eq:check-ab}
\end{align}
In the periodic variable both computed matrices have consecutive
differences below \(.034\), and centered second differences
below \(.0005\), in Frobenius norm. The endpoint differences
are taken by even reflection.

For either degree-128 approximant \(T\) above, write
\(h_0=\pi/248\). Then
\(\max_i\|\Delta^2 T(ih_0)\|_{\rm F}\le.00111\) by
\eqref{eq:err-ab}. A centered difference divided by \(h_0^2\)
approximates \(T''\) at the center with error at most
\(h_0^2\|T^{(4)}\|_\infty/12\) by Taylor's theorem.
Linear interpolation of \(T''\) adds at most
\(h_0^2\|T^{(4)}\|_\infty/8\).
Bernstein's inequality applied twice to scalar linear
functionals of \(T''\) gives
\[
 h_0^2\|T''\|_\infty
 \le .00111+\tfrac5{24}(128 h_0)^2 h_0^2\|T''\|_\infty
 \le .00111+.548 h_0^2\|T''\|_\infty .
\]
Hence the error of linear interpolation of \(T\) is below
\(.00031\). Adding the Fourier tails, the errors at the nodes
and the terms discarded from \(H\) gives an error below
\(.001\) in the output norm for any unit input. For \(A\)
this comparison uses the exact isometry of quadrature on the
truncated space.

Fix \(\|y\|=1\) and put \(s_B=\|By\|\). For interpolation
weights \(1-v,v\), the weighted mean of the squared norms of
the endpoint values of \(\widehat B y\) equals the squared
norm of the interpolant plus \(v(1-v)\) times the squared
norm of the difference. Convexity of the squared norm for
\(\widehat A y\) and \eqref{eq:check-ab} therefore give
\[
 \|Ay\|\le .001+
       \sqrt{.04001+30\big((s_B+.001)^2+.034^2/4\big)}
    \le .228+\sqrt{30}\,s_B .
\]
For the isolated integers take \(v=0\). By homogeneity,
Lemma~\ref{lm:cap-grad} gives the claimed estimate since
\(.228+(1+\sqrt{30})(7.2\cdot10^{-6})<.23\).

\paragraph{Gram matrix estimates.}
The procedure \texttt{twoRanges} evaluates the blocks in
binary64 arithmetic. In \texttt{distance} the first and second
differences on the nonnegative orders, including zero, are
multiplied by \(\sqrt2\). This bounds the differences for
the full matrices. The evaluation
of each squared norm uses fewer than \(10^7\) entries. With
\(u=2^{-53}\), positive summation and componentwise differences
give error in these norms below \(10^{-8}\), using the triangle
inequality for the effects of rounding the differences. In this
calculation the Frobenius norm of each matrix before duplicating
the negative orders is below 80, since each of the three
sample blocks has norm below 45 and the area matrix before
duplication has norm below 45.

Within each residue class form the symmetric matrix
\[
 C=.04I+30\widehat B^*\widehat B-\widehat A^*\widehat A
\]
and let \(L\) be the computed Cholesky factor. A separate
matrix product gives a residual of Frobenius norm below
\(10^{-7}\), with \(\|L\|_{\rm F}<150\). For products of inner
dimension \(k\), the entrywise dot product bound and the matrix
of absolute products give a Frobenius error of at most
\(2ku/(1-2ku)\) times the product of the Frobenius norms.
Here \(k\le2838\). Allowing \(10^{-8}\) for the norm tests,
the products involve squared norms bounded by \(45.01^2\),
\(2\cdot45.01^2\) and \(150.01^2\) for the sample block, the
area blocks and the factor, respectively. Including scaling by
30 and subtraction gives total arithmetic error below \(10^{-6}\).
The exact comparison is therefore
\[
 \|C-LL^*\|_{\rm op}
 \le\|C-LL^*\|_{\rm F}<10^{-7}+10^{-8}+10^{-6}<10^{-5}.
\]
Since \(LL^*\succeq0\), adding \(10^{-5}I\) to \(C\) proves
\eqref{eq:check-ab}.
The arithmetic estimates allow ordinary or fused products and
sums, with round to nearest and no reduced-precision products.

\paragraph{Quadrature nodes and weights.}
Starting from approximate Legendre roots for the 208-point
rule, integer arithmetic at scale \(10^{90}\) verifies opposite
signs at distance \(10^{-53}\) on either side of each refined
value.
At a fixed rational input \(x\) in the test, write \(e_j\)
for the computed Legendre value minus \(P_j(x)\). The two floor
divisions per step give \(e_0=e_1=0\) and
\[
 je_j=(2j-1)xe_{j-1}-(j-1)e_{j-2}+j\rho_j,\qquad
 |\rho_j|\le2\cdot10^{-90}.
\]
With \(F(t)=(1-2xt+t^2)^{-1/2}\), the recurrence gives
\[
 \sum_{j\ge0}e_jt^j
 =F(t)\int_0^t F(v)\sum_{j\ge2}j\rho_jv^{j-1}\,\dd v
\]
as a formal identity, continuing with zero residuals after the
last step. Since \(|P_j(x)|\le1\), coefficient comparison gives
\(|e_j|\le2\cdot10^{-90}\sum_{k=2}^j(j-k+1)<10^{-82}\)
through degree 208.
The combination \(208(P_{207}-xP_{208})/(1-x^2)\) then has
error below \(10^{-73}\). The intervals are disjoint by the
spacing test, and the endpoint values have modulus greater than
\(10^{-55}\). Using \(|P''_{208}|\le208^4\) by Markov's
inequality twice and \(|P'_{208}|>1\) at the centers gives the
desired accuracy of the Gaussian weights
\(2/((1-x^2)P'_{208}(x)^2)\). The affine transformation and
final square roots cost less than \(6u\) relatively.

\paragraph{Parameter and point coordinates.}
At the parameter nodes evaluate the sine series at
\((248-i)\pi/496\), keeping powers through degree 61 at
integer scale \(10^{50}\). The first omitted term and all
divisions together give absolute error below \(10^{-44}\).
The smallest positive sine exceeds \(.006\).
The last parameter, \(q=0\), is evaluated with \(q=10^{-80}\),
with the resulting absolute error included below. At positive
parameters \(q\) has relative error below \(6u\).
The Chebyshev evaluation at \(20808q-1\) gives relative error
below \(10^{-14}\) in the planar representative in Euclidean norm. To see this,
the nonconstant terms in each coordinate before scaling the
second by \(\sqrt3\) have absolute sum below \(.01\).
The backward recurrence through degree seven has intermediate
moduli at most \(.08\) before the constant term by
\(|U_j|\le j+1\). The change of argument costs less than
\(10u\sum_{d\ge1}d^2\,10^{-12}|c_{di}|\).
A local residual at index \(d\) enters the final value with
multiplier \(T_d\), of modulus at most one. With the preceding
intermediate bounds, each step in the nonconstant part costs
at most \(u\), hence at most \(7u\) per coordinate in total.
The operation involving the
constant input costs at most \(5u\) times its modulus plus
\(2u\), including scaling. Using these relative bounds on the
large entries, and \(r>1\), gives relative error below
\(10^{-14}\) in \(r\) and below \(3\cdot10^{-14}\) in \(z\).
The same relative estimates suffice when forming the unit
complex multiplier from the two coordinates. Its powers
through 129 by repeated multiplication have absolute error
below \(10^{-11}\).

\paragraph{Error in the backward recurrence.}
For nonintegral parameters define \(H_{m,j}\) by the infinite
series with factors \(1-q(a+k)^2\). This series converges
locally uniformly for \(|qz|<1\), in particular on a
neighborhood of the parameter interval for \(0\le z\le2025\).
The derivative and recurrence identities hold by analytic
continuation from \(q=n^{-2}\) for arbitrarily large integers
\(n\). At each real grid parameter
\(0\le q\le224^{-2}\), the difference between the infinite
formula and the truncation at \(p+l=205\) has the same negligible
bound as for integer \(n\). Through \(p+l=206\) the factors in
the majorant have modulus at most one. Beyond that point bound
the next term ratio by
\[
 \frac{2025}{(l+1)(p+l+1)}
 \max\left(1,\frac{(p+l+1)^2}{224^2}\right)<.14
\]
for \(p+l\ge206,\ p\le130\). The differentiated comparison
uses the same terms with the linear factor already included above.

At integral \(n\le224\) initialize at the exact terminating value
one separately for each order. Otherwise initialize at
\(j=216,217\) by summing through \(l=80\).
For the first 81 terms \(a+l\le428,\ p\ge433\), so the
successive absolute ratios are at most \(12.42/l\).
For later terms, \(2025\max(1,(347+l)^2/224^2)/(l(433+l))<.2\)
for \(l\ge82\). The omitted tail costs less than \(10^{-28}\).
For the next term put
\(g=z/(l(p+l)),\ b=q(a+l)^2,\ d=|1-b|\).
If the previous computed term and sum are \(f,S\) and the
term error bound is \(e\), use
\[
 e_{\rm new}=g\big[(d+3\cdot10^{-14}(1+b))e+
                          10^{-13}(1+b)|f|\big],
\quad
 e_{\rm sum,new}=e_{\rm sum}+e_{\rm new}+5\cdot10^{-16}|S| .
\]
These bounds include the input errors in \(z,q\) and the
rounding of the product. In particular, the exact error
multiplier \(gd\) is at most
\((1+5\cdot10^{-14})\widehat g
(\widehat d+3\cdot10^{-14}(1+\widehat b))\).
The first factor accounts for \(g\) and the additive term for
\(b\) and the subtraction. The overall factor \(1.5\)
covers the accumulation of the first factor through 80 steps,
as well as the rounding of the positive error sums and products.

Write a step of the exact recurrence as \(u'=A_1u-B_1v\),
where \(u=H_{m,j}\), \(v=H_{m,j+1}\), and
\[
 t=\frac{z(2+q(2aj+s))}{s(s+2)},\quad A_1=1-t,\qquad
 B_1=\frac{z^2(1-q(a+1)^2)(1-q(j+1)^2)}{(s+2)^2(s+1)(s+3)} .
\]
Put \(A_+=1+t\), and let \(B_+\) use plus signs in the
two factors of \(B_1\). The coefficient errors are below
\(5\cdot10^{-14} A_+\) and \(10^{-13} B_+\), respectively,
by the input bounds and fewer than 20 arithmetic operations.
Thus the local residual at computed values is bounded by
\[
      \varepsilon=3\cdot10^{-13}
                  (A_+|\widehat u|+B_+|\widehat v|).
\]
To preserve cancellation, express the two errors as linear
combinations of formal variables of modulus at most one,
one for each initial error or local residual. Let
\(G=\left(\begin{smallmatrix}X&Y\\Y&Z\end{smallmatrix}\right)\)
majorize the Gram matrix of the two coefficient rows in
positive semidefinite order.
Initially use the two squared error bounds on the diagonal.
With \(T=\left(\begin{smallmatrix}A_1&-B_1\\1&0\end{smallmatrix}\right)\)
the exact update is bounded by
\(TGT^{\mathsf T}+\operatorname{diag}(\varepsilon^2,0)\).

For the computed update set \(W=A_+^2 X+B_+^2 Z\) and add
\(4\cdot10^{-12}W,\ 3\cdot10^{-12}X\) to its diagonal.
Since \(|Y|\le\sqrt{XZ}\), expansion of the three products in
the first diagonal entry bounds the combined perturbation
from the coefficients and rounding by \(10^{-12}W\), using
\(2A_+B_+\sqrt{XZ}\le W\). In the mixed entry the corresponding
errors cost at most
\(4\cdot10^{-13}\sqrt{XW}\), and in the last diagonal entry
at most \(10^{-14}X\). These errors are dominated as quadratic
forms by the stated diagonal inflation, even allowing for the
rounding of the inflation and the spare factor in \(\varepsilon\).
Absolute additions \(10^{-290}\) in the diagonal entries
cover subnormal errors, using the bounded factors in the
displayed update. Consequently the first error is bounded by
\(\sqrt{(J-j+2)X}\) by Cauchy-Schwarz, where \(J\) is the
initial index.

\paragraph{Gradient columns.}
After removing the angular exponential and the transverse
factor \(\ii\), the two components are
\[
 \frac{\sqrt{1-qz}\,D_{m,j}r^s(1-qz)^{m/2}}{2r}
 \left[\left(s-\frac{mqz}{1-qz}\right)H_{m,j}
                           -2z c_j H_{m+1,j}\right],
 \quad
 \frac{mD_{m,j}r^s(1-qz)^{m/2}}{2r\sqrt{1-qz}}H_{m,j}.
\]
The formulas are used at positive radii only.
For \(D_{m,0}r^m\) the multiplier from \(m-1\) is
\(r\sqrt{1-qm^2}/\sqrt{m(m+1)}\).
For increasing \(j\) multiply by
\(z\sqrt{(1-qa^2)(1-qj^2)/(s^2(s^2-1))}\).
Backward substitution in \(j\) converts the \(u\) columns
into \(y\) columns. At each step add \(\delta_{j+1}\) times
the next transformed column and divide by \(\gamma_j\).
Propagate the \(H\)-errors by absolute products and sums,
adding \(3\cdot10^{-10}|\widehat H|\) initially for the
other factors and rounding. Indeed, each
nonzero \(1-q k^2\) used here has relative error below
\(3\cdot10^{-13}\), since \(k<n\), \(n\le224\) in the
integer regime and \(k\le130\) otherwise. A terminating
zero in \(c_j\) is set exactly. The products for one path
from an \(H\) to an output use at most 130 radius increments
and 65 triangular increments, each with at most two such factors
and fewer than 20 ordinary operations. Including the powers of
\(\sqrt{1-qz}\), angular multipliers and weights gives a total
below \(3\cdot10^{-10}\) relative to the absolute path sum.
A factor \(1.01\) covers the roundoff in the positive operations
used to compute the majorant. Before this enlargement the
maximum over sites of \(45\) times the Euclidean norm of the
column errors at that site is below \(.000105\).
For subnormal results the absolute allowance in the polar
replacement calculation is sufficient here too. In forming
the leading products, the amplification along any consecutive
run of radius increments is at most \(\sqrt{130}\,e^{45}\),
by telescoping the factorials in \(D_{m,j}\). The remaining
series values are bounded by \(2e^{90}\) by the series majorant
on the real interval, and the triangular coefficients on a path
are bounded in product by \(4\sqrt{130}\). Even allowing a factor
\(10^6\) each for the remaining gradient factors and the number
of terms, the added absolute error per component is below
\(10^{-180}\). Squaring and summing may use another absolute
norm allowance \(10^{-140}\). This yields \eqref{eq:err-ab}
in view of both output masses and the series truncation bounds.
\end{proof}

\section{Quadrature on blocks of four latitudes}\label{sec:four-initial}

The construction for \(1251\le n\le24999\) starts from the latitude
weights of Section~\ref{sec:grid}. Rounding their cumulative sums
at block boundaries gives each parallel in a block the same
number of points. This constraint will allow a joint choice of
rotations in Section~\ref{sec:blocks}. To compensate for rounding,
the parallels are displaced so that an auxiliary rule integrates
longitude averages exactly. The error of the resulting point set
comes from the polar replacement and the discretization of the
remaining parallels.

\begin{lemma}\label{lm:four-initial}
Let \(1251\le n\le24999\). The two polar configurations of
\(1980\) points each extend to a set \(X\) of \(n^2\) points
with separation greater than \(1.8/n\) and
\[
 \left|\sum_{x\in X}P(x)-n^2\int P\,\dd\sigma\right|
 \le .000845\,\E(P),\qquad P\in\Pi_{n-1}.
\]
At either pole the parallel of depth \(36\) carries a regular
\(113\)-gon of area radius \(45.12299<n\sin(\theta'_{36}/2)<45.12303\).
The subsequent parallels form blocks of four, joined across the
equator by one or two blocks of five to seven parallels.
Within each block all polygons have the same number of vertices.
The estimate holds for every choice of their rotations.
\end{lemma}

\begin{proof}
\emph{Cumulative populations.}
Retain \(M,h,w_i,f\) from Section~\ref{sec:grid}, so that
\(|n^2w_i-f(i)|<.64\). For populations \(K_i\) put
\[
 V_p=n^2\sum_{i=1}^p w_i,\qquad B_p=\sum_{i=1}^pK_i,\qquad e_p=B_p-V_p .
\]
Number the rows from each pole towards the equator. The first
\(35\) rows at either end are virtual, with populations \(k_i\)
of total mass \(1980\). Set
\[
 K_{36}=113,\qquad K_{37}=\cdots=K_{40}=121,\qquad
 K_{41}=\cdots=K_{44}=133.
\]
Thus \(B_{36}=2093\equiv1\pmod4\), and the same congruence
holds at \(40\) and \(44\). At each subsequent cut
\(q=48,52,\ldots\) except the last, choose \(B_q\equiv1\pmod4\)
such that
\[
 B_q=V_q-1.1 f'(q+.5)+A(q+.5)/2+\rho_q,\qquad
 |\rho_q|\le 2.001 ,
 \quad A(x)=(n/M)^2
 \begin{cases}1&M\text{ even},\\\cos(xh)&M\text{ odd}.\end{cases}
\]
Through depth \(128\) use the integers computed by \texttt{rigorous},
and thereafter the nearest admissible integers. Since successive
cut values agree modulo four, linear interpolation of \(B_p\)
gives a constant integer population on each block. The finite
bounds are \(|e_p|<7.702\) for \(p\le128\) and \(|e_p|<5.141\)
for \(48\le p\le128\).

\paragraph{Equatorial junction.}
The block lengths \(L_a\) at the junction depend on
\(r=(M-1)\bmod4\) and the parity of \(n\).
\[
\begin{array}{c|ccccc}
 &r=0&r=1&r=2,\ n\text{ even}&r=2,\ n\text{ odd}&r=3\\\hline
 (L_a)&(7,5)&(5)&(6)&(5,5)&(7).
\end{array}
\]
Set \(L=\sum_a L_a\). Choose the last northern and southern
cuts \(b,b'\) as multiples of four with \(b+b'=M-1-L\) and
\(|b-b'|\le4\). Let \(K_a^*\) be the population of each row in
block \(a\) and \(F_*=f(M/2)\). If there are two blocks, round
the first population to the nearest integer to \(F_*\).
Choose the last population nearest to \(F_*\) subject to
\[
       D=\sum L_a K_a^*\equiv n^2-2\pmod4 .
\]
The last length is odd unless the junction consists of six
rows, in which case any odd population satisfies the congruence.
In all cases \(\sum_a L_a|K_a^*-F_*|\le14\).
Choose \(B_b\equiv1\pmod4\) nearest to \(V_b-(D-V_{b+L}+V_b)/2\).
Then \(B'_{b'}=n^2-D-B_b\equiv1\pmod4\).

The bounds \(|f'|\le3.15\), \(|f''|\le.0064\) and
\(|A'|<.00129\) follow from the range of \(nh\).
On the junction \(|i-M/2|\le7.5\), hence
\(|f(i)-F_*|\le.0032(7.5)^2=.18\).
The formula for the omitted odd frequencies in Section~\ref{sec:grid}
gives
\[
   n^2w_i=f(i)+(-1)^{i+1}A(i)+\delta_i,\qquad
   |\delta_i|<.0003\quad(\min(i,M-i)\ge48).
\]
Indeed \(M\sin(ih)\ge96\) gives
\(|\delta_i|\le.64(3/96^2+1/(M^2-1))\).
Over any interval of at most twelve rows in the junction,
replacing \(A(i)\) by its midpoint value changes each term
by at most \(.00129\cdot6\). The alternating sum of the
midpoint values has modulus at most \(.64\), so the sum of
\(n^2w_i-f(i)\) has modulus less than \(.76\).
At a cut in the junction, \(e_p\) equals the rounding error in
\(B_b\) plus half the difference between the discrepancies
on the two sides of the cut. Thus
\[
     |e_p|\le2+(14+12\cdot.18)/2+.76<11 .
\]
At the outer end of either adjoining block of four, the error
is below \(2.5\) since \(|f'|<.1\) within twelve rows of the equator.
The linear and alternating terms estimated below give an
interpolation error for \(V\) below \(.2+.69+.02\).
The internal errors are therefore bounded by
\(.75(11)+.25(2.5)+.91<11\).

\paragraph{Regular blocks.}
Consider a block starting at a cut \(q\ge48\) with both
endpoints chosen by the biased rounding rule above. For
\(p=q+r\), \(0\le r\le3\), put \(g_r=r(4-r)/2-1.1\). Then
\begin{equation}\label{eq:model}
 e_p=g_r f'(p+.5)+(-1)^p A(p+.5)/2+
      (1-r/4)\rho_q+(r/4)\rho_{q+4}+\eta_p,\qquad
 |\eta_p|<.13 .
\end{equation}
In the difference between the linear interpolant of \(V\) and
\(V_p\), the coefficients of its four increments are \(r/4-1\)
for the first \(r\) and \(r/4\) for the rest. Their absolute
values sum to at most two. Applied to the linearization of
\(f\) at \(p+.5\), they give \(r(4-r)f'(p+.5)/2\).
For the alternating part with amplitude fixed at \(A(p+.5)\)
the contribution is \(-A(p+.5)\) for odd \(r\) and zero for
even \(r\). Including the variation of both endpoint biases,
the error is bounded by
\[
 2(.0032\cdot3.5^2+.0003+.00129\cdot3.5)
       +4(1.1\cdot.0064+.00129/2)<.13 .
\]
Consequently \(|e_p|<6\) on these blocks. In conjunction with
the estimates at the poles and the equator, this gives
\(|e_p|<11\) everywhere and \(|e_p|<7\) at depths \(129\) to
\(700\). Since \(K_i=n^2w_i+e_i-e_{i-1}\), all populations are
positive. In particular \(K_i>380\) at depths \(129\) to \(499\)
and \(K_i>1260\) at greater depths, by \(f(129)>400.6\) and
\(f(500)>1306\), both consequences of \(\sin u\ge u-u^3/6\).

\paragraph{The interpolation equation.}
For the rest of the proof index all rows from north to south
and put \(j(p)=\min(p,M-p)\). Write \(L(u)=\overline P(hu)\),
\(g(\theta)=\overline P'(\theta)\), so \(L'(u)=h g(hu)\).
At the north pole set \(a_p=2\arcsin(R_p/n)/h-p\) for \(p\le43\),
\(c_p=a_p\) for \(p\le35\), and \(s_p=2\arcsin(S_p/n)/h-p\)
for \(36\le p\le43\). Extend each shift by odd reflection
about the equator and by zero elsewhere. For
\(z_p=c_p+x_p/K_p\) define the auxiliary rule
\[
 \mathcal Q_x(P)=\sum_{p=1}^{M-1} K_p L(p+z_p)
  +\sum_{36\le j(p)\le43} k_{j(p)}
        [L(p+a_p)-L(p+s_p)] .
\]
The second sum retains the original populations at both poles.
The aim is to choose \(x\) so that
\(\mathcal Q_x(P)=n^2\sigma(P)\) for every \(P\in\Pi_{n-1}\),
where \(\sigma(P)=\int_{\sph}P\,\dd\sigma\).
With the kernels of Section~\ref{sec:grid}, put
\begin{align*}
 {\cal A}_i={}&\sum_{p=1}^{M-2}e_p\int_p^{p+1}F_i(u)\,\dd u
 -\sum_{j(p)\le35}k_{j(p)}\int_0^{a_p}F_i(p+s)\,\dd s\\
 &-\sum_{36\le j(p)\le43}k_{j(p)}\int_{s_p}^{a_p}F_i(p+s)\,\dd s,\\
 {\cal N}_i(x)={}&\sum_p K_p\int_{c_p}^{z_p}
             [F_i(p+s)-F_i(p)]\,\dd s .
\end{align*}

A second kernel permits adjustment of the first \(35\) shifts
without changing the moments. For \(d\in\mathbb Z\) set
\[
 H(d)=(-1)^d\frac{.42}{\pi}\sinc(.42d)\sinc(.05275d)^4,\quad
 T_{ip}=\sum_{l\in\mathbb Z}
   [H(i-p-2Ml)-H(i+p-2Ml)] .
\]
For any real coefficients \(\alpha_p\) the map
\[
 \Phi_i(x)={\cal A}_i-{\cal N}_i(x)
      +\sum_{p=1}^{35}(T_{ip}-T_{M-i,p})\alpha_p
\]
satisfies the exact residual identity
\begin{equation}\label{eq:auxiliary-residual}
 \mathcal Q_x(P)-n^2\sigma(P)
       =h\sum_{i=1}^{M-1}g(ih)\big(x_i-\Phi_i(x)\big).
\end{equation}
To prove this, observe that the Fourier series of \(H\) vanishes
on \(|\xi|\le(n-1)h<2.509\). The five sinc factors give the
characteristic function of a sum of independent uniform random
variables with total support \([-.631,.631]\).
Multiplication by \((-1)^d\) translates the periodic density by
\(\pi\), and \(\pi-.631>2.509\). The series converges absolutely.
Since \(g(ih)\) is a sum of sine modes in this frequency range,
periodization and odd reflection give
\(\sum_{i=1}^{M-1}g(ih)T_{ip}=0\). The same identity holds with
\(T_{M-i,p}\), by reflection about the equator.

Exactness of the latitude grid and summation by parts, with
\(e_0=e_{M-1}=0\), yield
\[
 \sum_{p=1}^{M-1}K_pL(p)-n^2\sigma(P)
       =-\sum_{p=1}^{M-2}e_p\big(L(p+1)-L(p)\big).
\]
Integrate \(L'(u)=h\sum_i g(ih)F_i(u)\) over each increment
and each prescribed shift. On the segment from \(c_p\) to \(z_p\),
\[
 K_p\int_{c_p}^{z_p}F_i(p+s)\,\dd s
   =x_pF_i(p)+K_p\int_{c_p}^{z_p}[F_i(p+s)-F_i(p)]\,\dd s .
\]
The sum of the first term against \(g(ih)\) is \(x_p g(ph)\),
which proves \eqref{eq:auxiliary-residual}. The map \(\Phi\)
is independent of \(P\), so any fixed point gives simultaneous
exactness on all longitude averages.

\paragraph{An invariant box.}
In local coordinates at each pole set, for \(1\le i\le128\),
\[
 q_{ip}=Q_{p-i}-Q_{p+i},\qquad
 d_{ip}=D_{p-i}+D_{p+i},\qquad
 T^0_{ip}=H(i-p)-H(i+p).
\]
Let \(A_i^0,N_i^0\) denote the parts of \(\mathcal A_i,\mathcal N_i\)
with \(p\le128\) and kernel \(F(p-i+s)-F(p+i+s)\).
Thus the coefficient of \(e_p\) in \(A_i^0\) is \(q_{ip}\).

The routine \texttt{rigorous} computes coefficients \(\alpha\)
and a centre \(\widehat x\) by seven iterations and a final
update with \(\alpha\) fixed. Their stored values and the box
radii \(X\) are exact binary rationals. Use the opposite centre
at the south pole, since \(F_{M-i}(M-u)=F_i(u)\) while the cut
errors and shifts change sign under reflection.
At the central shift \(\widehat z=c+\widehat x/K\) the truncated
residual has modulus
\[
 R_i=\big|A_i^0+(T^0\alpha)_i-N_i^0(\widehat x)-\widehat x_i\big| .
\]
Denote its computed value by \(\widehat R_i\). To bound the
variation of \(\Phi\) about the centre, set
\begin{align*}
 C_i&=\widehat R_i+\sum_{p=129}^{808}
                (7|q_{ip}|+.39d_{ip})+1.6\cdot10^{-6},\\
 U_i(Y)&=C_i+\sum_{p\le128}
       d_{ip}Y_p\big(|\widehat z_p|+Y_p/(2K_p)\big).
\end{align*}
Write \(\widehat U_i(Y)\) for the computed value. The product
box \(\mathcal B\) is given at either pole by
\(|x_i-\widehat x_i|\le X_i\) through depth \(128\) and elsewhere by
\[
 |x_i|\le6.25\quad(129\le j(i)\le499),\qquad
 |x_i|\le23\quad(j(i)\ge500).
\]
The computed comparisons are
\[
 \operatorname{fl}\Big(\sum|\alpha_p|\Big)<3000,\quad
 \max_i\widehat R_i<3\cdot10^{-9},\quad
 \min_i\big(X_i-\widehat U_i(X)\big)>4\cdot10^{-8},
\]
with the differences in the last inequality evaluated in
binary64. The constant in \(C_i\) includes the error in
\(\widehat R_i\), as proved below. Allowing for rounding gives
\(\sum|\alpha_p|<3001\) and \(G_i=|\widehat x_i|+X_i<7.151\),
with \(G_i<.002001\) through depth \(35\).
Enlarging the computed shift radii by \(10^{-9}\) gives
\(|z_i|<.0591\) on \(\mathcal B\), with \(|z_i|<.049\)
through depth \(35\) and \(|z_i|<.019\) from depth \(129\) on.

The nonlinear term at each offset \(d\) is bounded by
\(D_d|x_p|(|c_p|+|x_p|/(2K_p))\le.23D_d\),
since \(.002001\cdot.049<.23\) on the virtual rows and
\[
 \max\{7.151^2/(2\cdot113),\ 6.25^2/(2\cdot380),\,
          23^2/(2\cdot1260)\}<.23
\]
on the three remaining ranges.
Integrating the derivative bound between \(\widehat z_p\)
and \(z_p\) gives the quadratic terms in \(U_i(X)\).

For offsets \(|d|\ge L\ge60\), the suprema of the translates
of \(F\) on \(|s|\le1\) sum to at most \(4650/(L-2)^4\).
For \(F'\) the same bound holds with a factor \(3.3\).
The offsets omitted in \(C_i\) have modulus at least \(680\).
In the short integrals the coefficients times the lengths are
bounded by \(5.301\), using \(k_p|a_p|\) through depth \(35\)
and \(k_p|a_p-s_p|\) thereafter. The bound \(7\) for the cut
errors must also be increased to \(11\) beyond depth \(700\).
The combined contribution is at most
\[
 (11+5.301+.39\cdot3.3)\frac{4650}{678^4}
       +4\frac{4650}{570^4}<5.64\cdot10^{-7}.
\]
For \(d\ne0\), \(|H(d)|\le1/(\pi\cdot.05275^4|d|^5)\).
For each coefficient and each \(l\ge1\), at most four omitted
images occur at distances bounded below by \(1566l-163\).
Their total contribution is at most
\(12004\zeta(5)/(\pi\cdot.05275^4\cdot1403^5)<10^{-7}\).

\paragraph{Invariance away from the poles.}
For \(129\le j\le499\), unfold the cut sum in \(\mathcal A_i\)
over the integer lattice in local coordinates. Expand \(e_{j+d}\)
by \eqref{eq:model}, extending the rounding errors by zero, and
freeze \(f'\) and \(A\) at \(j\).
For each residue of \(j\) modulo four,
\(\big|\sum_d Q_d g_{(j+d)\bmod4}\big|<.788\).
After linear interpolation the absolute values of the coefficients
of the rounding errors sum to less than \(1.033\).
The routine \texttt{signed\_q} verifies both estimates on
\(-920\le d<920\), with a tail bound of \(4650/917^4\) times
the corresponding coefficient bound, since the interpolation
weights are nonnegative and sum to one. It also gives
\(\sum_d|d+.5||Q_d|<3.77\), with tail bounded by
\(2\cdot9300\sum_{d\ge919}(d+1)/(d-1)^5<.00001\).
The alternating sum of \(Q_d\) vanishes by \(Q_{-1-d}=Q_d\).
The cut sum is therefore bounded in modulus by
\[
 .788\cdot3.15+2.001\cdot1.033+.13\cdot1.81+
 (1.1\cdot.0064+.00129/2)3.77+.003<4.83 .
\]
The last term bounds the contribution from offsets outside
the range of \eqref{eq:model}. Their distance is at least \(82\),
so \(17\cdot4650/80^4<.003\) suffices.

For \(j\ge129\), the short integrals contribute at most
\(5.301\cdot4650/84^4<.001\). The contribution of \(H\) is
less than \(.04\) by its decay estimate, since the nearest pair
of images is at distance at least \(94\) and the \(l\)-th
subsequent pair on either side is at distance at least \(748l\).
Hence \(|\Phi_i(x)|\) is bounded by
\(4.83+.001+.04+.23\cdot5.17<6.25\) through depth \(499\),
and by \(11\cdot1.81+.001+.04+.23\cdot5.17<23\) thereafter.

Together with the estimates through depth \(128\) proved below,
this gives \(\Phi(\mathcal B)\subseteq\mathcal B\). The defining
integrals are continuous in \(x\). Brouwer's theorem on the
compact convex box \(\mathcal B\) yields a fixed point, and
\eqref{eq:auxiliary-residual} gives exactness of \(\mathcal Q_x\)
on longitude averages.

\paragraph{Restoration and angular estimate.}
Restore the first 35 virtual rows to the original radii at both
ends. With
\[
 \begin{gathered}
 f_i^-=\frac{2.5063^2i}2\left(1-\frac{(3.142i/1566)^2}6\right),
 \quad b_i=|\widehat z_i|+X_i/K_i+10^{-9},\\
 L_m=2.509\left(2\sum_{i\le35}
        \frac{G_i^2(2.509b_i)^{2m}}{f_i^-}\right)^{1/2},
 \end{gathered}
\]
the tests give \(L_0<.0002881\), \(L_1<.0000149\).
To bound the entire restoration segment put
\(b_i^*=\max(b_i,|c_i|)\), allowing for rounding of \(c_i\).
The separate endpoint estimates give \(b_i^*<.049\).
Since \(G_i<.002001\) and \(K_i\ge4\), the increase in \(b_i\)
is at most \(.000501\). By the triangle inequality,
\(L_1^*<.0000149+2.509(.000501)L_0<.00001527\).
The trace estimate \eqref{eq:trace-lift} bounds the error of
restoration by \(.00032\,\E(\overline P)\), since
\[
  \sqrt{1.09}\big(L_0+L_1^*(\exp(.124)-1)/.124\big)<.00032 .
\]
At each pole the restored rows and the eight signed differences
form the reference measure of Section~\ref{sec:reference}.
Replacing the two measures by the polar points contributes at
most \(.000291\,\E(P)\).

Write \(s=\sin(\theta'_i)\) at each actual polygon. The tests
through depth 128 give \(ns/K_i<.8294\). At greater depths use
\(ns\le2f(j)/2.5063+.048\). At depths through 499 use
\(K_i\ge f(j)-14.64\), and from 500 on use \(K_i\ge f(j)-22.64\).
These give \(ns/K_i<.83\). At all polygon rows the upper bound
\(K_i\le f(j)+22.64\), together with \(f(36)>112\) and
\(ns\ge2f(j)/2.509-.15\), gives \(ns/K_i>.6\).
The within-row scaled chord length is therefore greater than
\(1.2K_i\sin(\pi/K_i)>1.8\). Adjacent rows have scaled distance
at least \(2.5063(1-2\cdot.0591)>1.8\).
The first regular row at each pole has area radius between
\(45.12299\) and \(45.12303\) by direct verification. The cap lies
within area radius 44, so the scaled gap exceeds \(2.24\).

Through depth \(128\), sum the majorants in \eqref{eq:ang1}
over rows with the same population, then take the Euclidean
norm over populations, accounting for both signs and both
hemispheres. This gives \(.0004491\,\E(P-\overline P)\).
For the remaining rows use the triangle inequality.
Since \(K_i>380\), \(d=\sqrt{1-(ns/K_i)^2}>.557\), and there are
fewer than \(40000\) rows, the additional factor is at most
\[
 \frac{80000\cdot1.061}{2.506\cdot.557}
 \exp[-380(\operatorname{arctanh}(.557)-.557)]<10^{-7}.
\]
The higher multiples contribute less than \(10^{-45}\).
Thus the angular factor is below \(.00045\).
Orthogonality of \(\overline P\) and \(P-\overline P\) in
Dirichlet energy gives the discrepancy factor
\(.000291+\sqrt{.00032^2+.00045^2}<.000845\).

\paragraph{Arithmetic bounds.}
It remains to justify the finite inequalities for the counts,
the polar boxes and the angular errors. The binary64 calculation
uses the first \(43\) radii and the original populations.
The array \texttt{cc} contains the last eight columns of the
Chebyshev coefficient table, scaled by \(10^{-12}\).

Evaluate the sine integral with \(700\) terms at scale \(10^{240}\),
using \(210\) terms for each arctangent in Machin's formula.
For \(\pi j<403\), the first omitted term is below \(10^{-154}\).
Roundoff contributes less than \(10^{-50}\), including the factors
\(e^{403}\) for amplification and \(10^8\) for the integer divisions
and argument errors. In \texttt{getV}, \(x=\pi j/M<.257\).
Cauchy's estimate on the unit circle bounds the remainder
after degree \(18\) in the integrated factor by \(5x^{20}/20\).
The total contribution is below \(7\cdot10^{-9}\), since
\(\sum_{j\le128}(n/M)^2\pi j<16570\).
The corresponding sinc remainder is at most \(x^{20}/21!\).

In the roundoff estimates set \(u=2^{-53}\). The scaled recurrence
for the integrated coefficients has amplification at most
\(272/M^2<.00012\), with local error bounded by \(300u x^{2d}\)
at step \(d\). Forming \(x^{2d}\) costs less than \(120u\) relatively.
The coefficients of the integrated factor are bounded by two,
as is the modulus of the sine integral. Since
\(\sum_{d\ge1}.257^{2d}<.071\), the absolute arithmetic errors
in the integrated and sinc factors are each below \(300u\).
Allowing \(128u/(1-128u)\) for summation gives an error in
\(V_p\) below \(10^{-7}\) through depth \(128\).
The degree \(20\) cosine and degree \(21\) sine polynomials at
arguments below \(.259\) have absolute errors below \(10^{-13}\).
The rounding inequalities for the populations therefore hold
with a margin greater than \(.0009\).

The polar angle calculations use the original arcsine series at
arguments below \(.064\). The Chebyshev series for the last eight
radii has degree at most four and absolute sum of its nonconstant
coefficients below \(.001\). In the backwards recurrence each
intermediate value before adding the constant is bounded by
\(.01\) since \(|U_l(x)|\le l+1\) on \([-1,1]\) for the Chebyshev
polynomials of the second kind. Thus input and recurrence errors
in these radii are below \(10^{-11}\), allowing \(1000u\cdot54\).
The resulting errors in \(a_p,c_p,s_p\) are below \(10^{-10}\).
For the short integrals the sum of suprema of the translates
of \(F\) on shifts through \(.049\) is below five, as checked by
the kernel table and its derivative bounds. The total cost
for endpoint errors is therefore at most \(3\cdot136\cdot5\cdot
10^{-10}\). The contribution of errors in \(c_p\) to the nonlinear
term is below \(5.17\cdot7.151\cdot10^{-10}\) by differentiation.

The spectral bound \(|F^{(l)}|\le\pi^l/(l+1)\) gives an integrated
order-nine truncation error below
\(2\cdot6000\pi^{10}(.049)^{11}/(11\cdot11!)<10^{-9}\)
for the short integrals. For the nonlinear integrals through
order ten the error is less than
\(4\cdot30000\pi^{11}(.060)^{12}/(12\cdot12!)<10^{-9}\).
The \(H\) values in \texttt{hpcheck} use the integer sinc table
before binary conversion, giving absolute errors below \(10^{-14}\)
per pair. Each \(Q_d\) has error below \(10^{-13}\), and
each derivative pair is increased by \(10^{-13}\).
The combined kernel and dot product errors are below \(10^{-7}\).
Indeed, the error in a dot product of length \(m\le808\) is at
most \(2mu/(1-2mu)\) times the sum of the absolute products.
The spectral estimate bounds the absolute sums of the short
and nonlinear integral series by
\(4\cdot36000\cdot.060\exp(.060\pi)\).
For the \(H\) term use \(\sum|\alpha_p|<3001\).

Summing the bounds for the two image tails, cut values,
endpoints, nonlinear shifts, Taylor remainders and arithmetic gives
\[
 \big(5.64+1+1.81+2.04+.04+.02+1\big)10^{-7}
       <1.6\cdot10^{-6}.
\]
The cut term uses \(\sum_p|q_{ip}|\le1.81\), since
\(Q_{p+i}=Q_{-1-p-i}\) and the two families of indices are
disjoint. The same argument gives \(\sum_p d_{ip}\le5.17\).
The shift error in the quadratic part of \(U_i(X)\) is below
\(5.17\cdot7.151\cdot10^{-10}\), and the remaining arithmetic
costs less than \(10^{-9}\) by the same dot product bound.
Consequently, for every point of the box and each near index,
\[
 |\Phi_i(x)-\widehat x_i|\le U_i(X)
       \le \widehat U_i(X)+10^{-8}<X_i .
\]
The allowance \(10^{-8}\) includes the final subtraction.
For the stored centres and enlarged widths, the relative errors
in the positive sums defining \(L_0,L_1\) are below \(10^{-10}\).
The radius and angular tests enlarge the shift radius by
\(10^{-9}\), and the latter adds \(10^{-5}\) to the computed
\(ns\). To bound the angular exponential, use
a positive lower sum of twelve terms for
\(\operatorname{arctanh}(d)-d\) and the upper estimate
\(e^{-x}\le(1+x/65536)^{-65536}\). The extra factor
\(1.061/2.506\) in place of \(1.06/\sqrt{2\pi}\) covers arithmetic
roundoff, even allowing \(10^7u\) relative error for repeated
squaring and positive summation.
\end{proof}

\section{Gradient energy at the polar boundary}\label{sec:boundary}

For \(n\ge1251\) the regular blocks begin at depth \(37\).
The estimate for the intervening cap must therefore include
the polygon at depth \(36\). At each pole take the \(1980\)
inner sites and a regular \(113\)-gon with a vertex at longitude
zero. Its radius in the coordinates \(Y_{\pm,n}\) may vary
independently at the two poles in \([45.1229,45.1231]\).
Let \(X_+\) be the union of these \(4186\) sites. With \(r\)
measured from the corresponding pole, put
\[
 C_\nu^+=\{r\le45.80\}\quad(\nu=N,S),\qquad
 S_+^2=\frac1{n^2}\sum_{x\in X_+}|\nabla P(x)|^2 .
\]

\begin{lemma}\label{lm:front}
For \(n\ge1251\), every \(P\in\Pi_{n-1}\) with \(\E(P)=1\) satisfies
\[
        S_+^2\le .0008
        \quad\Longrightarrow\quad
        \int_{C_N^+\cup C_S^+}|\nabla P|^2\,\dd\sigma <.101 .
\]
\end{lemma}

\begin{proof}
\emph{Localization at the poles.}
Subtract a constant so that \(P\) has mean zero. For
\(z=\cos\theta\), put \(U=1-z^2\) and
\(h_\pm=(2\pm(3z-z^3))/4\). The two cutoffs satisfy
\begin{equation}\label{eq:split}
      \E(h_+P)^2+\E(h_-P)^2\le 1.14\,\E(P)^2 .
\end{equation}
Indeed, integration by parts expresses the excess over
\(\E(P)^2\) on the left as
\[
 \int_{\sph} \big[V |P|^2-W|\nabla P|^2\big]\,\dd\sigma,\qquad
 V=\tfrac32 z^2(3-z^2)U,\qquad W=\tfrac18(4-z^2)U^2 .
\]
Since \(0\le V\le1\) and \(W\ge3U^2/8\), the transverse
derivative alone suffices for \(|m|\ge2\), by
\(4(.14+3U^2/8)\ge U\).

For \(m=0,1\) (and hence also \(m=-1\) by conjugation),
split the radial coefficient into its spherical degrees
\(1\le\ell\le10\) and \(\ell\ge11\), denoted by \(L\)
and \(H\), respectively. Young's inequality and the spectral bound
\(\ell(\ell+1)\ge132\) on \(H\) give
\[
      V|L+H|^2\le (18/17)V|L|^2+18|H|^2,
      \qquad 18\|H\|_2^2\le .14\,\E(H)^2 ,
\]
where the angular factor is implicit. To estimate the
\(U^2|\nabla P|^2\) term, represent the gradient of each radial
basis function by \(D_\ell\) with the following weights
relative to \(\dd z/2\) on \([-1,1]\). For \(m=0\) take
\(P_\ell\) and \(D_\ell=P_\ell'\) with weight \(U\).
For \(m=1\) take \(\sqrt U P_\ell'\) and
\[
       D_\ell=(U P_\ell''-zP_\ell',P_\ell')
               \quad\text{with weight one}.
\]
The spherical metric gives these norms. Let \(\mathcal P\)
denote componentwise orthogonal projection onto polynomials
of degree at most seven in the respective weighted spaces.
Then \(\mathcal P(U D_\ell)=0\) for \(\ell\ge11\).
For order zero, integrate
\(U^2 b P_\ell'\) by parts for \(\deg b\le7\).
For order one use \(U P_\ell''-zP_\ell'=zP_\ell'-\ell(\ell+1)P_\ell\)
and integrate the terms with \(P_\ell'\) by parts. All remaining
test polynomials against \(P_\ell\) have degree at most 10.

Writing \(D(L)\) for the linear combination corresponding
to \(L\), it remains to prove, for \(m=0,1\),
\[
   .14\|D(L)\|^2+\tfrac38\|\mathcal P (U D(L))\|^2
\ \ge\ (18/17)\int_{-1}^1 V|L|^2\,\frac{\dd z}{2}.
\]
The routine \texttt{testhh} computes the two symmetric
matrices of order ten over \(\mathbb Q\), using the orthogonal
bases \(P'_1,\ldots,P'_8\) and \(P_0,\ldots,P_7\) for the
projections. The moments of \(\dd z/2\) are zero in odd
degree and \(1/(j+1)\) in even degree \(j\).
All elimination pivots are positive, proving \eqref{eq:split}.

\emph{The two polar operators.}
Apply the polar expansion to \(h_\pm P\in\Pi_{n'-1}\) at the
corresponding poles, where \(n'=n+3\) and \(d=n'/n\).
The new parameters are \(dr\) and \(q=1/(n')^2\), with
\(dr<46\). Fix the polygon radius at \(45.123\) for now.
Retain \(p\le130\) and use the same \(208\) Gaussian nodes,
multiplying each radius and each square root of a weight by
\(d(45.8/44.5)\). Denote the resulting area and sampling
operators on the retained Dirichlet coordinates by \(A^+\)
and \(B^+\), respectively. The first uses the rescaled cap
measure. The second evaluates the gradient at \(2093\) sites
and divides by \(n\), introducing a factor \(d\).

In Lemma~\ref{lm:cap-grad}, replace \(2025\) by \(2116\).
The bound for the sum of squares holds for \(p\ge135\) since
\(134\cdot137/8>2116(1+2/67)^2\). For \(131\le p<135\)
the loss in the exponent is at most
\(2116(135)^2/(1254^2\cdot133)<.2\) even without that sum
of squares. The pointwise geometric majorant at \(p=131\),
before this loss, is below \(8.21\cdot10^{-7}\) at radius
46 and the successive ratios are below \(.405\).
The two discarded norms thus cost less than \(.000081\)
times the input energy norm, using \(46.1\) for the square
root of the mass with scaling. In the second truncation,
\(p+l\le205\), use
\(46^{206+l}/(206!\,l!)<8\cdot10^{-32}\) at \(p+l=206\)
and \(l\ge76\), with subsequent ratios below \(.14\).
The same derivative estimates as before give cost below
\(10^{-13}\) for each operator. The degree bound for exact
Gaussian integration does not change.

Reflection in the meridian of longitude zero separates the
cosine and sine sectors. Their real angular factors are
\(\sqrt2\cos(m\phi)\) and \(\sqrt2\sin(m\phi)\) for \(m>0\).
The constant belongs to the cosine sector. On each inner
orbit the products are invariant under reflection, so the
three rotations of a representative each have weight one
third of the orbit multiplicity. On the regular polygon
use the discrete orthonormal Fourier basis. Every nonzero
residue of \(m\) corresponds to
\(j=\min(m\bmod113,113-(m\bmod113))\).
The cosine keeps its sign and the sine has sign \(+1\) at
residue \(j\) and \(-1\) at \(113-j\). At residue zero the
radial derivative of the cosine and the transverse derivative
of the sine occupy the constant coordinate of their respective
sectors, with factor \(\sqrt2\) for \(m>0\). The transverse
derivative vanishes for \(m=0\). Each \(j>0\) contributes
one radial and one transverse coordinate, each defined up to
a common sign across the basis functions. Thus in
\texttt{frontparity} the polygon adds \(113\) columns to each
sector, with basis functions indexing the rows.

\emph{Uniformity in \(n\).}
Set \(x=1251/n=(1+\cos v)/2\) for \(0\le v\le\pi\).
The substitutions \(1/n=x/1251\), \(1/n'=x/(1251+3x)\)
extend the two truncated expansions to the closed interval.
Each operator admits a trigonometric approximation of degree
\(80\) in \(v\) with Frobenius error below \(10^{-10}\).
Indeed, in the strip \(|\operatorname{Im} v|\le3.4\),
\[
 |x|<8,\quad |d|<1.02,\quad |1/(n')^2|<.000043,\quad
 |20808/n^2-1|<1.852 .
\]
Since \(1.852+\sqrt{1+1.852^2}<4\), the coefficient test
for the cap representatives with \(4^j\) in place of
\(3.78^j\) gives \(D_0<\min(.14,.12r_0)\) and
\(r_0+D_0<44\). Thus the complex
radii after scaling have modulus below 47, and the angular
multipliers are bounded by \((1.12/.88)^{129/2}<e^{16}\).
Use \(K=2.81\) for the factors \(1-k^2/(n')^2\) through
\(k=205\). The exponential majorant for the radial sum is
\(e^{94\sqrt K}<e^{158}\). The factor from the powers of
\(\sqrt{1-r^2/(n')^2}\), with the radius now scaled, costs
at most \(1.06^{129}\). For the triangular step use
\(1/|\gamma_j|<3.3\) and
\(|\delta_j/\gamma_j|\le 1.5\sqrt{(s+1)/(s-1)}\).
Using 2000 for the derivative and normalization as before,
the Frobenius bound is below
\[
 e^{158+16}1.06^{129}\cdot 2000
  \cdot 65\cdot3.3\sqrt{130}\cdot1.5^{65}
  \cdot 47\sqrt{8514}<e^{240}.
\]
Contour shifting proves the stated approximation since
\(2e^{240-81(3.4)}/(1-e^{-3.4})<10^{-10}\).

\emph{Bounds at the grid points.}
Use \(v_i=i\pi/144\), with every sixth point forming the
coarse grid. The Frobenius error in each operator at a fine
node is below \(.0002\). To evaluate \(x\), square the sine
given by the integer series of the polar calculation.
The smallest positive
sine is above \(.01\), and the endpoint \(x=0\) is evaluated
with \(n=10^{40}\). In the latter case \(d\), the Chebyshev
argument and the factors \(1-k^2/(n')^2\) round to their
limiting values. In the remaining sums of the recurrence,
terms involving \(q\) are too small to affect rounding
when added to a positive integer. Scaling the radius and
forming \(n'\) increase the relative error bounds by less
than \(10u\). Here \(q=1/(n')^2<6.4\cdot10^{-7}\).
The initial series at \(j=216,217\)
have term ratios below \(5/l\) through the first 81 terms,
and below \(.2\) thereafter since
\[
 \frac{2116}{l(433+l)}
    \max(1,(347+l)^2/1254^2)<.2\qquad(l\ge82).
\]
The coefficient bounds and Gram recurrence of \texttt{field}
give a maximum pointwise error which, multiplied by \(46.1\),
is below \(.00016\). The additional rotations, divisions by \(\sqrt3\)
and multiplications by \(\sqrt2\) in forming the real sectors
cost less than \(10^{-8}\) in Frobenius norm, by the angular
power estimates and norm bounds.

An absolute allowance of \(10^{-7}\) for matrix norms and
norms of differences suffices. Indeed, the sum of fewer than
\(2\cdot10^7\) squares has relative error below \(10^{-8}\).
For a computed matrix \(\widehat T\) at a fine node, first
allow \(10^{-8}(1+\|\widehat T\|_{\rm F})\) for the
interpolation residual. The coarse norm bounds and the bound
on this residual below then imply \(\|\widehat T\|_{\rm F}<50\)
by absorption. The subtractions cost less than \(10^{-11}\)
in norm, giving the stated allowance.

For differences, \texttt{fronttest} bounds the squared
Frobenius norm by twice the sum of the squared norms of the
complex columns of nonnegative order. The real decomposition
preserves the combined squared norm, including the two
distinct contributions at residue zero on the polygon.
The following bounds result.
\begin{enumerate}
\item The centred second differences of the computed matrices
on the fine grid have Frobenius norm below \(.001201\),
by the test at \(.0012\) with even reflection at the endpoints.
\item At each intermediate fine node, the
difference from linear interpolation of the two computed
coarse matrices in \(x\) has Frobenius norm below \(.000451\).
The interpolation ratios have absolute arithmetic error
below \(10^{-11}\), since distinct coarse \(x\) are separated
by more than \(.004\).
\item At each coarse node the computed matrices satisfy
\[
       \|\widehat A^+ y\|^2\le .05301\|y\|^2+
                                   34\|\widehat B^+y\|^2 .
\]
In each real sector the Cholesky test uses \(.053,34\)
in place of \(.04,30\). Both dimensions are below \(4400\).
The computed Frobenius norms of the two operators and the
factor are below \(47,34,200\), respectively, and the residual
is below \(10^{-7}\). The dot product estimate with inner
dimension at most \(4400\) bounds the combined product,
scaling and factor comparison errors by \(10^{-6}\).
\item For a difference \(T\) of consecutive computed
sample matrices within one sector, put \(H=T^*T\).
The computed value of \(\|H^2\|_{\rm F}^{1/4}\), evaluated
by two square roots, is below \(.0195\). This yields
\(\|T\|<.020\) for either orientation of \(T\) in
\texttt{frontparity}. To see this, denote the first computed
product by \(\widehat H\). The second product error is at most
\(5\cdot10^{-9}\|\widehat H\|^2\) by
\(\|\widehat H\|_{\rm F}^2\le4400\|\widehat H\|^2\).
The two computed norms below \(34\) give
\(\|T\|_{\rm F}<69\) including rounding. Subtracting before
the real decomposition changes \(T\) by at most
\(100u\cdot2\cdot50<2\cdot10^{-12}\) in Frobenius norm,
since each entry involves a fixed pair of columns and fewer
than twenty real operations. The resulting error in \(H\)
is below \(3\cdot10^{-10}\). Together with the product error
\(2\cdot4400u\cdot69^2<4.7\cdot10^{-9}\), this gives
\(\|\widehat H-H\|<10^{-8}\). Since \(H\) is positive
semidefinite, \(\|H\|^2=\|H^2\|\). Thus
\[
 \|H\|^2\le .0195^4(1+10^{-7})
       +5\cdot10^{-9}(\|H\|+10^{-8})^2
       +2\cdot10^{-8}\|H\|+10^{-16},
\]
which gives \(\|H\|<.020^2\).
\end{enumerate}

\emph{Interpolation.}
The centred difference estimate of the polar calculation,
with \(\Delta=\pi/144\) and degree \(80\), gives for either
trigonometric approximant \(T_0\)
\[
 (1-.635)\Delta^2\|T_0''\|_\infty <.00201
\]
after adding four times the nodal error to \(.001201\).
Linear interpolation in \(v\) therefore costs less than
\(.00069\). Interpolate the computed coarse matrices in \(x\)
at the two fine endpoints, then interpolate in \(v\) between
these values. The resulting convex weights on the two coarse
nodes are common to both operators. For each integer \(n\)
the retained operators differ from these convex combinations
in operator norm by at most \(.0014\), since
\(.00069+.0002+.000451+2\cdot10^{-10}<.0014\).
For the area operator this uses the Gaussian isometry on
the truncated terms.

\emph{Energy on the two caps.}
By \eqref{eq:split}, \(g=\sqrt{1.14}\) bounds the combined
Dirichlet norm of \(h_+P,h_-P\), hence also that of their
retained coefficients. With \(a,b\) the combined area and
sample norms of the retained outputs, respectively, the
variance estimate for the two coarse nodes gives
\[
 a\le .0014g+\sqrt{(.05301+34\cdot.020^2/4)g^2
                                  +34(b+.0014g)^2},
\]
where the weights agree at both poles and in both sectors.
Each discarded part contributes less than \(.000081g\).
Thus for the full outputs the inequality holds with
\(.00165g\) in place of \(.0014g\) in both terms.

Moving both polygons to the test radius changes the combined
sample norm for \(P\) by less than \(.00132\).
Indeed, the angular displacement is at most \(.000201/n\).
Parallel transport along the meridian and the Hessian
bound \(\sqrt3\,n^2/4\) give the
estimate after summation over the 226 sites. On the respective caps
\(1-h_\pm<.000006,\ |\nabla h_\pm|<.0003\) since
\(\sin\theta<92/n\). For a mean-zero polynomial of unit Dirichlet norm,
the addition formula and Cauchy-Schwarz give the uniform bound
\[
 \frac{\|P\|_\infty}{n}
 \le \frac1n\left(\sum_{\ell=1}^{n-1}
      \frac{2\ell+1}{\ell(\ell+1)}\right)^{1/2}
 \le \frac{\sqrt{2+2\log n}}n
 \le \frac{\sqrt{2+2\log1251}}{1251}<.003224 .
\]
The square roots of the combined area and sample masses are
\(\sqrt2\,45.8/n\) and \(\sqrt{4186}/n\), both below \(65/n\).
The area norm of the gradient is at most one, and its
sample norm is at most
\(\sqrt{.0008}+.00132\) at the test sites. The product rule
therefore bounds the cost of replacing \(P\) by \(h_\pm P\)
at either combined output by
\[
      .000006+.0003\cdot65\cdot.003224<.00009 .
\]
It follows that the energy on the two caps is at most
\[
 \left[.00009+.00165g+
   \sqrt{(.05301+34\cdot.020^2/4)g^2+
          34(\sqrt{.0008}+.00141+.00165g)^2}\right]^2
 <.101 .
\]
\end{proof}

\section{Coupling of angular orders across adjacent blocks}\label{sec:blocks}

Consider the array of Lemma~\ref{lm:four-initial} for
\(1251\le n\le24999\), with the two polygons at depth \(36\)
oriented as in Lemma~\ref{lm:front}. On each remaining block,
the truncation of Section~\ref{sec:tails} leaves at most two
angular orders in each residue class. A quadratic lower bound
separates their contributions. The radial equations then relate
the resulting forms to the gradient energy between consecutive
block boundaries.

\subsection{A differential system for each angular order}
Write \(s=n\theta,\ U=n\sin\theta,\ v=U'/U\) and \(d=nh\).
The blocks partition the main interval
\([36.5d,\pi n-36.5d]\) into subintervals
\(I=[L,R]\) of length at most \(18\), bounded by the nominal
grid midpoints. Each sample \(s_i\) lies in its corresponding
cell. On the main interval \(U>91\) and \(|U'|\le1\), and the two
omitted caps satisfy \(r\le36.5d/2<45.80\). Below \(X\) denotes
the state of the differential system, except in \(S_X(P)\),
where it denotes the point set.

For \(m\ge0\), let \(f\) be the radial Fourier coefficient
of order \(m\) and put \(\alpha=m/U\). In the measure
\(U\,\dd s/2\), define
\[
 R_m f=(f',\alpha f),\qquad
 R_m^*(u,t)=-u'-vu+\alpha t,\qquad H_m=R_m^*R_m
\]
on radial spherical harmonics. In degrees \(\ell<n\) the
eigenvalues of \(H_m\) are \(\ell(\ell+1)/n^2<1\).
With \(T_j\) the Chebyshev polynomial of the first kind, set
\[
 (u_j,t_j)=R_m T_{2j}(\sqrt{H_m})f,\qquad
 b_j=\sqrt{H_m}\,T_{2j+1}(\sqrt{H_m})f \quad(0\le j\le3).
\]
Since \(|T_j|\le1\) on \([-1,1]\), each pair and each scalar
has norm at most \(e_m=\|R_m f\|\), the Dirichlet norm of
the mode. Set \(w=\sqrt{U/2}\,b_3\) and
\[
 X=\sqrt{U/2}\,(t_0,u_0,b_0,u_1,b_1,u_2,b_2,u_3)^{\mathsf T}.
\]
Write \(X_0\) for its first two components and \(X_1\) for
the other six. The norms over the full meridian with respect to
\(\dd s\) satisfy
\[
       \|X_0\|^2=e_m^2,\qquad \|X_1\|^2\le6 e_m^2,\qquad
       \|w\|^2\le e_m^2 .
\]
For \(m<0\) use the same definitions with \(|m|\). Since \(P\)
is real, the corresponding states and inputs are conjugate.

The state satisfies \(X'=\mathcal A X-e_8 w/2\), where
\(e_8\) is the last coordinate vector. Before multiplication
by \(\sqrt{U/2}\) the equations defining \(\mathcal A\) are
\begin{align*}
 t_0'&=\alpha u_0-vt_0,\qquad
 u_0'=\alpha t_0-vu_0-b_0,\\
 b_j'&=(u_j+u_{j+1})/2,\quad
 t_{j+1}=2\alpha b_j-t_j \qquad(0\le j\le2),\\
 u_j'&=\alpha t_j-vu_j-(b_{j-1}+b_j)/2 \qquad(1\le j\le3).
\end{align*}
These follow from the Chebyshev recurrence by applying \(R_m\)
to \(b_j\) and \(R_m^*\) to the pairs. Differentiation of the
common scaling adds \(v/2\) times the identity.
The two coefficient functions satisfy
\(\alpha'=-\alpha v,\ v'=-v^2-1/n^2\).

\paragraph{A quadratic bound for a pair of orders.}
On a block of \(b\) rows of common population \(k\), take the
longitudes \((2\pi j+\tau+2\pi p_i)/k\), where the common phase
\(\tau\) is arbitrary. Form the column \(q\) by stacking
\(q_i=\sqrt{2k/U(s_i)}\,X_0(s_i)\). For \(m\ge0\) put
\(Y_i=e^{\ii\pi p_i}\operatorname{diag}(\ii,1)q_i\).
For \(m<0\) conjugate the multiplier. Given a purely imaginary
Hermitian matrix \(A\) of order \(2b\), define
\[
 Q_m=I-\eta(|m|/k)(I-A+A^2/2)\quad(m\ge0)
\]
for a positive function with \(\eta(x)\eta(1-x)=1\)
on \([0,1]\), and conjugate the positive-order matrix for
negative orders. Write \(q^*Z_m q=Y^*Q_mY\).

After truncation to \(|m|<k\), the squared sample norm on
the block dominates the sum of these forms. Indeed, order
zero is alone in its residue class and \(Q_0\preceq I\).
For \(1\le m<k\), let \(Y,V\) be the columns for \(m,m-k\),
respectively, including a factor \(e^{-\ii\tau}\) in \(V\).
At \(\phi=(2\pi j+\tau+2\pi p_i)/k\) the angular factors
have ratio
\(e^{\ii(m-k)\phi}/e^{\ii m\phi}=e^{-\ii\tau-2\pi\ii p_i}\).
Removing \(e^{\ii m\phi-\ii\pi p_i}\) leaves \(Y+V\). The positive
matrices \(I-Q_m,I-Q_{m-k}\) commute and their product is
\(I+A^4/4\succeq I\). Completing the square gives
\[
        Y^*Q_mY+V^*Q_{m-k}V\le\|Y+V\|^2 .
\]
For \(|m|\ge k\), call the corresponding samples virtual.
Each signed form, virtual or retained, is bounded above by
\(\|q\|^2\). If \(k-|m|\ge n\), the retained order has no
partner and any Hermitian form bounded above by the identity
may be used in its place.

\paragraph{A local energy inequality.}
Assign to each common endpoint a single Hermitian matrix
\(\mathcal P_m\) of operator norm at most two for both
adjoining blocks. Set it to zero at the two exterior ends.
Define
\[
 {\cal J}(I)=\int_I\big[-.008|X_0|^2+.00004|X_1|^2+
                                      .002|w|^2\big]\,\dd s .
\]
The first and last blocks may also include an interval \(I_-\)
of length at most \(6d\) extending from the outer boundary
into the omitted cap. It contributes
\[
 {\cal J}_-(I_-)=\int_{I_-}\big[.034|X_0|^2+.00004|X_1|^2+
                                      .002|w|^2\big]\,\dd s .
\]
Set this term to zero on all other blocks. For each order
with \(\min_I\alpha<1.30\), including virtual orders, require
\begin{equation}\label{eq:cell-certificate}
 {\cal J}(I)+{\cal J}_-(I_-)+q^*Z_m q+
 X(L)^*\mathcal P_m(L)X(L)-X(R)^*\mathcal P_m(R)X(R)
 \ \ge\ 0 .
\end{equation}
The differential criterion below proves this inequality for
every solution with square-integrable input \(w\).

\begin{lemma}\label{lm:cell-reduction}
If \eqref{eq:cell-certificate} holds, the specified array
satisfies \(S_X(P)^2\ge.0008\,\E(P)^2\) for all \(P\).
\end{lemma}
\begin{proof}
Suppose \(\E(P)=1\) and \(S_X(P)^2\le.0008\).
By Lemma~\ref{lm:front} the two caps have combined energy
less than \(.101\), leaving more than \(.899\) on the main
interval.

Consider first the blocks omitted from \eqref{eq:cell-certificate}
at a given order, so that \(\alpha=|m|/U\ge1.30\) throughout.
Then \(|m|\ge119\) and
\(U/(|m|-1)<.776\). By \eqref{eq:ang1} the evaluation bound
at angular order \(|m|-1\) has coefficient
\(W(|m|-1,\sqrt{1-.776^2})<1.3\cdot10^{-6}\).
This also bounds the coefficients at orders \(|m|\) and
\(|m|+1\). For a pair \((u_j,t_j)\) apply the estimate to the
Cartesian components of the rotated gradient of the mode
\(T_{2j}(\sqrt{H_{|m|}})f\,e^{\ii m\phi}\), divided by \(n\). In the unitary coordinates
of Section~\ref{sec:tails} the absolute orders are at least
\(|m|-1\) and the sum of the squared Dirichlet norms is at most
\(e_m^2\).
The scalar \(b_j\) with its angular exponential also has
Dirichlet norm at most \(e_m\), by the same spectral bound.
Consequently on this block
\[
 |X|^2\le \frac{7U}2
       \left(\frac{1.3\cdot10^{-6}}{|m|-1}\right)^2e_m^2
                         \le4\cdot10^{-14}e_m^2 .
\]
Fix a sign and write \(m\ge119\) for the absolute order.
Choose a nominal row of depth \(j\) in each omitted block.
With \(U_*=\max_I U\),
\[
       m\ge1.30\,U_*\ge1.30\,\frac{2dj}{\pi}>2j.
\]
Each depth occurs at most twice, so at most \(m\) blocks
are omitted. On each, the two endpoint terms and the negative
part of the integral together cost at most \(4+.008\cdot18\)
times the pointwise bound for \(|X|^2\). The extra cap term
is nonnegative. Retaining the factor \(1/(m-1)\) in the
estimate and using \(U/(m-1)<.776\) bounds the total loss
over both signs and all orders by
\[
 (4+.008\cdot18)\frac72\cdot.776
       (1.3\cdot10^{-6})^2\frac{119}{118}
                 \sum_m e_m^2 < 2\cdot10^{-11}.
\]

Every omitted order is virtual. Indeed, a block beginning
at depth at most \(128\) also ends by depth \(128\).
The cumulative count errors at the two cuts have modulus
at most \(7.702\). Averaging the counts gives
\[
 k\le (d/2)U_*+.64+2(7.702)/4<1.30 U_*
\]
using \(U_*>100\), which follows at depth 40.5 from the
sine bound and holds in all subsequent blocks towards the
equator. Elsewhere use \(11\) in place of \(7.702\)
and \(U_*>300\). Hence \(k<1.30 U_*\le |m|\) on every
omitted block.

Sum \eqref{eq:cell-certificate} over the remaining blocks
and orders, adjoining the preceding bounds for the omitted
ones. At each internal endpoint the two terms
\(X^*\mathcal P_m X\) cancel because the state and matrix
agree on both sides. This includes endpoints of omitted
blocks, whose interface terms were included in the loss.
Since \(\sum_m e_m^2=1\), the sum of the signed forms exceeds
\[
      .008(.899)-.034(.101)-.002-6(.00004)-2\cdot10^{-11}
      >.00151 .
\]
By Section~\ref{sec:tails}, truncation to \(|m|<k\) changes
the polygon samples by less than \(.00021\) in norm. The
same bound holds for the norm of the deleted modes on the
full parallels. Indeed, the angular majorant is \(.00045\),
\(k\ge121\), \(U/k>.6\) at the samples and \(U/k<.83\)
when \(k<n\), with \(.00045(4.4)\sqrt{112}/111<.00019\).
The paired inequality bounds the retained forms by the
squared sample norm after truncation. Parseval's identity
bounds the sum of \(\|q\|^2\) for the tested virtual orders
by the squared norm of the deleted modes on the full parallels.
The sum of all signed forms is therefore at most
\[
              (\sqrt{.0008}+.00021)^2+.00021^2<.00082 .
\]
This contradicts the preceding lower bound.
\end{proof}

\paragraph{A differential criterion.}
Traverse each ordinary block from \(L\) to \(R\). At the
first block start on the cap extension with zero initial
form. At the last block reverse the direction as described
below. At sample \(j\) append the two entries of \(q_j\)
to the state, holding all previous samples fixed. Between
samples the augmented state \(y\) satisfies \(y'=Dy+Bw\),
where \(D,B\) extend \(\mathcal A,-e_8/2\) by zeros.
Let \(J_0\) be diagonal with entries
\(-.008,-.008,.00004,\ldots,.00004\) on the first eight
coordinates and zeros on the sample coordinates. Replace
\(-.008\) by \(.034\) on the cap extension.

Use a piecewise continuously differentiable Hermitian
matrix \(W\) with
\begin{equation}\label{eq:differential-test}
 \begin{pmatrix}
 J_0-W'-D^*W-WD & -WB\\
 -B^*W & .002
 \end{pmatrix}\succeq0 .
\end{equation}
At the sample, let \(T\) be the linear insertion of \(q_j\)
from the current state. Require
\(W(s_j^-)\succeq T^*W(s_j^+)T\), and allow downward jumps
elsewhere. The initial form must be bounded above by
\(\mathcal P_m(L)\), or zero at an exterior start. The final
form must dominate \(\operatorname{diag}(\mathcal P_m(R),-Z_m)\).
By \eqref{eq:differential-test}, the derivative of \(y^*Wy\)
is bounded above by the integrand of \({\cal J}\) or
\({\cal J}_-\), and each jump is nonpositive. Integration
between successive samples now gives \eqref{eq:cell-certificate}.

For a reversed test set
\(D_*=\operatorname{diag}(1,-1,1,-1,1,-1,1,-1)\).
The state becomes \(D_*X\), with \(w\) unchanged, since the
\(u_j\) change sign and \(t_j,b_j\) do not.
The reversed interface form is \(-D_*\mathcal P_m D_*\)
and the sample form is conjugated by the signed permutation
reversing the row order and changing the sign of the second
entry of each row. These transformations preserve the
inequality. Thus the differential test has size at most
\(8+2\cdot7+1=23\), independent of \(n\).
For sample insertions at nominal times, the positive margin
in \eqref{eq:differential-test} will absorb the Taylor
remainders due to displacement.

\subsection{Geometric parameter ranges}\label{sec:rcc-geometry}

For \(1251\le n\le24999\) the following bounds place each
block in one of the boxes of \texttt{verify\_cover.py}.
Recall that \(h=\pi/M\) and \(2.5063<d=nh<2.509\).
Use the initial boundary \(L\) as local origin and put
\[
 U_L=n\sin(L/n),\qquad v_L=\cot(L/n)/n,\qquad
 a_L=|m|/U_L,\qquad \kappa=k/U_L,\qquad \nu=1/n .
\]
Here \(L\) is measured from the pole used in traversing the block.
Thus \(U(L+s)/U_L=\cos(\nu s)+v_Ls\operatorname{sinc}(\nu s)\).
The common population of the block is \(k\). Let \(a,v,k_U\)
denote the centres of the boxes for \(a_L,v_L,\kappa\).
The centre and radius for \(\nu^2\) are both \(3.2\cdot10^{-7}\).
Indeed \(1251^{-2}<6.4\cdot10^{-7}\).

\paragraph{Direction and interfaces.}
Traverse ordinary blocks from the nearer pole towards the
equator and junction blocks from north to south. Reversing
both colatitude and longitude at the southern end transforms
the positive-order state and input to \(D_*\overline X\)
and \(\overline w\), respectively, since \(P\) is real.
The tabulated interface matrix
\(\mathcal P(a_L)\) satisfies
\[
              D_*\overline{\mathcal P(a_L)}D_*=-\mathcal P(a_L)
\]
by the projection in \texttt{tab} and \texttt{ptbl}. Thus reversing
the endpoints gives exactly the common global interface contributions.
For unused orders above the table one may continue the final
matrix constantly. Every endpoint of a tested interval with
\(\min_I\alpha<1.30\) has \(\alpha<1.30(1+18/91)<205/128\)
by \(U>91\) and \(|U'|\le1\).

Let \(J\) reverse the four pairs of sample coordinates without
changing their internal order. The four-row phases and purely
imaginary Hermitian matrix in \texttt{signed(4)} satisfy
\(p_{5-i}=-p_i\) and \(JAJ=-A\). The common rotation may change sign.
The local sample column \(Y\) therefore becomes
\(-J\overline Y\) in terms of the globally ordered column. The
signed quadratic form is unchanged, since \(J\overline A J=A\).
The junctions require no such symmetry. The row shifts at the
southern end use the local signs in the four-row construction.

\paragraph{Frequency and time coordinates.}
For a four-row block the condition \(\min_I\alpha<1.30\)
implies \(a_L<1.30(1+4d/91)<1.45\). For a junction block
the left boundary is within \(8h\) in angle of the equator.
Indeed the total junction length is at most twelve rows and the
two cut indices differ by at most four. As \(|m|\le n-1\),
\[
    a_L\le \frac{1-1/n}{\cos(8h)}<1
\]
by \(1-\cos(8h)\le (8\cdot2.509/n)^2/2<1/n\).
Except on the first block at each pole, \texttt{run} partitions
\([0,1.45]\) or \([0,1]\) into intervals of length at most
\(1/64\). Bisection into closed halves preserves coverage.
The procedure terminates with all intervals accepted in each
of the \(36\) cases.

Let \(b\) be the number of rows in a block. For \(1\le i\le b\)
the actual time measured from its initial boundary is
\(d(i-\tfrac12+z_i)\), with \(z_i\) denoting the local row shift.
The nominal time is \(d_0(i-\tfrac12+\zeta_i)\), where
\(d_0=2.5063\) and \(\zeta_i\) is the tabulated shift.
If \(|z_i-\zeta_i|\le\epsilon\), the difference is at most
\[
          2.509\epsilon+.0027(i-\tfrac12+\zeta_i).
\]
This is the radius used in \texttt{test} before numerical padding.
The final time lies in \([bd_0,b(d_0+.0027)]\).
At the first block the extra interval \([-6d_0,0]\) lies in
the omitted cap since its outer radius is at most
\(36.5d/2<45.80\).

\paragraph{The first 23 ordinary blocks.}
For \(J_0=0,\ldots,22\) the first row has depth \(37+4J_0\)
and \(L=(36.5+4J_0)d\). Read the corresponding zero-based row
of \texttt{GEOM} as
\((V,D,K,B,Z_1,Z_2,Z_3,Z_4,H)\). It gives
\[
 (v,\delta v)=10^{-6}(V,D),\qquad
 (k_U,\delta k)=10^{-4}(K,B),\qquad
 (\zeta_1,\ldots,\zeta_4,\epsilon)=10^{-4}(Z_1,\ldots,Z_4,H).
\]
The construction of Section~\ref{sec:four-initial} gives
arrays \(k_i,\widehat z_i,g_i\) indexed by depth, with
\(g_i=X_i/k_i+10^{-9}\) bounding the shift error.
For all \(23\) blocks and all \(23\,749\) integers \(n\),
the margins verified by \texttt{check\_boxes} satisfy, in
table units and with local row indices in the last line,
\[
\begin{split}
 D-|10^6 v_L-V|&>.69,\\
 B-|10^4\kappa-K|&>.62,\\
 H-\max_{1\le i\le4}
       \big(|10^4\widehat z_i-Z_i|+10^4g_i\big)&>.60 .
\end{split}
\]
The four populations agree in each block.

The first block uses \texttt{first(m)}. Since \(k=121\)
and \(|m|\le1.45\cdot36.5\cdot2.509<133\), it suffices
to test the integers \(0,\ldots,133\). The bounds are
\[
\begin{aligned}
 |U_L^{-1}-.01093035|&<.00000668<.00001076,\\
 |v_L-.01091572|&<.00001433<.00001565,\\
 |\kappa-1.32257|&<.000811<.00131,\\
 \max_i(|\widehat z_i-\zeta_i|+g_i)&<.01371<.014,\qquad
 \zeta=(.013,.046,.0425,.0135).
\end{aligned}
\]
Multiplication of the first enclosure by \(|m|\) gives
the corresponding enclosure for \(a_L\).

\paragraph{The remaining ordinary blocks.}
Let \(q\ge128\) be the cut just before the block, so
\(L=(q+.5)d\). Then \(U_L>318\) and
\(0\le v_L\le 1/(128.5\cdot2.5063)<.003106\), by monotonicity
up to the equator and the elementary sine bound at depth 128.5.
Cases \(23,\ldots,32\) use centres
\(v=(J_0-22.5)\cdot.00032\) and radius \(.00016\).
Their union covers \([0,.0032]\).

Write \(f(x)=n^2h\sin(xh)/2\) and use the notation of the
four-row count estimates. In particular
\(|f''|\le.0064,\ |A'|\le.00129\) for the alternating amplitude
\(A\), and each increment of \(V\) is
\(f(i)+(-1)^{i+1}A(i)\) up to \(.0003\) here.
The mean of the four increments differs from \(f(q+2.5)\) by at most
\[
       B_0=1.125\cdot.0064+.00129/2+.0003 .
\]
Indeed the tangent errors are bounded by half the second derivative
bound times \(1.5^2\), and the alternating terms pair into two
consecutive differences. For ordinary rounding at both endpoints
this gives
\[
 |k-f(q+2.5)|\le B_0+
       (4.002+4\cdot1.1\cdot.0064+2\cdot.00129)/4<1.017 .
\]
In the final ordinary block next to a junction the endpoint count
errors are bounded by \(2.5\) and \(11\). Thus the right side may
be replaced by \(B_0+13.5/4<3.39\). Here
\(U_L\ge1251\cos(12\cdot2.509/1251)>1250\).

The exact identity
\[
   f(q+2.5)/U_L=(d/2)\cos(2h)+d^2\operatorname{sinc}(2h)v_L
\]
now gives, for the covering centre \(v\),
\[
\begin{split}
 |\kappa-(1.25383+6.29v)|
 &\le .00068+.000011+.000027+6.29\cdot.00016\\
 &\quad+\max(1.017/318,3.39/1250)<.00493<.0058 .
\end{split}
\]
The first three terms bound \(|d/2-1.25383|\), \(dh^2\), and
\((|d^2-6.29|+d^2(2h)^2/6)|v_L|\).
The shift centres vanish. The far box in the four-row construction
gives \(|z_i|\le\max(6.25/380,23/1260)<.019\).

\paragraph{Equatorial blocks.}
Cases \(33,34,35\) correspond respectively to \(b=5,6,7\).
For each junction population \(|k-nd/2|\le2\). The angular
distance of its initial boundary from the equator is at most
\(8h\) in either direction. Consequently
\[
\begin{aligned}
 |v_L|&\le\tan(8\cdot2.509/1251)/1251<.00001283<.000015,\\
 1.25155&<2.5063/2-2/1251\le k/n\le \kappa\\
 &\le (2.509/2+2/1251)/\cos(8\cdot2.509/1251)<1.25627,\\
 |z_i|&\le23/(1251\cdot2.5063/2-2)<.01470<.015 .
\end{aligned}
\]
These are within the prescribed box about \(v=0\), \(k_U=1.254\)
with \(\delta k=.0026\), and zero shift centres.

\paragraph{Partners and the scalar multiplier.}
Use, for real \(x\),
\[
 \begin{gathered}
 G(x)=\frac{.09}{1+\exp((x-.155)/.058)},\qquad
 B(x)=\max(0,\min(1,1-x/.09))^2,\\
 \eta(x)=\exp\big(G(1-x)-G(x)+.025(B(1-x)-B(x))\big).
 \end{gathered}
\]
Both \(G\) and \(B\) are nonincreasing, so \(\eta\) is increasing
and \(\eta(x)\eta(1-x)=1\). Throughout,
\(.891<e^{-.115}\le\eta(x)\le e^{.115}<1.122\).
For a retained pair the arguments are \(x=|m|/k\) and \(1-x\).
On a junction, the presence of both orders requires
\[
         .2<1-1/1.25155<x<1/1.25155<.8 .
\]
Thus both clipping terms vanish and \(|\log\eta(x)|<.029\)
there. In particular, when \(b\ge5\) and the entire frequency
box has \(a+\delta a\le.21\),
\(k-|m|\ge(1.25155-.21)n>n\). Its partner is absent.
The branch \texttt{bridge} with the scalar matrix \(.2I\)
then gives the permitted sample matrix \((1-.8\lambda)I\preceq I\)
for the positive multiplier \(\lambda\) used by the test.

For the remaining cases \texttt{envelope} uses the bound
\[
     x=\frac{a_L}{\kappa}
           \le x_+=\frac{a+\delta a}{k_U-\delta k}<1.162 .
\]
Indeed all denominators exceed \(1.249\), the ordinary numerator
is at most \(1.45\) up to rounding padding, and in the separately
tested first block one can use
\(133\cdot.01094112/1.32125<1.103\) for the ratio.
This bound includes virtual orders. If \(A\) is the corresponding
Hermitian matrix then \(I-A+A^2/2=(I+(I-A)^2)/2\succeq0\).
Replacing \(\eta(x)\) by any upper bound \(\lambda\) decreases
the sample matrix in the positive semidefinite order. Thus
the separate upper bounds imply the desired inequality
for the exact reciprocal multipliers.

\paragraph{Arithmetic bounds for the geometry.}
For the parameters outside the table, the estimates follow
by rational arithmetic from \(h\le2.509/1251\),
\(\sin t\ge t-t^3/6\) for \(t\ge0\),
\(1-\cos t\le t^2/2\) and \(\tan t\le t/(1-t^2/2)\)
for the small positive angles occurring here.
The program \texttt{geombox-check.py} implements these checks.
Its \texttt{GEOM} array agrees entry by entry with that of
\texttt{verify\_cover.py}.
For the finite part use the integer \(M\) of the four-row verifier.
The tighter check \(1.25231<M/n<1.25342\) gives
\(2.5064<d<2.5087\), leaving more than \(10^{-5}\) on either
side for numerical errors in the step limits.
The angles \(L/n=(36.5+4J_0)\pi/M\) are less than \(.251\).
Binary64 evaluation of the sine and cosine Taylor polynomials
through degrees 21 and 20 has absolute error below \(10^{-13}\),
including argument error. Indeed the first neglected terms are
below \(10^{-30}\), the sums of absolute terms are less than two,
and the nested evaluations and formation of the arguments take
fewer than 100 operations. With \(U_L>90,\ k\le400,\ n<25000\),
this gives absolute errors below \(10^{-10}\) in \(v_L,U_L^{-1}\)
and \(10^{-9}\) in \(\kappa\). The gap \(g_i\) already includes
\(10^{-9}\) for the computed shifts. Forming the additional shift
bounds in the table comparison costs less than \(10^{-12}\)
in row spacings. All are covered by the slacks displayed above.

Interpret each initial endpoint as an exact rational and
each bisection point as an exact midpoint. There are fewer than ten
bisections on any path, since intervals of width at most
\(.0006\) cannot be subdivided further. With
\(u=2^{-53}\), the arithmetic in the centres, endpoints and
half-widths costs less than \(10^{-13}\) absolutely, and forming
the nominal \(\nu^2\) costs less than \(10^{-20}\).
The increases in \texttt{test} of \(10^{-11}\) in the frequency,
population and shift radii, \(10^{-12}\) in the \(v\) radius and
\(10^{-15}\) in the squared inverse degree radius cover these
errors. In particular, the quotient used for \(x_+\) remains
an upper bound after rounding. Nominal sample times and radii
involve fewer than twenty operations on quantities of modulus
below twenty, so the additional \(10^{-10}\) in the time radius
covers their rounding errors.

Finally \texttt{safe\_exp} is used only for arguments of modulus
below 24. It evaluates the Taylor polynomial of degree 24 at
one thirty-second of the argument and squares five times.
The initial truncation is bounded by
\(e^{.75}(.75)^{25}/25!<2\cdot10^{-28}\).
Horner arithmetic costs at most \(e^{1.5}80u/(1-80u)\)
relatively by the absolute sum of the terms. After squaring
the relative error is below \(1.5\cdot10^{-12}\).
The arguments of the two inner exponentials have absolute
rounding errors below \(10^{-13}\), and
\(t\mapsto.09/(1+e^t)\) has derivative bounded by \(.09/4\)
in modulus. The clipping operations are nonexpansive and squaring
on \([0,1]\) costs at most a factor two in the propagated error.
It follows that the error in computing \(\eta(x_+)\) before
the final addition is below \(10^{-11}\). The increment
\(10^{-10}\) in \texttt{envelope} therefore gives the required
upper bound.

\subsection{A uniform differential inequality on each parameter box}\label{sec:rcc-bound}

Fix a box from Section~\ref{sec:rcc-geometry}. The following
construction of \(W\) proves \eqref{eq:cell-certificate} throughout
the box. It uses the stored nominal parameters as exact real
numbers. The arithmetic estimates for \texttt{block\_verify.py}
and \texttt{verify\_cover.py} are given in
Section~\ref{sec:rcc-round}.

\paragraph{Coordinates and samples.}
Translate the initial boundary to \(0\) in the local direction
of traversal. A block of \(b\) rows occupies \([0,bd]\), with
\(d_0\le d\le d_0+\Delta d\), \(d_0=2.5063\) and
\(\Delta d=.0027\). The optional extension is \([-6d_0,0]\),
up to the endpoint rounding specified below. Denote the
nominal shifts by \(c_j\), and the true parameters by
\[
 a_*=\alpha(0),\qquad v_*=v(0),\qquad
 \lambda_*=n^{-2},\qquad \kappa_*=\frac{k}{U(0)} .
\]
Denote their centres by \(a,v_0,\lambda=\nu^2,\kappa\)
and the enlarged radii in \texttt{test} by \(d_a,d_v,d_q,d_k\),
respectively. In particular \(d_q\) bounds \(|\lambda_*-\lambda|\).
For \(1\le j\le b\), let \(o\) be the enlarged shift radius
\texttt{offset}. The nominal and actual sample positions obey
\begin{align*}
 s_j^0&=(j-\tfrac12+c_j)d_0,\qquad
 s_j=(j-\tfrac12+c_j+\epsilon_j)d,\quad |\epsilon_j|\le o,\\
 |s_j-s_j^0|&\le
 \delta_j=o(d_0+\Delta d)+\Delta d(j-\tfrac12+c_j)+10^{-10}<.063 .
\end{align*}
The last strict bound is checked for every row. Since
\(|c_j|\le .05\) and \(d_0>2.5\), the intervals of radii
\(\delta_j\) about \(s_j^0\) are disjoint and lie in \([0,bd_0]\).

Let \(\rho(s)=U(s)/U(0)\) and use a bar for the nominal functions.
In particular
\[
 \bar\rho(s)=\cos(\nu s)+v_0\int_0^s\cos(\nu t)\,\dd t,\qquad
 \bar\alpha=a/\bar\rho,\qquad \bar v=\bar\rho'/\bar\rho .
\]
The starred parameters give the corresponding true functions.
In \texttt{geometry}, \(|\nu s|<.011\), so the truncation
errors in cosine and sinc are at most \(.011^8/8!\) and
\(.011^8/9!\), respectively. Define
\[
                  z(s)=\sqrt{2\kappa/\rho(s)}\,X_0(s).
\]
The sample column \(q\) in \eqref{eq:cell-certificate} is the
stack of \(z(s_j)\) multiplied by \(\sqrt{\kappa_*/\kappa}\).
The population uncertainty thus enters only at the terminal
boundary.

\paragraph{Interface and terminal matrices.}
It suffices to consider \(m\ge0\), since conjugation gives
the inequality for \(-m\). On internal boundaries use the
continuous piecewise affine interpolant \(\mathcal P(\alpha)\)
of \texttt{tab} at \(i/128\), \(0\le i\le205\), extended
constantly beyond the last knot. Interpolation preserves
Hermitian symmetry, the norm bound \(2\) and the reversal
identity \(\mathcal P=-D_*\overline{\mathcal P}D_*\).
The exterior form is zero. The routine \texttt{pencils}
bounds the interpolant above and below at both endpoints
of each enlarged argument interval and at all its interior
knots. Affinity gives the bounds throughout the interval.

Use the phases and purely imaginary Hermitian matrix \(A\)
of \texttt{signed(4)} for four rows and of \texttt{bridge}
at junctions. Let \(Z^0\) represent \(A-A^2/2\) in sample
coordinates, including the phases and
\(\operatorname{diag}(\ii,1)\). Since \(I-Z^0\succeq0\),
the scalar upper bound \(h_*\) from \texttt{envelope} gives
\[
   h_*\ge \eta\big((a+d_a)/(\kappa-d_k)\big)
                 \ge \eta(|m|/k),\qquad
   Z=I-h_*(I-Z^0)\preceq Z_m .
\]
At a junction with \(a+d_a\le .21\), the choice \(Z^0=.2I\)
also gives \(Z\preceq Z_m\), taking \(Z_m=I\) for the unpaired
order. For the sample block \(W_{f,q}\) of the terminal matrix
\(W_f\), the two tests give
\[
                W_{f,q}+(1\pm d_k/\kappa)Z\succeq0 .
\]
By convexity, \(W_{f,q}\succeq-(\kappa_*/\kappa)Z_m\).
The other diagonal block dominates \(\mathcal P(\alpha(bd))\)
by \texttt{pencils} and the endpoint bound below. The
off-diagonal blocks vanish.

\paragraph{Perturbations of the differential system.}
On \(|s|\le S\) put
\begin{align*}
 r&=1-S(|v_0|+d_v)-S^2(\lambda+d_q)/2,\\
 d_\rho&=S d_v+d_q S^2(1/2+|v_0|S/6),\\
 D_a&=d_a/r+a d_\rho/r^2,\\
 D_v&=\big[d_v+d_q S(1+|v_0|S/2)
       +(|v_0|+S(\lambda+d_q))d_\rho/r\big]/r .
\end{align*}
Then \(\rho,\bar\rho\ge r>0\). Differentiate
\(\cos(\sqrt\lambda\,s)\), its integral from zero and
its \(s\)-derivative with respect to \(\lambda\).
The absolute bounds \(S^2/2,S^3/6,S\), respectively,
extend to zero by continuity. Hence
\[
 |\rho-\bar\rho|\le d_\rho,\qquad
 |\alpha-\bar\alpha|\le D_a,\qquad |v-\bar v|\le D_v .
\]
The routine \texttt{errors} adds positive allowances to
\(D_a,D_v,d_\rho/r\), using \(S=b(d_0+\Delta d)\) on
the main interval and \(S=6d_0\) on the extension.

Regard the stored subdivision points in \texttt{times} as
exact. Write \(B_0\) for the last point and \(s_+\) for the
stored value of \(B_0+b\Delta d+2\cdot10^{-12}\). Put
\[
  S_+=b(d_0+\Delta d)+3\cdot10^{-12},\qquad
  \ell_+=b\Delta d+3\cdot10^{-12}.
\]
The bounds \(2.5064<d<2.5087\) give
\(B_0<bd<s_+<S_+\) and \(s_+-B_0<\ell_+\).
The same convention applies to the stored length of the
extension. On the variable interval \([B_0,bd]\), compare
the two systems at \(bd-x\), then translate the nominal
argument to \(s_+-x\). Write
\[
 r_0=1-S|v_0|-S^2\lambda/2,\qquad
 V_0=(|v_0|+S\lambda)/r_0 .
\]
The derivatives of \(\bar\alpha,\bar v\) have moduli at most
\((a/r_0)V_0\) and \(V_0^2+\lambda\), respectively.
Thus on the variable part use \(S=S_+\) in \(r_0,V_0\) and take
\[
 D_{a,e}=D_a+\ell_+\,(a/r_0)V_0,\qquad
 D_{v,e}=D_v+\ell_+\,(V_0^2+\lambda)
\]
with the further positive allowances in \texttt{test}.
The same argument gives
\(|\alpha(bd)-\bar\alpha(B_0)|\le D_{a,e}\).
This translation preserves the time increment \(\dd x\)
in the two systems.

The system matrix in \texttt{dyn} has the form
\(\mathcal A(\alpha,v)=A_0+\alpha A_1+\alpha^2 A_2+v A_v\),
where \(2A_v\) is diagonal with entries of modulus one.
Let \(\Lambda\) be the positive diagonal matrix specified by
\texttt{lam}, or by \texttt{lamcap} on the extension.
With \(D_a,D_v\) enlarged as appropriate, set
\[
 a_+=a/r_0,\quad a_-=a/(1+S|v_0|),\quad
 F=A_1+(a_++a_-)A_2,\quad g_2=(a_+-a_-+D_a)D_a .
\]
Since \(a_-\le\bar\alpha\le a_+\), the difference
\(\Delta A\) between the true and nominal matrices is a sum
of multiples of \(F,A_2,2A_v\) with coefficients bounded in
modulus by \(D_a,g_2,D_v/2\), respectively. For the second
coefficient use
\((\alpha-\bar\alpha)(\alpha+\bar\alpha-a_+-a_-)\).
By weighted Cauchy-Schwarz,
\begin{align*}
 \Delta A^*\Lambda^{-1}\Delta A
 &\preceq (D_a+g_2+D_v/2)
 \big[D_aF^*\Lambda^{-1}F+g_2 A_2^*\Lambda^{-1}A_2
                       +(D_v/2)\Lambda^{-1}\big].
\end{align*}
Here \(2A_v\) commutes with \(\Lambda\).
Denote the enlarged right side in \texttt{perturb} by
\(\mathcal R\). Extend \(\Lambda,\mathcal R\) by zero on
the sample coordinates. Completing the square for the
augmented perturbation \(\Delta D\) and Hermitian \(W\) gives
\[
           W\Delta D+\Delta D^*W\preceq W\Lambda W+\mathcal R .
\]

\paragraph{Control of the differential residual.}
On a step of length \(h\), measure \(x\) backwards from the
right endpoint and set \(u=x/h\). Let \(\bar D_N(u)\)
be the Taylor polynomial of the nominal augmented matrix
at \(x=0\), expressed in \(u\). Take \(N=14\) in \texttt{rc}
and \(N=12\) on the variable final interval. Put
\[
 J=J_0-\mathcal R-10^{-6}I,\qquad
 G=\Lambda+BB^*/.002,\qquad
 C(u)=\sum_{j=0}^N C_j u^j .
\]
The Hermitian coefficients \(C_j\) in \texttt{one} are
exact dyadic matrices. The second array represents
\(\bar D_N+GC/2\). The residual coefficients \(F_l\) satisfy
\[
 \sum_{l=0}^{2N}F_l u^l
 = C\bar D_N+\bar D_N^* C+CGC-J-h^{-1}\frac{\dd C}{\dd u}.
\]
The required bounds are
\begin{equation}\label{eq:rcc-residual}
 \max_i\sum_{l=0}^{2N}\sum_j |(F_l)_{ij}|\le 9.99\cdot10^{-7},
 \qquad \sum_{j=0}^{N}\|C_j\|_{\rm F}\le 901 .
\end{equation}
For \(0\le u\le1\) the first expression bounds the operator
norm of the Hermitian residual. The threshold in
\texttt{residual} is \(5\cdot10^{-7}\) before rounding
allowances.

To bound the Taylor remainder, note that
\(\bar\alpha\le1.8\) and \(\bar v^2+\lambda\le .02^2\).
These inequalities follow from \(r_0,V_0\) since
\(a<1.456\), \(|v_0|<.011\), the nominal lengths of a
four-row block and its extension are below \(10.037\) and
\(15.04\), respectively, and \(v_0=0\) at junctions.
At each centre the coefficients of degree \(j\) in unscaled
time are bounded by \(1.8(.02)^j\) for \(\bar\alpha\)
and \((.02)^{j+1}\) for \(\bar v\). This follows by induction
in the two recurrences of \texttt{matseries}, starting with
\(\bar v^2+\lambda\le .02^2\) for the first derivative.
The convergent series solve the system
with the given initial values. The coefficients of the matrix
are consequently bounded in operator norm by
\(100(j+1)(.02)^j\), directly from the four coefficient matrices
of \(\mathcal A\). Since \(h<.351\), the tail after degree at
least twelve is bounded by
\[
     100\sum_{j\ge13}(j+1)(.02\cdot.351)^j<10^{-24}.
\]
By \eqref{eq:rcc-residual}, the contribution to the residual
is below \(2\cdot10^{-21}\). Set \(W=C(u)\), so that in
forward time \(W'=-h^{-1}\dd C/\dd u\). The residual and
perturbation inequalities yield
\[
  J_0-W'-D^*W-WD-WBB^*W/.002\succeq 9\cdot10^{-10} I .
\]
This lower bound on the Schur complement in
\eqref{eq:differential-test} will absorb the sample errors.

At the next step in reverse time the initial matrix dominates
the preceding \(C(1)\), giving a downward jump in forward
time. For the variable final step take
\(h=s_+-B_0\), \(C_0=W_f\), and use only the portion
\(0\le u\le (bd-B_0)/h\). An upper bound for every possible
value at the left end of this portion is
\[
 C_0+\tfrac12\sum_{j=1}^N(C_j+V_j),\qquad V_j\succeq\pm C_j .
\]
Indeed \(0\le u^j\le1\). The routine \texttt{absmat} checks
both inequalities \(V_j\succeq\pm C_j\).

\paragraph{Insertion at a nominal position.}
Along a fixed trajectory insert \(z(s_j)\) at \(s_j^0\).
This value is a constant in the augmented state even when
\(s_j>s_j^0\). Let \(\Pi\) select the first two coordinates
of \(X\). Since \(\mathcal A_{ij}=0\) for \(j>i+1\) and
the input enters coordinate eight, at least seven
differentiations are needed for \(w\) to occur in either
selected coordinate. Thus the first six derivatives of
\(z\) depend only on \(X\) at the same point. The argument
holds for weak derivatives when \(w\in L^2\), so Taylor's
formula with integral remainder applies.

Let \(s=s_j^0\), \(\delta=\delta_j\), and
\(\xi=(s_j-s)/\delta\). The matrix polynomial
\(T(\xi)=\sum_{i=0}^5 T_i\xi^i\) in \texttt{jump} preserves
\(y\) and appends the nominal Taylor polynomial of \(z\) of
degree five. Its last two rows are obtained by convolving
the forward coefficients of the homogeneous transition
matrix with those of \(t=\sqrt{2\kappa/\bar\rho}\), projecting
by \(\Pi\) and multiplying degree \(i\) by \(\delta^i\).
The scalar equation is \(t'=-\bar v t/2\). The augmented
state after insertion is therefore
\[
                 T(\xi)y+E_*(e_p+e_t)
\]
where \(E_*\) inserts a pair in the last two coordinates,
\(e_p\) is the change of Taylor polynomial due to the parameters,
and \(e_t\) is the true Taylor remainder.

\paragraph{Error in the Taylor coefficients.}
All absolute values and majorant inequalities in this
paragraph are entrywise. With \(S=|s|\), the third bound
\(d_r\) of \texttt{errors} gives
\(|\bar\rho/\rho-1|\le d_r<.002\).
Put \(a_c=\bar\alpha(s)+D_a\) and
\[
 V=\max\left(.02,\ |\bar v(s)|+D_v,\
       \sqrt{(|\bar v(s)|+D_v)^2+\lambda+d_q}\right).
\]
The nominal and actual Taylor coefficients of \(\alpha,v\)
at \(s\) are bounded, respectively, by \(x_i=a_cV^i\) and
\(y_i=V^{i+1}\), as in the preceding tail estimate.
Write \(*\) for convolution in the indicated factor order.
Taking differences of products in the coefficient equations
gives the recursive majorants
\begin{align*}
 dx_0&=D_a,\qquad dy_0=D_v,\\
 (i+1)dx_{i+1}&=(x*dy+y*dx)_i,\\
 (i+1)dy_{i+1}&=2(y*dy)_i+d_q\,\mathbf{1}_{i=0}.
\end{align*}

To include the varying sample weight in the transition,
use the normalized matrix \(\mathcal A-vI/2\). Its coefficient
majorants \(U_i\) and difference majorants \(dU_i\) are
\begin{align*}
 U_i&=\mathbf{1}_{i=0}|A_0|+x_i|A_1|+(x*x)_i|A_2|+y_i|A_v-I/2|,\\
 dU_i&=dx_i|A_1|+2(x*dx)_i|A_2|+dy_i|A_v-I/2|.
\end{align*}
For the corresponding transition from the identity, majorants
\(H_i,L_i\) of the coefficients and their differences satisfy
\(H_0=I,L_0=0\) and
\[
 (i+1)H_{i+1}=(U*H)_i,\qquad
 (i+1)L_{i+1}=(dU*H+U*L)_i .
\]
These recurrences define \texttt{jittererr}. The sample
multiplier at the centre changes by at most \(.51d_r\)
relative to its nominal value, since
\(|\sqrt{1+t}-1|\le .51|t|\) for \(|t|\le .002\).
Consequently
\begin{align*}
 |e_p|&\le M|X(s)|,\qquad
 M=\sqrt{\frac{2\kappa}{\bar\rho(s)}(1+d_r)}\,
             \Pi\sum_{i=0}^5\delta^i(L_i+.51d_r H_i),\\
 \|e_p\|^2&\le X(s)^* E X(s),\qquad
 E=\operatorname{diag}\big((M^{\mathsf T}M)\mathbf{1}\big).
\end{align*}
Here \(\mathbf{1}\) is the vector of ones. The last inequality
follows from \(2|x_i x_j|\le |x_i|^2+|x_j|^2\).

\paragraph{The integral remainder.}
Between \(s\) and \(s_j\) the parameters satisfy
\[
   \alpha\le 1.8,\qquad v^2+\lambda_*\le .02^2,\qquad
   \kappa/\rho\le1.4 .
\]
Indeed, on the positive part of the local interval,
\(v_*\ge-.0000151\), \(\lambda_*<6.41\cdot10^{-7}\) and
\(s\le18\), so \(\rho>.9996\). Moreover
\(a_*<1.456,\ \kappa<1.324\) and \(|v_*|<.011\).
Write \(H_i^+\) for the preceding majorants computed with
\(x_i=1.8(.02)^i,\ y_i=(.02)^{i+1}\). Six rational
iterations give
\[
       (6!)^2(2.8)\|\Pi H_6^+\|_{\rm F}^2
       =\frac{35377608139316881051103}{610351562500000000}<241^2 .
\]
Here the coefficient matrices are
\(
 U_i=\mathbf{1}_{i=0}|A_0|+
 (.02)^i(1.8|A_1|+3.24(i+1)|A_2|+.02|A_v-I/2|)
\)
for \(0\le i\le5\).
Thus \(\|z^{(6)}(t)\|\le250\|X(t)\|\) throughout the interval.
With \(I_j\) the segment joining the nominal and true positions,
the integral remainder and Cauchy-Schwarz give
\begin{equation}\label{eq:rcc-remainder}
  \|e_t\|^2\le
       \frac{250^2\delta^{11}}{11(5!)^2}
                  \int_{I_j}\|X(t)\|^2\,\dd t .
\end{equation}

\paragraph{The jump inequality.}
Let \(W_+\) be the form immediately after insertion. With
\(\gamma=100\), the matrix \(\widehat W\) in \texttt{jump}
satisfies
\[
 \begin{pmatrix}
  \widehat W-W_+ & W_+E_*\\
  E_*^*W_+ & \gamma I-E_*^*W_+E_*
 \end{pmatrix}\succeq0 .
\]
Evaluating it on \((T(\xi)y,-e_p-e_t)\) bounds the new value
of the form by
\[
 y^* T(\xi)^*\widehat W T(\xi)y+
              1.1\gamma\|e_p\|^2+11\gamma\|e_t\|^2 .
\]
Write \(T(\xi)^*\widehat W T(\xi)=\sum_{i=0}^{10}Y_i\xi^i\).
For each \(i>0\) take \(V_i\succeq\pm Y_i\) as checked by
\texttt{absmat}. Then for every \(|\xi|\le1\)
\[
  T(\xi)^*\widehat W T(\xi)
     \preceq Y_0+\sum_{i\ \mathrm{odd}}V_i+
                    \frac12\sum_{\substack{i>0\\i\ \mathrm{even}}}(Y_i+V_i).
\]
Indeed, \(\xi^i\) lies in \([-1,1]\) for odd \(i\) and in
\([0,1]\) for even \(i\). The form \(W_-\) before insertion
dominates this upper bound plus \(1.1\gamma E\) on the first
eight coordinates by the tests in \texttt{jump} and
\texttt{test}. Each upward jump is therefore at most
\(11\gamma\|e_t\|^2\). By \eqref{eq:rcc-remainder} and
disjointness of the intervals \(I_j\), their sum is at most
\[
 \frac{100\cdot250^2(.063)^{11}}{(5!)^2}
             \int_0^{B_0}\|X(t)\|^2\,\dd t
\ \le\ 2.70\cdot10^{-11}\int_0^{B_0}\|X(t)\|^2\,\dd t .
\]
The lower bound \(9\cdot10^{-10}I\) on the Schur complement
absorbs this term.

Finally, the initial form is bounded above by the lower
interface bound, or by zero on the cap extension, by the
last positive definiteness test in \texttt{test}. Integrating
in forward time and using the jump and terminal bounds gives
\eqref{eq:cell-certificate} for every square-integrable input
and every parameter in the box. The procedure \texttt{cov}
supplies weights for \texttt{absmat}, which checks both
matrix inequalities for each proposed bound.

\subsection{Rounding bounds for the block inequalities}\label{sec:rcc-round}

The computations use real and complex binary64 arithmetic,
rounding to nearest with \(u=2^{-53}\), and full precision
matrix products. Both separate and fused multiply-add
operations satisfy the bounds below. Write
\(\gamma_j=ju/(1-ju)\) for the error bound of a product of
\(j\) rounding factors. Allow \(10^{-290}\) absolute error
per elementary operation for underflow. For matrices write
\(|\cdot|_F\) for the Frobenius norm. For a matrix polynomial
on a disk of radius \(r\), use the submultiplicative norm
\(\sum_j r^j|C_j|_F\). Linear solvers, eigensolvers,
\texttt{storage} and \texttt{cov} supply candidate matrices
for the following residual estimates.

\paragraph{Positive semidefinite bounds.}
For a complex matrix product of inner dimension \(k\),
\[
 |\operatorname{fl}(AB)-AB|_F\le\gamma_{8k}|A|_F|B|_F .
\]
Expand each scalar product into real products and apply
Cauchy-Schwarz to the absolute sums. The factor eight
allows for both components and either order of summation.
A single matrix norm involves at most \(2\cdot24^2\)
squares. Relative allowances of \(10^{-12}\) for individual
norms and \(10^{-11}\) for their sums also cover sums of
entry moduli. Here Euclidean moduli are evaluated by squaring,
addition and a square root, possibly with exact scaling by
powers of two, or with relative error at most \(\gamma_{12}\)
plus the stated underflow allowance.

In \texttt{pos}, let \(T\) be the Hermitian part of the
argument minus the prescribed diagonal margin. The computed
factor satisfies \(|L|_F<50\) and the computed residual
for \(T-LL^*\) is below \(10^{-11}\). Since \(k\le24\),
the product error is less than \(5.4\cdot10^{-11}\).
Including the subtraction, diagonal shift and computed
residual gives a total below \(8\cdot10^{-11}\), within
the default margin \(3\cdot10^{-10}\).

For \(V\pm Y\), addition and subtraction of the two bounds
give \(\max(|V|_F,|Y|_F)\le2500.01+4u(|V|_F+|Y|_F)<2501\).
Thus forming the arguments and
taking Hermitian parts costs less than \(10^{-11}\).
The jump test uses \(|\widehat W|_F<750\) and a two-dimensional
penalty of 100. For the adjacent end value of \(W\) use
\(|W|_F<901\), from the bound of 900 on the polynomial
coefficient sum on the preceding segment, including its evaluation
allowance. The same \(10^{-11}\) allowance suffices for forming
this block matrix.
The comparison at the initial endpoint uses the larger
margin \(4\cdot10^{-6}\). A preliminary eigenvalue estimate
selects candidates for this comparison.

\paragraph{Interface values and phases.}
Each real and imaginary component of a table entry is a
multiple of \(2^{-28}\). The tests verify both symmetries,
the norm bound \(1.951\) and equality with a single table
across all processes. Exact scaling by \(128\) followed by
taking the floor gives the knot index. The rounding error of
the linear interpolation and projection is below \(10^{-12}\)
in norm. The added \(10^{-10}\) in the argument interval of
\texttt{pencils} covers the arithmetic in the two endpoints
and in the nominal argument. Each comparison uses \texttt{pos}.

The phases are the exact decimals in \texttt{signed(4)}
and the tabulated integers divided by \(10^4\) for junctions.
Before multiplication by \(\ii\), the skew matrix has entries
given by the displayed integers divided by \(10^4\), with an
additional factor of ten for four rows in \texttt{phase\_guard}.
The phase factors are checked by Horner evaluation through degree
32 at \(\ii\pi p_i\). Since \(|\pi p_i|<1.414\), the remainder
is bounded by \(1.414^{33}/33!\). The arithmetic and argument
errors are below \(10^{-13}\) by the absolute sum bound
\(e^{1.414}\gamma_{180}\) and the rounding of \(\pi p_i\).
The norm of \(A\) is below \(1.501\).
Including the \(10^{-12}\) comparison, the error in \(Z^0\)
is less than \(5\cdot10^{-12}\), by the product bound above.
Take the returned upper multiplier as exact. The two terminal
inequalities then have additional errors below \(2\cdot10^{-11}\),
within the margin of \texttt{pos}.

\paragraph{Taylor coefficients.}
For \(|s|<17.57,\ |\nu s|<.011\), both denominators exceed
\(.80\) in the stated parameter ranges. The first neglected
terms in \texttt{geometry} are below \(6\cdot10^{-21}\).
Since all inner errors enter with a factor below \(.011^2\),
the nested evaluations of cosine and sinc each cost less
than \(2u\) in absolute error. The resulting bounds are
\(8u\) for \(\bar\rho\), \(.3u\) for \(\bar v\) and \(20u\)
for \(a/\bar\rho\), using \(|v_0|<.011\),
\(|s\nu^2|<6\cdot10^{-6}\) and \(|\bar v|<.014\).

At radius at most \(.351\) the coefficient bounds of
Section~\ref{sec:rcc-bound} give norms below \(1.9,.021\)
for the two series in \texttt{matseries}. Induction on the
partial sums gives the same bounds for the computed series.
Indeed, through degree fourteen the norm errors \(X,Y\) satisfy
\[
\begin{split}
 X&\le20u+.351(.021X+1.9Y+40u\cdot1.9\cdot.021),\\
 Y&\le.3u+.351(.042Y+40u(.021^2+\nu^2)).
\end{split}
\]
Summing the convolution errors at each order with the
preceding partial sums on the right gives these inequalities.
Thus \(X<22u,\ Y<.4u\). A dot product of length at most
\(15\) bounds the error in the square of the first series
by \(215u\).
The Frobenius norms of \(A_0,A_1,A_2,A_v\) are respectively
\(\sqrt{3.75},\sqrt5,\sqrt{24},\sqrt2\), by the displayed state
equations. It follows that the nominal coefficient polynomial
has norm below 25. The arithmetic error in the scaled coefficients
is below \(2200u\), including successive products for the powers
of the step and the rounding of the step length. Indeed the
series errors cost at most
\((22\sqrt5+215\sqrt{24}+.4\sqrt2)u\), and at most \(40u\)
times 25 covers the remaining sums and scalings.
The exact step length for differentiation is the difference
of the two stored subdivision points. Its computed value has
relative error at most \(u\).

\paragraph{Perturbation and differential residual.}
The routine \texttt{errors} uses fewer than \(100\) operations,
with \(d_a<.008,\ d_v<.000161,\ d_q<3.21\cdot10^{-7}\)
and \(r>.80\). Bounding each numerator by the sum of the
absolute values of its terms gives errors below \(10^{-13}\)
in the three radii. The added margins are \(10^{-12}\) for
the radii and \(10^{-11}\) for the endpoint displacements.

In \texttt{perturb} the positive diagonal entries of \(\Lambda\)
are the stored values, with reciprocals below \(167\).
Here \(D_a<.018,\ D_v<.0003,\ g_2<.012\),
\(0\le a_+-a_-<.6\), and the norm of \(F\) with absolute
summands is below 21. Consequently an absolute product majorant
for the computed matrix before padding is
\[
 .03015\cdot167\,\big(.018\cdot21^2+.012\cdot24
                         +.00015\sqrt8\big)<50 .
\]
For the difference in \(g_2\) use absolute errors in \(a_\pm\)
below \(30u\) apiece, hence an error below \(2u\) in \(g_2\).
The resulting contribution is bounded by
\(2u\cdot167( .018\cdot21^2+.012\cdot24+.00015\sqrt8
+.03015\cdot24 )\).
For the other operations the product bound, also allowing
\(60u\) absolute error in \(a_++a_-\), costs less than
\(500u\cdot50\) in norm. This is in total below \(10^{-11}\).
The enlargement \(10^{-10}I\) therefore suffices.

For the exact stored \(C_j\), let \(D_j\) be the second
array in \texttt{one}. Write \(c,d\) for the sums of the
Frobenius norms of \(C_j,D_j\), respectively. Including the
norm errors, \texttt{audit} gives
\[
 c<900.01,\qquad d<2500.01,\qquad cd<450001,\qquad
 \sum_j j|C_j|_F/h<450001,\qquad |J|_F<10.01 .
\]
On the first eight coordinates \(G=\Lambda+125e_8e_8^*\).
Subtracting the nominal series from the stored \(D\) and
allowing for scaling errors gives a norm sum below \(2528\)
for \(GC/2\). The last nonzero entry of \(G\) has relative
error below \(4u\). Thus the total error in \(D\) is at most
\(2200u+6u\cdot2528+2u\cdot2501<5\cdot10^{-12}\).
Multiplying by \(C\) and adding the adjoint costs at most
\(9.1\cdot10^{-9}\) from this source.
The remaining errors in \texttt{residual} are bounded by
\(\gamma_{300}\) times
\[
                    2(450001)+450001+11 .
\]
Indeed each input product has inner dimension at most 22,
there are at most 15 terms in a convolution sum, and the
remaining additions, scaling of the derivative including
rounding \(h\), and formation of \(J\) take fewer than
forty additional operations on each path. In forming \(J\)
one can bound the sum of the norms of its separate summands
by 11 using the bound on its norm and the small diagonal.
Thus the total coefficient norm error is below \(6\cdot10^{-8}\).
A row has length at most 22. Cauchy-Schwarz gives the exact
upper bound for the first test in \eqref{eq:rcc-residual}
\[
                5.01\cdot10^{-7}+\sqrt{22}\,6\cdot10^{-8}
                      <9.99\cdot10^{-7}.
\]
At a fixed endpoint, summing the \(C_j\) and taking the
Hermitian part costs less than \(3\cdot10^{-12}\) in norm,
within the increment \(2\cdot10^{-10}I\). At the variable
endpoint the twelve additional terms with \(|V_j|_F<2501\)
and the bound on \(c\) give an error below \(4\cdot10^{-11}\),
including symmetrization, within the increment \(10^{-10}I\).

\paragraph{Errors at sample insertions.}
At the nominal sample centres \(a_c<1.5,\ V=.02,\ d_r<.002\)
and \(2\kappa/\bar\rho<2.67\). The value of \(V\) follows from
\(|\bar v|<.014,\ D_v<.0003,\ \lambda+d_q<6.41\cdot10^{-7}\).
The recurrences in \texttt{jittererr} have nonnegative terms.
Substitute
\[
 x_0=1.5,\quad V=.02,\quad dx_0=.018,\quad
 dy_0=.0003,\quad d_q=4\cdot10^{-7}
\]
in the recurrences for \(H_i,L_i\), using \(I\) in place
of \(|A_v-I/2|\). With \(|\cdot|_\Sigma\) the sum of entry
moduli, five rational updates give
\[
\begin{split}
 1.65\sum_{i=0}^5(i+1)(.063)^i|\Pi H_i|_\Sigma&<4.22,\\
 1.65\sum_{i=0}^5(.063)^i|\Pi L_i|_\Sigma&<.00427.
\end{split}
\]
In particular \(|M|_\Sigma<.01\). For \(a\ne0\) the initial
ratio \(a/\bar\rho\) has relative error below \(20u\), and
for \(a=0\) it is exact. Use the enlarged outputs of
\texttt{errors} as upper bounds. For nonnegative sums take
the largest relative error of the summands plus the summation
allowance. For products add the counts of rounding factors.
This gives \(100\) factors per input for \(x_i,y_i\),
\(150(i+1)\) for \(dx_i,dy_i\) and \(400(i+1)\) for \(U_i,dU_i\).
Since each term of the transition recurrence uses degrees
\(j\) and \(i-1-j\), at most \(600i\) factors suffice for
\(H_i,L_i\) when \(1\le i\le5\), including matrix products
and sums.
Including the multiplier, powers and final squared bound gives
at most \(\gamma_{10000}\) relative error for each nonzero
entry of \(E\). Hence the added \(10^{-11}I\) suffices.

For \texttt{jump}, the four Frobenius norms and
\(x_i=1.5(.02)^i\) bound the coefficient norm sum of the
unnormalized state matrix by \(17\) at radius \(\delta\).
In the iterated integrals the term of order \(j\) is bounded
by the \(j\)-th power of the integrated majorant divided by
\(j!\). Thus the homogeneous transition series has norm at
most \(\sqrt8\exp(.063\cdot17)<8.4\) and the multiplier
series has norm below \(1.65\). The same estimate for the
propagated errors in the first five updates gives
\[
 \Delta H\ \le\
 .063(2200+40\cdot17)u\cdot8.4\exp(.063\cdot17)<4500u .
\]
Here \(40u\) covers each real matrix product of dimension eight,
convolution sum and division. The inhomogeneous error is
integrated once, then multiplied by the exponential majorant.
The multiplier recurrence contributes less than \(30u\),
including the square root at the centre, by the scalar
coefficient bound \(.021\). The product, projection and
scaling by powers of \(\delta\) therefore give total error
below
\(1.65(4500u)+8.4(30u)+30u\cdot1.65\cdot8.4<10^{-12}\)
in the sum of the norms of \(T_i\).

The computed bounds \(\sum_i|T_i|_F<6\) and
\(|\widehat W|_F<750\) give an aggregate coefficient error
for \(Y_i\) below
\[
       2\cdot6\cdot750\cdot10^{-12}
             +2\gamma_{200}\cdot750\cdot36
             +10^{-12}<1.1\cdot10^{-8}.
\]
Each term uses two complex products of inner dimension
at most \(22\). For \(|\xi|\le1\), apply \texttt{absmat}
to the computed Hermitian coefficients and add this error once.
The ten nonconstant bounds have norm below \(2501\) and the
constant term has norm at most \(6^2\cdot750+1=27001\).
Hence the sums, shifts and penalty for \(E\) contribute at most
\(25u(27001+10\cdot2501+1000)<2\cdot10^{-10}\).
The two diagonal increments in \texttt{jump} sum to
\(3\cdot10^{-8}I\), which covers these errors.

\paragraph{Completion of the construction for \(1251\le n\le24999\).}
The first block accounts for \(134\) integer orders in
\texttt{verify\_cover.py}. The remaining \(35\) boxes start
with \(32\cdot93+3\cdot64=3168\) frequency intervals.
After \(3174\) bisections there are \(6342\) closed intervals,
hence \(6476\) accepted cases altogether. All other parameter
radii enter the inequalities simultaneously.

Place one vertex of each polygon at depth \(36\) at longitude
zero and use the prescribed phases on the remaining blocks.
Lemma~\ref{lm:four-initial} gives \(n^2\) distinct points with
\(|L_X(P)|\le.000845\,\E(P)\). The parameter inclusions of
Section~\ref{sec:rcc-geometry} and the matrix tests of
Sections~\ref{sec:rcc-bound} and~\ref{sec:rcc-round} establish
\eqref{eq:cell-certificate} with common interface matrices.
Lemmas~\ref{lm:front} and~\ref{lm:cell-reduction} give
\(S_X(P)^2\ge.0008\,\E(P)^2\), as required in \eqref{eq:criterion}.

\section{Latitude correction by a finite sine transform}\label{sec:mid}

For \(600\le n\le1250\) the latitude equations admit a direct
correction by discrete sine orthogonality. The polar construction
and the matrices at block boundaries are unchanged. The programs
\texttt{midrows.py} and \texttt{midfront.py} give the latitude
and polar estimates. The parameter boxes in \texttt{midcover.py}
are formed from the same arrays used in the discrepancy estimate.

\subsection{The latitude equations}
Choose \(M\) nearest to \(\pi n/[2.50663(1+(59/n)^2/6)]\),
as in \texttt{candidate}, and put \(h=\pi/M\), \(d=nh\).
The \(M-1\) interior parallels include \(35\) virtual rows
at either pole with the prescribed populations \(k_i\).
The routine \texttt{check} verifies
\(750\le M\le1566\), \(2.5063<d<2.5119\), and that the
populations \(K_j\) are positive integers of sum \(n^2\).
Each row of depth \(36\) carries \(113\) points. The populations
are constant within each block, including those at the junction.

Let \(z_j\) be the shifts returned by \texttt{candidate}, taken
at their exact binary values. They satisfy \(\max_j|z_j|<.062\).
For \(\xi\in\R^{M-1}\) put \(z_j(\xi)=z_j+\xi_j/K_j\), and for
\(1\le l<n\) define
\[
 b_l(\xi)=\frac{1}{lh}
 \left(\sum_{j=1}^{M-1}K_j\cos(lh(j+z_j(\xi)))
     +D_l-n^2 I_l\right).
\]
Here \(I_l=\int_{\sph}\cos(l\theta)\,\dd\sigma\) is zero for
odd \(l\) and \(1/(1-l^2)\) for even \(l\). The polar contribution is
\[
 D_l=(1+(-1)^l)\sum_{j=36}^{43}k_j
       [\cos(lh(j+a_j))-\cos(lh(j+s_j))]
\]
with \(a_j,s_j\) as in Section~\ref{sec:four-initial}.
Since \(1,\cos\theta,\ldots,\cos((n-1)\theta)\) form a basis
for the polynomials in \(\cos\theta\) of degree at most \(n-1\),
the count identity and \(b(\xi)=0\) imply exactness on longitude
averages before the virtual rows are restored.

Let \(S_{lj}=\sin(lhj)\), \(B=2S^{\mathsf T}/M\).
Discrete sine orthogonality gives \(SB=I\) and
\(\|B\|=\sqrt{2/M}\). On the ball \(\|\xi\|_2\le2\cdot10^{-6}\)
consider the map
\[
                  \xi\longmapsto B b(\xi)+BS\xi .
\]
Its derivative is \(B\) times the difference of the original
and shifted sine matrices. In the Taylor expansion of this
difference, the term of degree \(p\ge1\) is, up to sign, a sine
or cosine matrix with left and right diagonal multipliers
\((lh)^p\) and \(z_j(\xi)^p/p!\). The unscaled trigonometric matrices
have norm at most \(\sqrt{M/2}\). For the cosine matrix this follows from discrete
orthogonality after adjoining the two half-weight endpoints,
since \(1\le l<n<M\). As \(lh<2.512\) and \(|z_j(\xi)|<.064\),
the derivative has norm at most \(\exp(2.512\cdot.064)-1<.175\).
The estimate \(\sqrt{2/M}\|b(0)\|_2<1.6\cdot10^{-6}\) proved
below bounds the norm of the image of any point in the ball by
\[
 1.6\cdot10^{-6}+.175(2\cdot10^{-6})<2\cdot10^{-6}.
\]
The contraction mapping theorem yields a unique fixed point
\(\xi_*\) in the ball. Applying \(S\) to its equation gives
\(S\xi_*=b(\xi_*)+S\xi_*\), hence \(b(\xi_*)=0\).
Each shift changes by at most \(2\cdot10^{-6}/K_j\).

\paragraph{The residual at the origin.}
The routine \texttt{defect} evaluates \(b(0)\).
For \(a_j,s_j\) and the virtual shifts \(c_j\), the absolute
errors are below \(10^{-10}\). Indeed the arcsine remainder
after degree \(21\) is at most \(.091^{23}/(1-.091^2)\) and
\(2M/\pi<1000\). Evaluation of the degree-four series on
\([-1,1]\) gives the radii to within \(10^{-11}\), as in
Section~\ref{sec:four-initial}.

Reduce \(lj\) modulo \(2M\) and use symmetries of sine and
cosine to evaluate the unshifted entries at arguments at most
\(\pi/4\). Horner evaluation through degrees \(25\) and \(24\)
has absolute error below \(20u\), where \(u=2^{-53}\).
Each nested factor has modulus at most \(1.01\), the propagation
ratio is below \(.31\), and the local arithmetic and argument
errors are each bounded by \(4u\). The remainders are below
\(10^{-25}\).

For the constant term in the shift expansion, split each cosine
into the nearest multiple of \(2^{-30}\) and a remainder.
The weighted sums of the leading parts are exact since
\(2^{30}n^2<2^{52}\). The remainders have modulus at most
\(2^{-31}\), so a summation factor of \(3200u/(1-3200u)\)
gives an error below \(10^{-15}n^2\).
Including subtraction of the integral, the error per entry
is bounded by \(45u n^2\). After division by \(lh\), the
normalized error is at most \(45u n^2\sqrt{M/3}<1.9\cdot10^{-7}\)
by \(\sum_{l\ge1}l^{-2}=\pi^2/6\).

For degree \(j\ge1\) the absolute weighted sum of the powers
is at most \(10300(.063)^{j-1}\). Indeed \(\sum_iK_i|z_i|<10000\)
up to a summation error below \(10^{-7}\), and the four signed
groups each have mass \(993\) and shifts of modulus below \(.063\).
The absolute sum of the corrections in each scaled component
is therefore at most \(10300\exp(.063\cdot2.512)<12100\).
The error in forming powers, products and sums is at most
\(5000u\cdot12100\), including dot products of length at most
\(1565\).

The computed vector \(\widehat b\) satisfies
\(\operatorname{fl}(\sqrt{2/M}\|\widehat b\|_2)<2\cdot10^{-8}\),
so each entry has modulus below \(10^{-6}\), including norm
evaluation error. Working backwards through the twelve rounded
additions bounds the modulus of every partial sum by \(12101\).
Thus \(20u\cdot25000\) per component bounds the error from
these additions and division by \(lh\), including the formation
of \(lh\).
The Taylor remainder after degree \(12\) contributes at most
\(10300(.159)^{12}/13!\) per scaled component and errors in
the fixed shifts contribute at most \(4\cdot993\cdot10^{-10}\).
Since \(\sqrt{2(n-1)/M}<1.27\),
\[
 \begin{aligned}
 \sqrt{2/M}\,\|b(0)-\widehat b\|_2
 &\le 1.9\cdot10^{-7}+1.27(5000u\cdot12100+20u\cdot25000)\\
 &\quad +1.27\left(\frac{10300(.159)^{12}}{13!}
          +3972\cdot10^{-10}\right)<8\cdot10^{-7}.
 \end{aligned}
\]
Adding the computed defect, with an allowance of \(10^{-12}\)
for evaluating its norm, gives the required bound for \(b(0)\).

\paragraph{Restoration, angles and separation.}
In \eqref{eq:trace-lift}, \(n/M<.8\). The product of ratios
is below \(1.00001\) for \(n\ge600\), since only the factors
at zero and one can exceed one. For a virtual row of depth
\(j\) use the lower weight
\[
 f^-_j=\tfrac12(2.5063)^2j
        \left(1-\tfrac16(3.142j/M)^2\right)>3.12 .
\]
For virtual rows in both hemispheres let
\(G_i=K_i|z_i-c_i|+1.2\cdot10^{-8}\), with \(c_i\) evaluated
as above, and set
\[
 b_i=\max(|z_i|,|c_i|)+2\cdot10^{-6}/K_i+10^{-9}.
\]
For \(m=0,1\) take
\(L_m=d(\sum_i G_i^2(db_i)^{2m}/f^-_j)^{1/2}\),
increasing \(L_0\) by \(2.85\cdot10^{-6}\) and \(L_1\)
by \(.161\cdot 2.85\cdot10^{-6}\).
These increments bound the contribution of \(\xi_*\) by the
triangle inequality, since
\(2.512(2\cdot10^{-6})/\sqrt{3.12}<2.85\cdot10^{-6}\)
and \(db_i<.161\). The restoration factor for the longitude
average is at most \(1.045(L_0+1.086L_1)\), by
\((e^{.161}-1)/.161<1.086\).

For the angular factor sum \(W\) from \eqref{eq:ang1} over all
regular rows of each population in both hemispheres, then take
\(\sqrt2\) times the Euclidean norm over populations.
The positive series, repeated squaring and tail bounds of
Section~\ref{sec:four-initial} apply. On the range of
\texttt{trig}, with arguments at most \(1.65\), the absolute
Taylor majorant \(e^{1.65}\) and the first omitted term give
errors below \(10^{-12}\). Enlarging the scaled sines by
\(10^{-7}+2.512(2\cdot10^{-6})/K_i\) in the upper bounds gives
\[
 .60<U/K_i<.829,\qquad
 45.1229<R_{36}^{\rm actual}<45.1231,\qquad
 n\sin(18.25h)<45.80 .
\]
Thus both polygons at depth \(36\) have the required radii,
and the omitted caps lie inside the caps considered below.
As in Lemma~\ref{lm:four-initial}, the chords within each
polygon, the spacing of the rows and the gap to the polar
points give separation greater than \(1.8/n\).
Write \(X\) for the resulting point set.
The computed restoration and angular factors are below
\(.000313\) and \(.000423\). Adding \(10^{-7}\) to each for
rounding and higher multiples and using the fixed terms in
\(D_l\) for the polar replacement gives, for arbitrary phases,
\[
   |L_X(P)|\le\big(.000291+\sqrt{.0003131^2+.0004231^2}\big)\E(P)
               \le.00082\,\E(P).
\]

\subsection{The two polar caps}
To extend Lemma~\ref{lm:front} to \(600\le n\le1250\), use its
operators with the following bounds, evaluated in
\texttt{midfront.py}. With \(n'=n+3\) the largest scaled radius
is at most \(46.029\). The square root of either scaled mass is
below \(46.1\), including the factor \(n'/n\) on the \(2093\)
samples at each pole. In Lemma~\ref{lm:cap-grad} replace
\(2025\) by \(2126\). For \(p\ge135\) the sum of squares
estimate follows from \(134\cdot137/8>2126(1+2/67)^2\).
For \(131\le p\le134\) dropping the negative sum costs at
most \(2126\cdot135^2/(603^2\cdot133)<.81\) in the exponent.
At radius \(46.1\) the first omitted majorant for \(p=131\)
is below \(1.013\cdot10^{-6}\) before this loss, with subsequent
ratios below .405. Thus the deleted norm is less than
\(46.1(1.013\cdot10^{-6})e^{.81}/.595<.00018\).
For the second truncation,
\(46.1^{206+l}/(206!\,l!)<1.4\cdot10^{-31}\) at \(p+l=206\)
for \(l\ge76\), with subsequent ratios below \(.14\).
The resulting error is below \(10^{-13}\).

Put \(x=600/n=.74+.26\cos v\), \(0\le v\le\pi\).
Use the argument \(1251x/600\) in \texttt{newdata}.
Throughout the strip \(|\operatorname{Im}v|\le3.15\),
\[
 \begin{gathered}
 |x|<3.78,\qquad |1+3x/600|<1.02,\\
 |x/(600+3x)|^2<.0000413,\qquad |20808(x/600)^2-1|<1.827 .
 \end{gathered}
\]
Thus the complex bound \(e^{240}\) in the proof of
Lemma~\ref{lm:front} applies. Truncation at degree \(84\) in
\(v\) gives an error below \(2e^{240-85\cdot3.15}/(1-e^{-3.15})<10^{-10}\).
At real nodes the parameter in \texttt{field} is below
\(2.76\cdot10^{-6}\). All leading factors through \(k=428\)
lie in \((0,1]\). For the first \(81\) terms the seed ratios
are at most \(5/l\), and thereafter
\[
 \frac{2126}{l(433+l)}
       \max(1,(347+l)^2/603^2)<.2 .
\]
The change of variables and scaling to \(1251x/600\) introduce
a relative error below \(12u\) in \(n\).
The pointwise error multiplied by \(46.1\) is below \(.00016\).
The estimates in Lemma~\ref{lm:front} therefore bound the
Frobenius error at each grid point by \(.0002\).

Divide \([.48,1]\) in \(x\) and \([0,\pi]\) in \(v\) into
\(12\) and \(146\) equal subintervals, respectively.
At the coarse nodes in \(x\) the two real sector tests with
constants \(.047,32\) bound the squared area norm by
\(.04701\|y\|^2+32\|\widehat B^+y\|^2\).
The matrix dimensions, bounds \(47,34,200\) and the product
residual \(10^{-7}\) are unchanged. The fourth root test for
adjacent differences of the sample operators gives \(.0296\)
in place of \(.0195\). Hence each such difference has operator
norm below \(.030\), by the same product estimate.
At the fine \(v\) nodes the computed centred second differences
and the discrepancies from linear interpolation of the coarse
matrices in \(x\) are below \(.00105\) and \(.00076\).
The interpolation weights have error below \(10^{-11}\) by
coarse spacing \(.52/12\). At a knot either choice of adjacent
interval with the weight clipped to \([0,1]\) costs less than
\(10^{-8}\) more in Frobenius norm.

For \(\Delta=\pi/146\) the centred difference factor
\((5/24)(84\Delta)^2\) is below \(.681\), and the centred
difference of the degree \(84\) approximant is bounded by
\(.001051+4(.0002+10^{-10})<.00186\).
The interpolation error on the fine grid in \(v\) is therefore
at most \(.00186/(8(1-.681))<.00073\). Insert the coarse knots
into this grid. Each new interval lies in a single coarse
interval, so the same two coarse matrices suffice at both
ends. At an inserted knot take the coarse matrix itself, and
at an original fine node take the indicated convex combination.
Linear interpolation in \(v\) now gives common convex weights
for the two operators. Including both truncations, the total
operator error is bounded by
\[
       .00073+.000761+.0002+.00018+10^{-8}<.00195 .
\]

For mean-zero \(P\) of unit energy the reproducing kernel
gives \(\|P\|_\infty<3.8\), by summing
\((2l+1)/(l(l+1))\) through \(l=1249\).
On each cap \(1-h_\pm\le3(45.8/600)^4<.000102\)
and \(|\nabla h_\pm|\le.75(92/600)^3<.002704\).
For samples as well as area integrals, the square root of the
combined mass of the two caps is below \(.108\). The product
rule thus contributes less than
\(.000102+.108\cdot3.8\cdot.002704<.00123\)
to the combined norm, using the sampling hypothesis in the
discrete case. Changing to the fixed test radius contributes
less than \(.00132\) since
\(2\cdot10^{-4}/\sqrt{1-(45.1231/600)^2}<.000201\).
Put \(g=\sqrt{1.14}\) as in \eqref{eq:split} and
\(w=\sqrt{.0008}+.00132+.00123+.00195g\).
When the scaled sample energy is at most \(.0008\), the
variance estimate bounds the energy in the two caps by
\[
 \left(.00123+.00195g+
 \sqrt{(.04701+8(.030)^2)g^2+32w^2}\right)^2<.09855<.101 .
\]

\subsection{Parameter boxes and frequency intervals}
For each \(n\), \texttt{midcover.py} uses the binary values
of the array verified by \texttt{check}. Traverse the ordinary
blocks from either pole towards the equator and the junction
blocks from north to south. For a block of length \(b\) following
local row \(r\), put \(\theta=(r+.5)h\), \(U=n\sin\theta\).
The \(176\,258\) blocks give parameter vectors of the form
\[
       b,\quad d,\quad n^{-2},\quad \cos\theta/U,\quad
             k/U,\quad 1/U,\quad z_{r+1},\ldots,z_{r+b}.
\]
The southern shifts in local coordinates have the opposite
sign to those in the global indexing. The routine \texttt{make}
selects the first row of each block, verifies equality of
the populations within it and checks
\[
 U_L>91.01,\qquad k+10^{-4}<1.30\max(U_L,U_R) .
\]
Both scaled sines have error below \(2\cdot10^{-9}\) by
the preceding trigonometric estimate. Thus every omitted order
with \(\min_I\alpha\ge1.30\) is virtual. By concavity and the
bounds at the first blocks, \(U>91\) throughout the main
interval. An ordinary block requiring the differential test
satisfies \(\alpha(L)<1.30(1+4\cdot2.512/91)<1.45\).
For the first block, \(1.45U_L<133\) with a computational
margin of \(.001\). At a junction the tests give \(U_L>n-1\)
and \(k>1.25n\), so \(a_L\le1\) and the rule for an absent
partner applies.

The routines \texttt{grid} and \texttt{boxes} group the first
\(23\) ordinary blocks by depth. The first three are further
subdivided by \(d\), and the third also by population.
Subsequent ordinary blocks are grouped by \(\cos\theta/U\)
in intervals of width \(.00032\), and junctions by length.
Take the coordinatewise extrema in each group and enlarge
the corresponding radii for \(d,n^{-2},v,\kappa,U^{-1}\)
and the shifts, respectively, by
\[
     10^{-8},\quad 10^{-14},\quad 3\cdot10^{-11},
     \quad 5\cdot10^{-10},\quad 10^{-12},\quad 2.1\cdot10^{-8}.
\]
The last increment exceeds the shift correction \(2\cdot10^{-6}/113\).
The other increments follow from the scaled sine bound,
\(U>91\), a cosine error below \(10^{-12}\), and \(\kappa<1.327\).
Converting each interval to centre and radius takes fewer than
\(20\) operations, with the additional allowances of \texttt{test}.
Write the enlarged spacing interval as \([d_0,d_0+\Delta d]\).
Each actual spacing lies at least \(9\cdot10^{-9}\) from its
endpoints. Let \(\nu\) be the computed square root of the centre
of the interval for \(n^{-2}\). On the first block, multiply
the interval for \(U^{-1}\) by each integer \(0\le m\le133\).
For all other blocks use the frequency intervals and
bisection procedure of Section~\ref{sec:rcc-geometry}.

\paragraph{Bounds for the block inequalities.}
For the estimates of Sections~\ref{sec:rcc-bound}
and~\ref{sec:rcc-round} the new ranges are
\(d_0+\Delta d<2.5119\) and \(\Delta d<.005\).
Both the absolute shift centres and the time radii are
below \(.063\), so the time intervals are disjoint and
interior. The extension has length less than \(15.072\),
the duration of a block of four is below \(10.048\), and
all nominal arguments have modulus below \(17.59\).
On the first block \(a+d_a<1.46\). The parameters satisfy
\(|v_0|<.011\), \(d_v<.000161\), \(d_q<1.1\cdot10^{-6}\),
and \(\lambda+d_q<2.79\cdot10^{-6}\).
On the positive part \(v_*>-.000061\) gives \(\rho>.9984\).
On the extension the lower bound is
\(1-.011(15.072)-2.79\cdot10^{-6}(15.072)^2/2>.833\).
These estimates preserve the initial bounds on \(\bar\alpha,\bar v\)
in the Taylor recurrences, in particular \(\bar\alpha<1.8\).
The ratio in the scalar multiplier is below \(1.46/1.249<1.17\),
so the exponential estimate with error \(10^{-10}\) applies.
In \texttt{geometry} the trigonometric factors satisfy
\(|\nu s|<.031\). The first omitted term is below
\(.031^8/8!<2.2\cdot10^{-17}<.2u\). Since inner errors are
multiplied by at most \(.031^2\), the total error in each
factor is below \(2u\). For the numerator of \(\bar v\),
\(|s\nu^2|<5\cdot10^{-5}\) gives the same \(.3u\) bound.
The remaining bounds on \(D_a,D_v,g_2,F,\Lambda\) are tested
at each application. In the two rational majorants of
\texttt{jittererr}, taking \(d_q=1.1\cdot10^{-6}\) gives
after five iterations bounds \(4.216\) and \(.004265\), below
\(4.22\) and \(.00427\), respectively. On the positive part
\(\kappa/\rho<1.327/.9984<1.4\), as required for the sixth
derivative. Hence the bounds on the residuals, Schur complements
and remainders apply throughout.

The \(50\) groups give \(8853\) accepted cases after \(4126\)
subdivisions. All positive semidefinite comparisons use the
same coefficient table.

\paragraph{The estimates for \(600\le n\le1250\).}
Place a vertex of each \(113\)-gon at longitude zero and choose
the remaining phases as in Section~\ref{sec:blocks}. The bound
on \(n\sin(18.25h)\) places the omitted caps inside \(r\le45.80\).
The cap estimate of Lemma~\ref{lm:front} and
\eqref{eq:cell-certificate} thus hold for the required orders,
with an extension of length at most \(6d\) at either pole.
In Lemma~\ref{lm:cell-reduction} the explicit population test
replaces the estimate for omitted orders. Since the angular
factor is below \(.00045\), the resulting bounds are
\(S_X(P)^2\ge.0008\,\E(P)^2\) and \(|L_X(P)|\le.00082\,\E(P)\).

\section{Uniform bounds for all large degrees}\label{sec:large}

The construction of Section~\ref{sec:four-initial} extends to
all \(n\ge25000\) by treating \(n\pi/M\) and \(n^{-2}\) as
independent parameters. Uniform estimates for the first \(128\)
rows at each pole will place the blocks in the parameter boxes
of Section~\ref{sec:rcc-geometry}. The matrices of
Sections~\ref{sec:rcc-bound} and~\ref{sec:rcc-round} then apply
without change. Lemma~\ref{lm:cap} and Section~\ref{sec:reference}
bound the combined polar error by \(.000335\,\E(P)\).

\subsection{Latitude boxes for the first 128 rows}
Choose \(M\) nearest to \(\sqrt{\pi/2}\,n\), and set
\(d=n\pi/M\), \(Q=n^{-2}\). The bound \(1/(2n)\le1/50000\)
on the error in \(M/n\) gives
\[
  2.5065875\le d\le2.5066695,\quad 0\le Q\le1.6\cdot10^{-9}.
\]
These bounds imply the required spacing conditions. Divide
the \(d\) and \(Q\) intervals into \(96\) and \(32\) equal
parts, respectively. On each rectangle consider both parities
of \(M\) separately. For each cut \(p=48,52,\ldots,128\)
evaluate at the four corners
\[
              V_p-1.1 f'(p+.5)+A(p+.5)/2.
\]
Choose \(B_p\equiv1\pmod4\) nearest to the midpoint of the
computed range, and use this integer on the entire rectangle.
Keep the prescribed populations through depth \(44\) and
interpolate the cumulative counts linearly on each subsequent
block of four. The routine \texttt{largechart.py} verifies the
counts and their equality at the four corners. From depth
\(132\) onwards use the rule of Section~\ref{sec:four-initial}.

\paragraph{Interpolation of the weights.}
For \(1\le j\le p\le128\) the contribution of row \(j\) to
\(V_p\) extends analytically to the rectangle as
\[
 \frac{d^2j}{\pi}F_j(y),\qquad
 y=j^2d^2 Q,\qquad
 F_j(y)=\operatorname{sinc}(\sqrt y)
      \int_0^1\frac{\sin(\pi j t)}t C(\sqrt y\,t)\,\dd t ,
\]
where \(C(z)=z/\sin z\) for even \(M\) and \(C(z)=z\cot z\)
for odd \(M\). For integral \(M\), sum the cosines at odd
indices below \(M\) and integrate up to \(jh\).
When \(M\) is odd the additional term \(-\cos(Ms)\) has
integral zero over \([0,jh]\). The two resulting series are
those evaluated by \texttt{getV} for the respective parities.

Here \(0\le y<.000166\). The constant coefficient in the
integral has modulus below \(3\) by the alternating half
periods of the sine integral, whose first contribution is at
most \(1+\log\pi\). For \(k\ge1\), the coefficient of \(y^k\)
is bounded by \(1.9/(2k)\), since on \(|z|\le1\) one has
\(|\sin z/z|\ge2-\sinh(1)\) and \(|\cos z|\le\cosh(1)\).
Multiplying by the sinc series yields
\[
              |F_j|<3.01,\quad |F_j'|<1.46,\quad
              |F_j''|<1.36 .
\]
For the last bound the constant term is at most
\(2(3/120+.95/6+.475)\) in modulus, and the remainder is
bounded by \(3\sinh(1)\sum_{k\ge3}k(k-1)y^{k-2}\).
Since \(\sum_{j\le128}j=8256\),
\[
 \begin{split}
 |\partial_{dd} V_p|&\le
  (8256/\pi)\max_j|2F_j+10y F_j'+4y^2 F_j''|<16000,\\
 |\partial_{QQ} V_p|&\le
  (8256/\pi)(2.507)^2(128\cdot2.507)^4\cdot1.36<2.4\cdot10^{14}.
 \end{split}
\]
The maximum in the first bound is over all admissible arguments.
Let \(D=.000082/96\) and \(H=5\cdot10^{-11}\).
Linear interpolation in either coordinate has norm one.
Applying it successively in the two coordinates therefore gives
a bilinear interpolation error of at most
\((16000D^2+2.4\cdot10^{14}H^2)/8<8\cdot10^{-8}\).
By the cosine series the errors for \(f'\) and the alternating
amplitude at the cuts are below \(10^{-9}\).

\paragraph{Interpolation of the angles.}
For \(j\le43\) write
\[
          j+a_j=\frac{2R_j}{d}\,L(QR_j^2),\qquad
          L(y)=\sum_{k\ge0}\frac{\binom{2k}k y^k}{4^k(2k+1)} .
\]
For \(s_j\) use the varying radius \(S_j\) in place of \(R_j\).
In both cases the radius is below 54 and its first two
derivatives in \(Q\) are bounded by 300 and \(10^8\).
Indeed the nonconstant coefficients of \(S_j\) have absolute
sum below .0008 and degree at most four. Use \(|T_k'|\le16\)
and \(|T_k''|\le80\) through degree four and the factor 20808
in the change of variables. Since \(QR^2<5\cdot10^{-6}\),
the positive series gives \(L<1.001,\,L'<1.001,\,L''<2.001\).
Substitution gives second derivatives in \(d,Q\) below
15 and \(2\cdot10^9\) respectively. In particular the
interpolation error is below \(4\cdot10^{-12}\).

\paragraph{Corner evaluations.}
At \(Q>0\) set \(n=1/\sqrt Q\), \(M=\pi n/d\) in the
evaluation formulas, keeping the chosen parity fixed.
At \(Q=0\) use \(Q=10^{-60}\), changing the scalar inputs by
less than \(10^{-45}\) by the preceding series.
Forming the rational subdivision points in binary64 introduces
errors below \(10^{-14}\) in \(d\) and \(10^{-23}\) in \(Q\).
The formation of the arguments and factors \((n/M)^2\) incurs
at most \(12u\) additional relative error.

At the surrogate value \(10^{-60}\), the squared argument for
the first \(128\) rows is below \(1.1\cdot10^{-55}\).
The nonconstant terms in the sinc and integral series together
contribute less than \(10^{-53}\). The contraction of the scaled
recurrence bounds the additional absolute error from underflow
by \(10^{-270}\). The shift errors are below \(10^{-10}\), as
in Section~\ref{sec:four-initial}. The bounds for \(F_j,F_j'\)
give an additional error below \(10^{-9}\) in the cumulative sums.

\subsection{Invariance under interpolation}
At each corner compute the centre and coefficients as in
Section~\ref{sec:four-initial}. Denote bilinear interpolation by
\(\mathcal I\) and the range of a scalar over the four corners
by \(\omega\). At \((d,Q)\) use \(\mathcal I\widehat x\) and
\(\mathcal I\alpha\). The central shift
\(c_p+\mathcal I\widehat x_p/K_p\) differs from the interpolant
of the computed shifts by less than \(3\cdot10^{-10}\).

Put \(F_{ip}(s)=F(p-i+s)-F(p+i+s)\) and
\(J_{ip}(v)=\int_0^v F_{ip}(s)\,\dd s\).
On the range of shifts \(|J_{ip}''|\le d_{ip}\).
For convex weights \(w_e\), Taylor expansion at the weighted
mean gives
\[
 \left|\sum_e w_e J_{ip}(v_e)
       -J_{ip}\Big(\sum_e w_e v_e\Big)\right|
 \le\frac{d_{ip}}{2}\sum_e w_e
           \Big(v_e-\sum_f w_f v_f\Big)^2
 \le\frac{d_{ip}}8\,\omega(v)^2.
\]
For the last inequality bound the variance by the mean square
deviation from the midpoint of the range.
On a virtual row \(c_p=a_p\), so the short and nonlinear
integrals in the signed residual combine to give
\[
       -K_p J_{ip}(\widehat z_p)
                           +\widehat x_p F_{ip}(0).
\]
The same expression holds when \(c_p=0\), with an additional
term \(-k_p(J_{ip}(a_p)-J_{ip}(s_p))\) at depths \(36\) to
\(43\). Thus the only nonlinear dependence on the centre is
through \(J_{ip}(\widehat z_p)\).

In the definition of \(C_i\) in Section~\ref{sec:four-initial},
replace \(\widehat R_i\) by its maximum over the corners plus
\[
 \begin{split}
 \frac18\sum_{p\le128}d_{ip}K_p
                 (\omega(\widetilde z_p)+3\cdot10^{-10})^2
 +\frac18\sum_{p=36}^{43}d_{ip}k_p
          \big(\omega(\widetilde a_p)^2+\omega(\widetilde s_p)^2+10^{-13}\big) .
 \end{split}
\]
Here tildes denote computed corner values. Each of the ranges
of \(a_p,s_p\) is below \(5\cdot10^{-5}\) by the angle formula,
and differs from its computed value by at most \(2\cdot10^{-10}\).
The resulting error in the sum of their squares is below
\(10^{-13}\). The interpolation of \(V_p\) contributes at most
\(1.81(8\cdot10^{-8})\) by \(\sum_p|q_{ip}|\le1.81\).
Replacing the interpolated exact angles by the angles at
\((d,Q)\) contributes at most \(3\cdot136\cdot5\cdot4\cdot10^{-12}\)
by the bound on the sum of translates for rows through depth
\(43\). The remaining terms, including \(T^0\alpha\), are linear.

In addition to the displayed oscillation terms, increase the
constant in \(C_i\) from \(1.6\cdot10^{-6}\) to \(1.95\cdot10^{-6}\).
The increment \(3.5\cdot10^{-7}\) covers these interpolation
errors, \(1.81\cdot10^{-9}\) for the extra arithmetic error in
\(V\), and the error in computing the oscillations.
Indeed the shifts have modulus below \(.06\), each subtraction
has error at most \(2u\), and the derivative majorants sum to
less than \(5.17\). The dot product bound of
Section~\ref{sec:four-initial} gives a total error below
\(10^{-10}\) for the subtractions and fewer than \(300\)
terms and products.

In \(U_i(Y)\) and in the restoration bound, use the maximum of
\(|\widetilde z_p|\) over the corners plus \(3\cdot10^{-10}\).
In \(G_i\) replace \(|\widehat x_i|\) by its corner maximum.
For each rectangle and each parity the routine \texttt{batch}
gives the following strict upper bounds on the computed quantities.
\[
 \begin{array}{lr@{\qquad}lr}
 \max_i\widehat R_i&10^{-9}&
 \text{extra oscillation term}&10^{-6}\\
 \sum|\alpha_p|&2500&\max G_i&6.68\\
 \max_{i\le35}G_i&.00045&
 \max_i(|\widetilde z_i|+X_i/K_i)&.056\\
 \max_{i\le35}(|\widetilde z_i|+X_i/K_i)&.046&
 \max_{i\le43}|\widetilde a_i|&.046\\
 L_0&.000285& L_1&.000006\\
 \max_{36\le i\le128}U_i^{\rm sph}/K_i&.82939&
 \text{angular factor through depth 128}&.000444
 \end{array}
\]
Here \(U_i^{\rm sph}=n\sin\theta'_i\), and \(L_1\) is evaluated
before including the fixed endpoint. The computed difference
\(X_i-\widehat U_i(X)\) exceeds \(4.6\cdot10^{-8}\).
Deducting \(10^{-8}\) for rounding as in
Section~\ref{sec:four-initial} gives
\(\lvert\Phi_i(x)-\mathcal I\widehat x_i\rvert<X_i\)
through depth \(128\), with the opposite centre at the south pole.

In the radius and angular estimates the increment \(10^{-9}\)
in the shift radius covers the difference between the central
shift and the interpolant of its computed values. On the range
in question \(\sin(x\sqrt Q)/\sqrt Q\) increases in \(x\)
and decreases in \(Q\). Its degree-five Taylor polynomial in
\(x\) has remainder at most \(323(.013)^6/7!<10^{-12}\),
including \(Q=0\) by continuity. The endpoint tests place the
area radius of the polygon at depth \(36\) between \(45.12299\)
and \(45.12304\).

\paragraph{Invariance beyond depth \(128\).}
At the corners \(|e_p|<7.22\) through depth \(128\) and
\(|e_p|<5.15\) from depth \(48\) to \(128\). The biased rounding
errors at the latter cuts are below \(2.012\) in modulus.
Interpolation and rounding give \(|e_p|<7.23\) through depth
\(128\) and a common bound \(2.04\) for \(|\rho_p|\).
The estimate for \(\eta_p\) in \eqref{eq:model} is unchanged.
Thus \(|e_p|\le1.1(3.15)+.32+2.04+.13<6\) on regular blocks
to which \eqref{eq:model} applies.
In the bound for the cut sum replace \(2.001(1.033)\) by
\(2.04(1.033)\). This gives \(4.86\) in place of \(4.83\),
so the corresponding image is bounded by
\(4.86+.001+.04+.23(5.17)<6.25\).
The junction and its adjacent cuts lie beyond depth \(128\)
and obey the original estimates.

This proves invariance of the entire box for each \(n\).
Brouwer's theorem and \eqref{eq:auxiliary-residual} give the
auxiliary moment identities. Since \(L_0,L_1\) and the virtual
shifts satisfy the bounds of Section~\ref{sec:four-initial},
restoration contributes at most \(.00032\E(\overline P)\).

\paragraph{Inclusion in the block parameter boxes.}
At the local cut \(r\) evaluate
\(U_L=\sin((r+.5)d\sqrt Q)/\sqrt Q\) with the preceding sine
bound and an allowance \(10^{-8}\).
By monotonicity of cosine and the endpoint bounds on \(U_L\),
the corresponding quotients enclose \(v_L\) and \(k/U_L\).
The tests in \texttt{largechart.py} give margins greater than
\(.8,1.2,3.4\) in the respective table units for \(v_L,k/U_L,z\).
For the first block the maximum deviation of the four shifts
in \texttt{first} is below \(.0096\). The inequalities of
Section~\ref{sec:rcc-geometry} bound the deviations of
\(U_L^{-1},v_L,121/U_L\) from their centres by
\(6.2\cdot10^{-7},.0000144,.000072\), respectively.
For the remaining ordinary blocks replace \(4.002\) by \(4.08\)
in the bound for \(k-f(r+2.5)\), giving \(1.036\) in place of
\(1.017\). The population ratio then deviates from its centre
by less than \(.00493+.019/318<.0058\).
Together with the unchanged junction estimates this proves
the required inclusion for every block and order.

\subsection{Uniform summation of the angular tails}
For depth \(j\ge129\) the inequality
\(\sin(j\pi/M)\ge2j/M\) gives
\[
                 K_i\ge f(j)-22.64\ge1.99j-22.64 .
\]
Use \(K_i>380\) up to depth 499 and \(K_i>1.94j\)
from depth 500 on. The contribution of the first multiple,
including both signs and both hemispheres, is at most
\[
 \frac{4\cdot1.061}{2.506\cdot.557}
 \left(371e^{-.071\cdot380}
            +\sum_{j\ge500}e^{-.071(1.94j)}\right)<3\cdot10^{-9},
\]
since \(\operatorname{arctanh}(.557)-.557>.071\).
Both the higher angular multiples and the gradient tails
with \(|m|\ge2K_i\) are covered by
\[
 \frac{12}{1-e^{-.61}}\left(
          499e^{-.61\cdot223}
            +\sum_{j\ge500}e^{-.61(3.88j-1)}\right)<10^{-45}
\]
by \eqref{eq:ang1} and the reduction to pairs. Thus the angular
factor is below \(.00045\), independently of the number of rows.
The bound on the number of omitted blocks in
Lemma~\ref{lm:cell-reduction} depends only on the angular order.

The construction gives \(n^2\) points with the separation
bound of Lemma~\ref{lm:four-initial}. Combining the polar,
restoration and angular estimates gives
\[
 |L_X(P)|\le
   \left(2\cdot.0001675+\sqrt{.00032^2+.00045^2}\right)\E(P)
     \le .000888\,\E(P).
\]
Choose the phases of Section~\ref{sec:blocks}. The cap estimate
of Lemma~\ref{lm:front} is uniform for \(n\ge1251\). Together
with the block inequalities it gives \(S_X(P)^2\ge.0008\,\E(P)^2\)
by Lemma~\ref{lm:cell-reduction}. This proves \eqref{eq:criterion}
for every \(n\ge25000\).

\section{The shortest latitude grids}\label{sec:small-array}

In this range the restriction of the gradient to all regular
parallels can be treated by a single matrix for each Fourier
order. The two polar caps have area radius \(44.5\), as in
Lemma~\ref{lm:polar-local}.

\subsection{The quadrature error}

\begin{lemma}\label{lm:small-array}
For \(102\le n\le599\) the construction below gives a set \(X\)
of \(n^2\) points with pairwise geodesic distances greater than
\(1.8/n\) and
\[
 \left|\sum_{x\in X}P(x)-n^2\int_{\sph}P\,\dd\sigma\right|
       \le .0006421\,\E(P),\qquad P\in\Pi_{n-1}.
\]
At each pole the \(1980\) inner points of Lemma~\ref{lm:cap}
are followed by a regular \(113\)-gon of area radius in
\((45.12169,45.12291)\). The remaining parallels form blocks
of four, except for one or two blocks of five to seven rows
at the equator. All rows in a block have the same population,
equal to \(122\) in the first block at either end. The estimate
holds for arbitrary rotations of the polygons.
\end{lemma}

\begin{proof}
Initially replace the inner points at each pole by the signed
measure \(T\) of Section~\ref{sec:reference}. Each copy of \(T\)
has mass \(1980\). Restoring both sets of points costs at most
\(.000291\,\E(P)\).

\paragraph{Latitudes and populations.}
Number the regular parallels from north to south by
\(36\le i\le M-36\). The routine \texttt{solve} in
\texttt{smallscheme.py} chooses \(M\) by rounding
\[
  81+\frac{n}{2.529}
        \left(\pi-4\arcsin\frac{\sqrt{2583.5}}{n}\right).
\]
Of the \(M-73\) rows between the two \(113\)-gons, the
equatorial blocks have lengths \((7,5),(5),(6),(7)\) for
residues \(0,1,2,3\) of \(M-73\) modulo four, respectively,
with \((5,5)\) in place of \((6)\) when \(n\) is odd.
The remaining blocks of four are divided as evenly as possible
between the two hemispheres. The population through depth \(40\)
at either pole is \(1980+113+4\cdot122=2581\). At subsequent
cuts outside the junction, \texttt{create} rounds cumulative
populations to integers congruent to one modulo four.

With \(K_i\) points on parallel \(i\), the initial angles are
\[
  t_i=2\arcsin\left(\frac{\sqrt{1980+\sum_{j=36}^i K_j-K_i/2-.2}}{n}\right).
\]
Let \(b_\ell\) be the discrepancy on \(\cos(\ell\theta)\) of
the continuous parallels of masses \(K_i\) together with the
two copies of \(T\), relative to \(n^2\sigma\). At each of four
iterations solve
\[
 \sum_i y_i\sin(\ell t_i)=b_\ell/\ell,\qquad 1\le\ell<n,
\]
in the least squares sense with relative singular value cutoff
\(10^{-4}\), and replace \(t_i\) by \(t_i+y_i/K_i\).
The signed binary64 cosine \(x_i\) returned by \texttt{check}
defines the parallel exactly. Its colatitude and radius are
\(\theta_i=\arccos x_i\) and \(\sqrt{1-x_i^2}\), respectively.

\paragraph{Separation.}
Put \(u=2^{-53}\). On \([-1.58,1.58]\) the routine
\texttt{small\_trig} evaluates the Taylor polynomials of degrees
\(27\) and \(26\) for sine and cosine. The first omitted terms
are bounded by \(1.58^{28}/28!\), the absolute sums by five,
and each term undergoes at most \(60\) elementary operations.
The absolute errors are below \(10^{-13}\), including the error
of at most \(10^{-15}\) in reducing \(t_i\) to
\(\min(t_i,\pi-t_i)\). Since \(.14<t_i<\pi-.14\), the cosine
bound places \(\theta_i\) in \((.135,\pi-.135)\). The sine
exceeds \(.13\) throughout the intervening interval. Thus
\[
 |n(\theta_i-t_i)|<10^{-9},\qquad
 U_i-2\cdot10^{-8}<n\sin\theta_i<U_i,
 \qquad U_i=n\,\widehat{\sin}(t_i)+10^{-8},
\]
where the hat denotes the computed value with the same reflection.

The integer and spacing tests give \(120\le M\le760\),
\(113\le K_i<800\), \(3960+\sum_i K_i=n^2\),
\(n(t_{i+1}-t_i)>2.43\), and
\[
 (U_i-2\cdot10^{-8})/K_i>.6001,\quad U_i/K_i<.8299 .
\]
On a single polygon the scaled chord between consecutive
vertices exceeds \(1.2K_i\sin(\pi/K_i)>1.8\).
At the two end polygons the computed values of
\(n\sqrt{(1-|x_i|)/2}\) lie in \((45.12170,45.12290)\).
The arithmetic error is less than \(10^{-9}\) since
\(1-|x_i|>.009\). On either hemisphere the derivative of
the nearer pole's area radius with respect to colatitude has
modulus at least \(n/(2\sqrt2)\). If both end polygons lay in
one hemisphere, their scaled colatitudes would differ by at
most \(2\sqrt2\cdot.00122\), contrary to the spacing bound.
The inner points have area radii below \(44\), so the scaled
meridional gap exceeds \(2.24\). Lemma~\ref{lm:cap} gives the
separation within each cap.

\paragraph{Zonal error.}
For each regular parallel include the pair \((x_i,K_i)\)
in a list \((X_j,W_j)\) of nodes and weights. To account for
the two copies of \(T\), append
\[
 \big(\pm(1-2R_i^2/n^2),k_i\big)\quad(1\le i\le43),\qquad
 \big(\pm(1-2S_i^2/n^2),-k_i\big)\quad(36\le i\le43).
\]
The weights sum to \(n^2\). At each pole the negative weights
have absolute sum \(993\), so \(\sum_j|W_j|=n^2+3972\).
For the Legendre polynomials \(P_\ell\) normalized by \(P_\ell(1)=1\),
the exact dual norm of the zonal discrepancy is
\[
  Z=\left(\sum_{\ell=1}^{n-1}\frac{2\ell+1}{\ell(\ell+1)}
               \left|\sum_j W_j P_\ell(X_j)\right|^2\right)^{1/2}.
\]
Indeed the constant is integrated exactly, and the zonal harmonics
\(\sqrt{2\ell+1}P_\ell\) have squared Dirichlet norms \(\ell(\ell+1)\).

The routine \texttt{small\_reference} forms the reference
radii and cosines by rational arithmetic. Multiplication by
\(10^{12}\) and rounding recover the integer entries in the
tables of radii and coefficients. Three relative errors of
size \(u\) on entries of modulus below \(10^{14}\) contribute
less than \(.04\). The driver compares the recovered tables
and the populations with those of the polar rule. Rounding a
reference cosine to binary64 changes its value by at most \(u\)
and \(P_\ell\) by at most \(u\ell(\ell+1)/2\), since
\(P'_\ell-P'_{\ell-2}=(2\ell-1)P_{\ell-1}\) for \(\ell\ge2\)
and \(|P_\ell|\le1\) on \([-1,1]\).

For a binary input \(x\), write the Legendre recurrence as
\[
 p_0=1,\quad p_1=x,\qquad
 p_j=((2j-1)xp_{j-1}-(j-1)p_{j-2})/j+e_j.
\]
Here \(|e_j|\le10u\). Indeed, since \(|x|\le1\) and the
computed values satisfy \(|p_j|<1.001\), the two terms in
the numerator, scaled by \(1/j\), have moduli at most \(2.002\)
and \(1.001\). They incur two and one product roundings,
respectively. The bound on the result gives a further
\(2.01u\) for subtraction and division. These estimates allow
\(2^{-1074}\) per operation for subnormal rounding.

Put \(F(z)=(1-2xz+z^2)^{-1/2}\) and \(e_1=0\).
Multiplying the recurrence by \(jz^{j-1}\), summing and using
the integrating factor \(1/F\) gives the formal identity
\[
 \sum_{\ell\ge0}(p_\ell-P_\ell(x))z^\ell
       =F(z)\int_0^z F(s)\sum_{j\ge1}j e_j s^{j-1}\,\dd s .
\]
Comparison of coefficients, using \(|P_j(x)|\le1\), gives
\[
 |p_\ell-P_\ell(x)|\le
 10u\sum_{\substack{j\ge1,\,r\ge0\\j+r\le\ell}}\frac{j}{j+r}
                 =10u\,\ell(\ell+3)/4 .
\]
Each dot product has fewer than \(800\) entries. Its error
is at most \(1600u/(1-1600u)\) times the sum of the moduli of
the products, hence below \(2000u(n^2+3972)\).
The triangle inequality therefore gives an upper bound
\(Z_+\) for \(Z\) on adding to the norm computed by
\texttt{small\_zonal} the quantity
\[
 u(n^2+3972)\left[
 \sum_{\ell=1}^{n-1}\frac{2\ell+1}{\ell(\ell+1)}
 \left(10\ell(\ell+3)/4+\ell(\ell+1)/2+2000\right)^2
 \right]^{1/2}+10^{-10}.
\]
The first term increases with \(n\) and is below \(.000031\)
at \(n=599\). Each positive sum defining a norm has fewer than
\(600\) terms. Since the computed norm before this addition is
below \(.001\), a relative error of \(5000u\) in these
calculations contributes less than \(10^{-12}\).

\paragraph{Nonzonal error.}
For the first multiples of the polygon orders, \eqref{eq:ang1}
gives the bound
\[
 \left[2\sum_{k<n}
       \left(\sum_{i:K_i=k} W(k,\sqrt{1-(n\sin\theta_i/k)^2})\right)^2
 \right]^{1/2},
\]
where rows of equal population in both hemispheres have been
grouped before squaring. The higher multiples contribute less
than \(10^{-45}\).
The routine \texttt{small\_angular} replaces the second
argument of \(W\) by the smaller quantity
\(r=\sqrt{1-(U_i/K_i)^2-10^{-10}}>.557\), allowing for
roundoff. It uses
\[
 \operatorname{arctanh}r-r\ge r\sum_{j=1}^{12}\frac{r^{2j}}{2j+1},
 \qquad e^{-y}\le(1+y/65536)^{-65536}\quad(y\ge0).
\]
Fewer than \(100\) operations precede the sixteen squarings.
Doubling the preceding relative error bound at each squaring
and allowing for product rounding gives a relative error below
\(10^7u\), including the final summation and norm.
The factor \(1.061/2.506\) in place of \(1.06/\sqrt{2\pi}\)
absorbs this error. Adding \(10^{-12}\) for the higher
multiples gives the angular bound \(A_+\).

For all \(498\) integers in the range, \texttt{check} gives
\[
 Z_+<.000351,\quad A_+<.000190,\qquad
 .000291+\sqrt{Z_+^2+A_+^2}<.000642 .
\]
Orthogonality of the zonal and nonzonal subspaces in the
Dirichlet inner product and the Cauchy-Schwarz inequality give
\[
 |L_X(P)|\le\left(.000291+\sqrt{Z_+^2+A_+^2}\right)\E(P).
\]
The final norm and addition cost less than \(10^{-7}\) in
the coefficient. In fact both arguments of \texttt{hypot} are
below \(.001\), so a relative error of \(10^{-8}\) in the
norm contributes less than \(2\cdot10^{-11}\).
\end{proof}

\subsection{A matrix inequality for each Fourier order}
\label{sec:radial}

\paragraph{Choice of longitudes.}
Order the rows of every block by increasing colatitude, also
in the southern hemisphere. On row \(i\) of a block with
population \(k\) per row take the longitudes
\(2\pi(a+p_i)/k\), \(0\le a<k\). Use the phases and matrices
of \texttt{bridge} with the decimal convention of
Section~\ref{sec:rcc-round}. Each \(113\)-gon forms a block of
length one with \(p_1=0\) and zero matrix.

For a block of length \(b\in\{4,5,6,7\}\), let \(A\) be its
purely imaginary Hermitian matrix and put
\[
 E_b=\operatorname{diag}_{i=1}^b
       \big(e^{\ii\pi p_i}\operatorname{diag}(\ii,1)\big),
 \qquad S_b=E_b^*(A-A^2/2)E_b,\qquad S_1=0 .
\]
Write \(A=\ii M_b/10^4\) with \(M_b\) the integer
skew-symmetric matrix in \texttt{phase\_guard}. Since \(E_b\)
is unitary and \(A\) and \(A^2\) have purely imaginary and real
entries, respectively, direct integer arithmetic gives
\[
 \|S_b\|_{\rm F}^2
   =\frac{\|M_b\|_{\rm F}^2}{10^8}
      +\frac{\|M_b^2\|_{\rm F}^2}{4\cdot10^{16}}<\frac65 .
\]
for each of the four matrices. For \(m\ge0\) set
\[
 Z_{b,m}=
 \begin{cases}
 0,&m\ge k,\\
 I,&m=0\text{ or }k-m\ge n,\\
 (1-\eta(m/k))I+\eta(m/k)S_b,&\text{otherwise},
 \end{cases}
\]
where \(\eta\) is the function of Section~\ref{sec:rcc-geometry}.
Use the conjugate matrix in the conjugate radial basis for
negative orders. After deletion of the orders \(|m|\ge k\),
the zero mode and each order with \(k-|m|\ge n\) occur alone
in their residue classes. For the paired orders the identity
\(\eta(x)\eta(1-x)=1\) gives the quadratic form inequality of
Section~\ref{sec:blocks}. Hence the sum of the forms defined by
\(Z_{b,m}\) bounds the sampled energy of the retained modes
from below.

\paragraph{Radial matrices.}
Fix \(0\le m<n\). For \(\max(1,m)\le\ell<n\) put
\(c_\ell=\sqrt{(2\ell+1)/(\ell(\ell+1))}\). At \(z=\cos\theta\),
\(h=\sin\theta\), the two components of the weighted gradient
in column \(\ell\) are
\[
 D_{m,\ell}(z,a)=a c_\ell
     \binom{m f_{\ell m}(z)/h}{\partial_\theta f_{\ell m}(z)} .
\]
The matrix \(E_b\) supplies the factor \(\ii\) in the longitudinal
derivative. Stack these pairs over the regular parallels with
\(a=\sqrt{k}/n\) to form \(D_m^R\), and let \(Z_m\) be the
block diagonal matrix with blocks \(Z_{b,m}\).
Let \(G_m\) be the Gram matrix of the gradients of
\(c_\ell f_{\ell m}e^{\ii m\phi}\) in
\(L^2(C_N\cup C_S,\sigma)\). Write \(\xi_m\) for the vector of
coefficients of \(P\) in this basis of harmonics, using the
conjugate basis for negative orders. By orthogonality,
\[
 \sum_m|\xi_m|^2=\E(P)^2,\qquad
 \sum_m\xi_m^*G_m\xi_m=\int_{C_N\cup C_S}|\nabla P|^2\,\dd\sigma.
\]
The estimate needed for each order is
\begin{equation}\label{eq:radial-target}
  (D_m^R)^*Z_m D_m^R + .04G_m \succeq .0107 I .
\end{equation}
The program \texttt{radialcert.py} tests all
\(\sum_{n=102}^{599}n=174\,549\) pairs \((n,m)\) with
\(0\le m<n\).

\paragraph{Integration over the caps.}
For \(m\ge128\) discard the positive semidefinite term
\(.04G_m\). For \(m<128\) form \(D_m^C\) on the northern cap
using the \(208\)-node rule of Lemma~\ref{lm:polar-local}.
For nodes \(r_i^2\) and weights \(w_i^2\) in squared area radius,
take \(z=1-2(r_i/n)^2\) and \(a=w_i/n\), since
\(|\dd z|/2=\dd(r_i^2)/n^2\). Reflection multiplies the first
component of column \(\ell\) by \((-1)^{\ell+m}\) and the
second by \((-1)^{\ell+m+1}\). Thus the approximation to
\(.04G_m\) is \(.08(D_m^C)^*D_m^C\) with entries of opposite
degree parity set to zero.

For a unit coefficient vector the squared gradient is a
polynomial in \(z\) of degree at most \(2n-2\). For \(m\ge1\)
each component is a polynomial times \((1-z^2)^{(m-1)/2}\),
whereas for \(m=0\) only the meridional derivative occurs and
its square is polynomial. The sum of the squared gradients
over a Dirichlet orthonormal basis of \(V\) is constant by
rotation invariance and integrates to \(n^2-1\). Hence the
squared gradient for a unit vector is bounded by \(n^2\) and
its Chebyshev coefficients by \(2n^2\).

Differentiating the Chebyshev equation at \(1\) gives, for
\(j\le2n-2\) and \(k\ge1\),
\[
 \frac{|T_j^{(k)}(1)|}{k!}
 =\frac{2^k}{(2k)!}\prod_{a=0}^{k-1}|j^2-a^2|.
\]
On \(0\le1-z\le2(44.5/n)^2\), the \(k\)-th Taylor term of
\(T_j\) is therefore bounded by \(178^{2k}/(2k)!\) and
vanishes for \(k>j\). The rule integrates the Taylor polynomial
of degree \(415\) exactly. For \(k=416\) the bound is at most
\((178e/832)^{832}<10^{-195}\), and successive bounds have
ratio below \(.046\). Summing over the Chebyshev coefficients
and using positivity of the rule on both caps gives an operator
error below \(10^{-184}\).

\paragraph{Errors in the harmonic values.}
Index the array \(F\) of values \(a f_{\ell m}(z)\) by node,
degree, and signed order, using all nodes of \(D_m^R,D_m^C\)
even when \(m\ge128\). Use the Euclidean norm over these three
indices, set \(F_{\ell,-m}=(-1)^mF_{\ell m}\), and extend the
array by zero for \(|m|>\ell\). At degree zero the column is the
vector of multipliers \(a\).

The program generates \(\widehat F\) by a recurrence in degree
at fixed order. To bound its error, apply the solid harmonic
recursion of Section~\ref{sec:polar} to \(\widehat F\).
At each node, for \(1\le\ell<n\) and \(0\le m\le\ell\), put
\[
 \begin{split}
 U&=a_{\ell m}\widehat F_{\ell-1,m},\quad
 B=b_{\ell m}\widehat F_{\ell-1,m-1},\quad
 C=c_{\ell m}\widehat F_{\ell-1,m+1},\\
 e_{\ell m}&=\widehat F_{\ell m}-zU-h(C-B),\\
 \widehat D_{m,\ell}&=\sqrt{\ell(2\ell+1)/(\ell+1)}
   \binom{-(C+B)}{z(C-B)-hU}.
 \end{split}
\]
Here \(B=-C\) at \(m=0\). For the exact array the last formula
follows by differentiating the solid harmonics in the two
tangent directions and dividing the longitudinal derivative by
\(\ii\). Summing over all degrees and doubling the contributions
of positive orders, the program obtains the bounds
\[
 \texttt{size}<900,\qquad \texttt{cost}<3.6\cdot10^{-21}
\]
on the computed squared norms of \(\widehat F\) and the
residual array \(e\), respectively.

Under the arithmetic assumptions of Section~\ref{sec:rcc-round},
the relative error allowance for these norms is \(10^{-8}\),
with additional absolute allowances of \(10^{-270}\) for
squared norms and \(10^{-130}\) for norms. Indeed each inner
sum has fewer than \(2\cdot10^6\) real terms, each outer sum
fewer than \(1200\), and
\(|\sqrt x-\sqrt y|\le\sqrt{|x-y|}\) for \(x,y\ge0\).
For complex entries the sums include both real and imaginary
squares.

On the regular parallels \(z\) is exact and
\(h=\sqrt{(1-z)(1+z)}\). At the quadrature nodes use
\(s=r_i/n<.437\), \(z=1-2s^2\) and \(h=2s\sqrt{1-s^2}\).
The quadrature input bounds and the product estimates give
absolute errors below \(30u\) in \(z,h\). The initial vector
has norm error below \(30u\), since its exact squared norm is
\(1-3960/n^2+44.5^2/n^2<1\). In each of the three recurrence
coefficients the integer products under the square root are
exact. The coefficients have modulus at most one and absolute
errors at most \(4u\).

In the residual formula at most ten further operations affect
the coefficient of any one of the three preceding entries.
The total error in each coefficient is below \(50u\), including
the coordinate error. The current entry incurs only the final
subtraction error. Since a shift of the order index has norm
at most one on the full signed array and \(\|\widehat F\|<30.01\),
the error in evaluating the residuals is below
\(200u\cdot30.01+10^{-130}\). Including the error at degree
zero gives a residual norm below \(6.1\cdot10^{-11}\).
Each step of the solid harmonic recursion has norm at most
one, so the error at degree \(\ell\) is bounded by the sum of
the residual norms through that degree. Cauchy-Schwarz followed
by summation over the degrees gives
\[
   \|\widehat F-F\|\le n\cdot6.1\cdot10^{-11}<3.7\cdot10^{-8}.
\]

At a fixed order \(m\), the inequality \(z^2+h^2=1\) gives
\[
 |C+B|^2+|z(C-B)-hU|^2
       \le 2(|B|^2+|C|^2)+|U|^2.
\]
The three order indices are distinct in the signed array,
and the squared multiplier is at most \(2n\). For the vertical
concatenation \(D_m\) of \(D_m^R\) and \(D_m^C\) it follows that
\[
 |\widehat D_m-D_m|_F
 \le\sqrt{4n}\left(3.7\cdot10^{-8}+300u\cdot30.01\right)
       +10^{-130}<1.84\cdot10^{-6}.
\]
The term \(300u\cdot30.01\) allows for the additional square
root, division, and multiplication in the gradient formula.

\paragraph{Proof of \eqref{eq:radial-target}.}
For each \(m\) the computed matrices satisfy
\(|\widehat D_m|_F^2<1100\) and \(|\widehat S_b|_F<1.49\).
The phase estimate of Section~\ref{sec:rcc-round} bounds the
error in \(\widehat S_b\) by \(5\cdot10^{-12}\).
By Section~\ref{sec:rcc-geometry}, the error in
\texttt{envelope} is below \(2\cdot10^{-10}\), including the
increment and rounding of \(m/k\). The exact multiplier satisfies
\(.891\le\eta\le1.122\). Since \(\|S_b\|_{\rm op}<1.5\),
\[
 \|Z_m\|_{\rm op}\le
 \max_{.891\le v\le1.122}\max\{1,|1-v|+1.5v\}<1.82 .
\] The projection onto
entries of equal parity is the average of the identity and
conjugation by a diagonal sign matrix, so its norm is one.
The cap product has coefficient \(.08\). On expanding the
difference of the quadratic forms, Cauchy-Schwarz applied to
the two parts of \(D_m\) bounds the operator error due to
the substitution \(D_m\mapsto\widehat D_m\) by
\[
  1.82\cdot2\sqrt{1101}\cdot1.84\cdot10^{-6}<.000224 .
\]
The errors in \(S_b\) and \(\eta\) contribute at most
\(1101(1.123\cdot5\cdot10^{-12}+2.5\cdot2\cdot10^{-10})<10^{-6}\).

The remaining matrix operations contribute less than \(10^{-7}\).
The real and imaginary block products have inner
dimension at most 14, and the error in forming the two parts of
\(Z_m\widehat D_m^R\) is below
\(10\gamma_{160}\sqrt{1101}\) in combined Frobenius norm.
The product bound in Section~\ref{sec:rcc-round} now gives
less than \(10^{-8}\) for the two real regular products together
including the propagated error, since the inner dimension is
at most \(1378\) and the multiplier norm is below \(1.82\).
The cap product has inner dimension \(416\). Its error after
scaling is below \(10^{-9}\). The additions and diagonal
shift cost less than \(10^{-10}\).

Let \(H\) be the computed matrix after subtraction of \(.0111I\).
For the Cholesky factor \(R\) returned by the program the
computed norms satisfy
\[
 |R|_F<40,\qquad |H-RR^*|_F<10^{-9}.
\]
The full matrix product has error below
\(\gamma_{4800}\cdot1601<10^{-9}\). Including the errors in
subtraction and norm evaluation gives
\(\|H-RR^*\|_{\rm op}<4\cdot10^{-9}\).
Write \(T_m\) for the left side of \eqref{eq:radial-target}.
Since the cap term discarded for \(m\ge128\) is positive
semidefinite, the bounds above yield
\[
 \begin{aligned}
 T_m&\succeq RR^*+
  \left(.0111-.000224-10^{-6}-10^{-7}-4\cdot10^{-9}
              -10^{-184}\right)I\\
 &\succeq .0107 I .
 \end{aligned}
\]

\paragraph{The sampling inequality.}
Take the points of Lemma~\ref{lm:small-array} with the chosen
rotations. Suppose that \(\E(P)=1\) and \(S_X(P)^2\le.0008\).
Applying Lemma~\ref{lm:polar-local} at both poles and taking the
Euclidean norm of the two cap estimates gives
\[
 \int_{C_N\cup C_S}|\nabla P|^2\,\dd\sigma
   \le \left(.23\sqrt2+\sqrt{30\cdot.0008}\right)^2<.231 .
\]
On the regular parallels \(K_i\ge113\) and
\(.6<n\sin\theta_i/K_i<.83\). Grouping the nonnegative terms
\(W_i\) by population before squaring gives
\((2\sum_{i:K_i<n}W_i^2)^{1/2}\le A_+<.000190\).
By Section~\ref{sec:tails}, deletion of the orders
\(|m|\ge K_i\) on row \(i\) changes the sampled gradient by
less than \(.000190\cdot4.4\sqrt{113}/112+10^{-45}<.00021\)
in norm. Thus the sampled energy of the retained modes on all
regular parallels is at most \((\sqrt{.0008}+.00021)^2<.00082\).
Applying \eqref{eq:radial-target} to \(\xi_m\) and summing over
all orders, with conjugation at negative orders, gives
\[
 .0107\le .00082+.04\cdot.231=.01006,
\]
a contradiction. This proves the sampling inequality in
\eqref{eq:criterion}. Lemma~\ref{lm:small-array} gives the
discrepancy bound.

\section{Proof of the main theorem}

\begin{proof}[Proof of Proposition~\ref{prop:arrays}]
In each of the following ranges the indicated construction
gives \(n^2\) distinct points. In the notation of
Section~\ref{sec:flow}, the estimates for this set are
\(\|b\|_2\le\delta\) and \(G\succeq.0008I\), with \(\delta\)
as follows.
\begin{center}
\begin{tabular}{@{}lcl@{}}
\toprule
Range of \(n\)& \(\delta\) & Construction and estimates\\
\midrule
\(102\le n\le599\)& \(.0006421\)& Section~\ref{sec:small-array}\\
\(600\le n\le1250\)& \(.00082\)& Section~\ref{sec:mid}\\
\(1251\le n\le24999\)& \(.000845\)&
Sections~\ref{sec:four-initial} to~\ref{sec:blocks}\\
\(n\ge25000\)& \(.000888\)& Section~\ref{sec:large}\\
\bottomrule
\end{tabular}
\end{center}
Since \(\delta\le111/125000\) and \(.0008=1/1250\),
both inequalities in \eqref{eq:criterion} hold for every \(n\ge102\).
\end{proof}

\begin{proof}[Proof of Theorem~\ref{th:main}]
Chen, Frommer, and Lang \cite{CFL} proved the assertion for
\(1\le t\le100\). For \(t\ge101\) apply Proposition~\ref{prop:arrays}
with \(n=t+1\). By Lemma~\ref{lm:flow} a diffeomorphism carries
the resulting set onto a spherical \(t\)-design. Its
\((t+1)^2\) points remain distinct, and \eqref{eq:exact-final}
gives the required identity for every \(P\in\Pi_t\).
\end{proof}

\paragraph{Code and data.}
The programs, data and logs for the finite checks in the proof of
Proposition~\ref{prop:arrays} are available at
\ifx\VerificationURL\empty
  \mbox{\rule[-.25ex]{.40\linewidth}{.4pt}}%
\else
  {\small\expandafter\url\expandafter{\VerificationURL}}%
\fi.

\begingroup
\fontsize{9.5}{11}\selectfont

\endgroup

\end{document}